\documentclass[10pt,reqno]{amsart} % without "final" showkeys will function
 
\usepackage{amsmath,amssymb,amsthm}
\usepackage{graphicx}
\usepackage{xcolor}
\usepackage{tikz}
\usetikzlibrary{arrows.meta}
\usepackage{enumitem}
\usepackage{url,hyperref}
 
\usepackage{verbatim}
\allowdisplaybreaks
 
\allowdisplaybreaks[4]
\newtheorem{theorem}{Theorem}[section]
\newtheorem{lemma}[theorem]{Lemma}
\newtheorem{definition}[theorem]{Definition}
\newtheorem{corollary}[theorem]{Corollary}
\newtheorem{proposition}[theorem]{Proposition}
\newtheorem{remark}[theorem]{Remark}

\newtheorem{example}[theorem]{Example}
\newtheorem{question}[theorem]{Question}

\newtheorem{maintheorem}{Theorem}

\graphicspath{{./}{./Figures/}}
 
\numberwithin{equation}{section}
 
\newcommand{\Z}{\mathbb{Z}}
\newcommand{\C}{\mathbb{C}}
\newcommand{\Q}{\mathbb{Q}}
\newcommand{\R}{\mathbb{R}}

\newcommand{\bT}{\mathbb{T}}
\newcommand{\fS}{\mathfrak{S}}

\newcommand{\cT}{\mathcal{T}}
\newcommand{\cX}{\mathcal{X}}

\newcommand{\cC}{\mathcal{C}}

\newcommand{\cP}{\mathcal{P}}

\newcommand{\cN}{\mathcal{N}}
\newcommand{\cQ}{\mathcal{Q}}
\newcommand{\cA}{\mathcal{A}}

\newcommand{\sR}{\mathsf{R}}

\newcommand{\dd}{\partial}

\DeclareMathOperator{\tr}{tr}

\DeclareMathOperator{\Trd}{Trd}
\DeclareMathOperator{\Nrd}{Nrd}

\DeclareMathOperator{\Sym}{Sym}
\DeclareMathOperator{\lk}{lk}
\DeclareMathOperator{\diag}{diag}

\DeclareMathOperator{\Ree}{Re}

\DeclareMathOperator{\intr}{int}

\DeclareMathOperator{\trans}{trans}

\DeclareMathOperator{\height}{ht}

\newcommand{\dk}{\mathrm{dk}}

\begin{document}
\bibliographystyle{amsalpha}
 
\title[QHTI detect closed three-manifolds]{Quantum higher Teichm{\"u}ller invariants detect closed three-manifolds}
 
\author[Zhe Sun]{Zhe Sun}
\address{Zhe Sun, School of Mathematical Sciences, University of Science and Technology of China, 96 Jinzhai Road, 230026 Hefei, China}
\email{sunz@ustc.edu.cn}
 
\author[Zhihao Wang]{Zhihao Wang}
\address{Zhihao Wang, School of Mathematics, Korea Institute for Advanced Study (KIAS), 85 Hoegi-ro, Dongdaemun-gu, Seoul 02455, Republic of Korea}
\email{zhihaowang@kias.re.kr}
 
%\subjclass[2020]{Primary 57K31, 57K16. Secondary 57K10, 57K32, 57K20}
 \begin{abstract}
In a companion paper we defined quantum higher Teichm\"uller invariants \cite{SW}, QHTI for short, of fibered hyperbolic links, and we proved that they determine the link complement. In this paper we extend this result to closed three-manifolds. We first associate QHTI to a large class of closed hyperbolic three-manifolds, without any choice, and we prove that together with the order of the first homology they determine the manifold. This class contains all sufficiently long Dehn fillings of all fibered hyperbolic knots. For the sufficiently long fillings of a fixed fibered hyperbolic knot, we prove that the QHTI at a single rank and a single sufficiently large prime already determine the filling slope. Finally, we construct from QHTI a complete invariant of all closed oriented three-manifolds.
\end{abstract}
 
\maketitle
 
\tableofcontents

\section{Introduction}\label{sec-intro}
 
Throughout the paper, $n\ge2$ denotes an integer, called the \textbf{rank}. All manifolds are connected and oriented unless stated otherwise, and $\cong_+$ denotes orientation-preserving homeomorphism. For a link $L\subset S^3$, the \textbf{exterior} $M_L$ is the complement of an open tubular neighborhood of $L$. A \textbf{slope} on a torus is the isotopy class of an essential simple closed curve, without orientation. We give more details in the conventions at the end of this section.
 
\subsection{Background}\label{subsec-background}
 
By the theorem of Lickorish and Wallace~\cite{Lic,Wal}, every closed three-manifold is obtained from $S^3$ by integral surgery on a framed link, and by the theorem of Kirby~\cite{Kir}, two framed links give the same oriented manifold if and only if they are related by isotopies and two kinds of moves. This is the basis for the construction of many quantum invariants, for example those of Reshetikhin and Turaev~\cite{RT}, which realize the invariants predicted by Witten~\cite{Wit}; see also~\cite{TV,LMO,CGP}. These invariants are not complete in general. Lickorish~\cite{Lic2} gave distinct three-manifolds with the same ${\rm SU}(2)$ invariants at all levels, and Funar~\cite{Fun} constructed arbitrarily large finite sets of torus bundles which are not distinguished by any invariant of Reshetikhin--Turaev type; see also~\cite{KB,LiuH}. For comparison, the finite quotients of the fundamental group determine a hyperbolic three-manifold of finite volume up to finitely many possibilities~\cite{LiuP}, and the geometrization theorem gives an algorithm which decides whether two closed three-manifolds are homeomorphic~\cite{Kup}.
 
Quantum invariants are expected to know much about hyperbolic geometry. The volume conjecture of Chen and Yang~\cite{CY} predicts that the growth of the Reshetikhin--Turaev and Turaev--Viro invariants determines the hyperbolic volume. For example, it was proved by Ohtsuki~\cite{Oht} for the integral surgeries on the figure-eight knot, and by Wong and Yang~\cite{WY} for all its hyperbolic surgeries; see also~\cite{WY2,DKY,DK2}. These results concern the asymptotic behavior at large levels, and they recover numerical invariants of the manifold. A second source of quantum invariants is the quantum Teichm\"uller theory~\cite{BB,AK,BWY,GYu}. In the companion paper~\cite{SW} we studied the invariants of fibered hyperbolic links which come from the quantum Teichm\"uller theory of higher rank, and we proved that they determine the link complement. The purpose of the present paper is to pass from link complements to closed three-manifolds.
 
For this we need to know how much a Dehn filling remembers of the knot and of the slope. For a knot $K\subset S^3$ and coprime integers $k$ and $l$, let $S^3_{k/l}(K)$ be the closed oriented manifold obtained by surgery on $K$ with coefficient $k/l$; see \S\ref{subsec-dehn}. By a theorem of Lackenby~\cite{Lac}, if $K$ is hyperbolic and $|l|$ is larger than a constant which depends on $K$, then the oriented manifold $S^3_{k/l}(K)$ determines both $K$ and $k/l$ among all surgeries on hyperbolic knots; see also~\cite{McC,Sor,Wak}. If the knot is nontrivial and fixed, and the slope varies, then the question is the cosmetic surgery conjecture~\cite[Conjecture~6.1]{Gor}, \cite[Problem~1.81(A)]{KirP}. It is still open in general, but it is known for fibered knots~\cite{DLM}; see also~\cite{BHW,NW,Han,FPS,Det}. One can also ask whether a few geometric quantities are sufficient to recognize a filling~\cite{HM,AJ}. Our Theorems~\ref{thmCanonical} and~\ref{thmOnerank} are quantum results of this type.
 
\subsection{Quantum higher Teichm\"uller invariants of fibered links}\label{subsec-intro-qhti}
 
Let $L=L_1\cup\dots\cup L_c$ be a hyperbolic link in $S^3$ which is \textbf{fibered}: its exterior $M_L$ is a fiber bundle over the circle whose fibers, called \textbf{compact pages}, are connected surfaces bounded by $L$, with exactly one boundary circle on each boundary torus of $M_L$. We fix such a fibration with oriented pages, and we orient $L$ as the boundary of a page. The interior $\fS$ of a page is a surface with $c$ punctures, and $S^3\setminus L$ is the mapping torus of the monodromy $\varphi\colon\fS\to\fS$. The boundary circle $\beta_i$ of the page on the $i$-th boundary torus is called the $i$-th \textbf{page slope}. Let $\mu_i$ be the positive meridian and $\lambda_i$ the preferred longitude of $L_i$; see \S\ref{subsec-input} and Figure~\ref{fig:trefoil}.
 
Let $\delta$ and $\delta'$ be two disjoint oriented closed curves in the oriented $S^3$. We choose a diagram of $\delta\cup\delta'$, and we define the \textbf{linking number} of $\delta$ and $\delta'$ by
\begin{align}\label{eq-linking}
\lk(\delta,\delta')=\tfrac12\bigl(\#\{\text{positive crossings of $\delta$ with $\delta'$}\}-\#\{\text{negative crossings of $\delta$ with $\delta'$}\}\bigr)\in\Z .
\end{align}
Here a crossing is positive if a counterclockwise rotation by an angle less than $\pi$ takes the direction of the upper strand to the direction of the lower strand, and otherwise it is negative. The linking number does not depend on the diagram, and $\lk(\delta,\delta')=\lk(\delta',\delta)$; see~\cite[Chapter~1]{Lic3}. In the first homology of the $i$-th boundary torus, we have
\begin{align}\label{eq-intro-page}
\beta_i=\lambda_i-\lk_i\mu_i,\qquad\text{where}\quad\lk_i=\sum_{j\ne i}\lk(L_i,L_j).
\end{align}
 
The complete hyperbolic structure of $S^3\setminus L$ gives a $\varphi$-invariant framed ${\rm PGL}_n(\C)$-local system on $\fS$; see \S\ref{subsec-intertwiner}. It has deformations parametrized by a small vector $U\in\C^{c(n-1)}$~\cite[\S4.7 and Lemma~4.7]{SW} (see \S\ref{subsec-input}), whose entries are the logarithms of the quotients of successive eigenvalues of the holonomies of the page slopes; see~\eqref{eq-U}. Let $p$ be a prime with $p\nmid2n$; such a prime is called \textbf{admissible} for $n$. At the root of unity $\exp(2\pi\mathrm i/p)$, the deformed local system determines an irreducible representation of the Fock--Goncharov algebra of $\fS$~\cite[Corollary~2.9 and \S4.5]{SW} (see \S\ref{subsec-intertwiner}), and $\varphi$ gives an intertwiner $\Lambda^L_{n,p}(U)$ of determinant one~\cite[\S4.2 and Theorem~4.2]{SW} (see~\eqref{eq-intertwiner}). The \textbf{quantum higher Teichm\"uller invariant}, or \textbf{QHTI} for short, of $L$ of rank $n$ at $p$ is the germ at $U=0$ of the real analytic function
\begin{align}\label{eq-intro-germ}
T^L_{n,p}(U)=\bigl|\tr\Lambda^L_{n,p}(U)\bigr|^2 ;
\end{align}
see \S\ref{subsec-input} and~\cite[\S4]{SW}. Let $\cQ(\fS,\varphi)$ denote the family of these germs for all ranks $n\ge2$ and all admissible primes $p$, with an ordering of the punctures. The following theorem is the starting point of this paper.
 
\begin{theorem}[{\cite[Theorem~B]{SW}}, see Theorem~\ref{thm:input}]\label{thm:intro-input}
Let $L$ and $L'$ be fibered hyperbolic links in $S^3$ with the same number of components. Let $\fS$ and $\fS'$ be the interiors of their pages, and let $\varphi$ and $\varphi'$ be their monodromies. So $S^3\setminus L$ is the mapping torus of $\varphi\colon\fS\to\fS$, and $S^3\setminus L'$ is the mapping torus of $\varphi'\colon\fS'\to\fS'$. If $\cQ(\fS,\varphi)=\cQ(\fS',\varphi')$, then there is an orientation-preserving isometry from $S^3\setminus L$ to $S^3\setminus L'$ which takes every page slope of $L$ to the corresponding page slope of $L'$, up to orientation.
\end{theorem}
 
It is natural to ask the following question.
 
\begin{question}\label{que:intro}
Can one construct from the QHTI a complete invariant of closed oriented three-manifolds?
\end{question}

\subsection{Realizing a surgery diagram on a page}\label{subsec-intro-diagrams}
 
Let $D=(L,\mathbf f)$ be a \textbf{framed link}, that is, a link $L=L_1\cup\dots\cup L_r$ in $S^3$ with integers $\mathbf f=(f_1,\dots,f_r)$. The closed oriented manifold $Y_D$ is obtained by filling $M_L$ along the \textbf{attaching slopes} $\alpha_i=f_i\mu_i+\lambda_i$. An \textbf{enlargement} of $L$ is a link $L^+\subset S^3$ which contains $L$ as a sublink. If we fill the exterior of $L^+$ along the $\alpha_i$ on the components of $L$, and along the meridians on the other components, then we obtain $Y_D$ again. But by~\eqref{eq-intro-page}, the additional components change the page slopes on the components of $L$. The following theorem uses this effect. It is purely topological, and it is the reason why the QHTI can be applied to all closed three-manifolds.
 
\begin{maintheorem}[Realization, Theorem~\ref{thm:realization}]\label{thmRealization}
Every framed link $(L,\mathbf f)$ in $S^3$, including the empty one, has an enlargement $L^+\subset S^3$ which is a fibered hyperbolic link with the following properties.
\begin{enumerate}[label={\rm (\arabic*)}]
\item The page slope of $L^+$ on every component $L_i$ of $L$ is the attaching slope $\alpha_i$.
\item Every orientation-preserving homeomorphism from $M_{L^+}$ to itself which takes page slopes to page slopes also takes meridians to meridians.
\end{enumerate}
\end{maintheorem}
 
It is known that every link in $S^3$ is contained in a fibered hyperbolic link~\cite[\S4]{DK}. This is a hyperbolic version of a theorem of Stallings~\cite{Sta}. The new point is that we can choose the larger link such that its page slopes on $L$ are the given attaching slopes, and such that its page slopes also determine its meridians. For the proof, we add components with large linking numbers~\eqref{eq-linking}, by a construction of Detcherry and Kalfagianni~\cite{DK}. The linking numbers are chosen such that the large terms cancel on the components of $L$, but not elsewhere, and this forces a homeomorphism which preserves the page slopes to preserve the meridians; see Proposition~\ref{prop:meridians}.
 
\subsection{A canonical invariant from the shortest geodesic}\label{subsec-intro-canonical}
 
The enlargement in Theorem~\ref{thmRealization} is not unique. For many hyperbolic manifolds, the geometry gives us a preferred link. We say that a closed oriented hyperbolic three-manifold $Y$ has a \textbf{fibered core} if its shortest closed geodesic is unique and embedded, and if the exterior $M$ of this geodesic is homeomorphic to the exterior of a fibered hyperbolic knot in $S^3$. Then $M$ and the slope $\alpha$ along which we fill $M$ to recover $Y$ are determined by $Y$, and the page of $M$ is unique up to isotopy and orientation (Lemma~\ref{lem:unique-page}). We write the QHTI of $M$ as functions $T^{M,\alpha}_{n,p}(Z)$ of the variable $Z\in\C^{n-1}$ which is defined like $U$, but with the holonomy of $\alpha$ instead of the page slope; see~\eqref{eq-filling-germ}. Let $\mathfrak T(Y)$ be the set of the families $(T^{M,\alpha}_{n,p})_{n,p}$ for the two orientations of the page; see Definition~\ref{def:canonical}. So $\mathfrak T(Y)$ is defined by the geometry of $Y$, without any choice.
 
For a slope $\alpha=k\mu+l\lambda$ of a hyperbolic knot $K$, let $M_K(\alpha)=S^3_{k/l}(K)$ be the filling of $M_K$ along $\alpha$. We say that a statement holds for all \textbf{sufficiently long} slopes, or for all sufficiently long fillings of $M_K$, if it holds whenever the normalized length~\eqref{eq-normalized-length} of $\alpha$ is larger than a constant which depends only on $K$. This excludes only finitely many slopes. Let $|H_1(Y)|\in\{1,2,\dots\}\cup\{\infty\}$ be the order of $H_1(Y;\Z)$.
 
\begin{maintheorem}[Canonical invariant, Theorem~\ref{thm:canonical}]\label{thmCanonical}
Let $Y$ and $Y'$ be closed oriented hyperbolic three-manifolds with fibered cores. Then $Y\cong_+Y'$ if and only if
\[
|H_1(Y)|=|H_1(Y')|\qquad\text{and}\qquad\mathfrak T(Y)\cap\mathfrak T(Y')\ne\emptyset .
\]
For every fibered hyperbolic knot $K$ in $S^3$, all sufficiently long Dehn fillings of $M_K$ are hyperbolic and have fibered cores.
\end{maintheorem}
 
In this theorem, neither the knot nor the filling slope is given in advance. For long fillings, the two conditions also determine the knot and the slope (Corollary~\ref{cor:knot-and-slope}). For integral homology spheres with fibered cores, the first condition always holds, so the QHTI alone are a complete invariant (Corollary~\ref{cor:spheres}). The main step of the proof is to show that the germs at infinitely many primes determine the relation between the variables $Z$ and $U$ up to a rational factor. This factor is determined by the orders of the first homology groups, so we recover the QHTI in the variable $U$, and we can apply Theorem~\ref{thm:intro-input}. The argument works for hyperbolic link exteriors with several cusps; see Theorem~\ref{thm:filling}.
 
\subsection{One rank and one prime for long fillings}\label{subsec-intro-onerank}
 
Theorem~\ref{thmCanonical} uses infinitely many ranks and primes. If we fix the knot, then much less is sufficient. Let $K$ be a fibered hyperbolic knot in $S^3$, and let $\kappa\in\C\setminus\R$ be the quotient of the complex translations of $\mu$ and $\lambda$ on the cusp of $S^3\setminus K$; the detailed definition is given in~\eqref{eq-cusp-ratio} and~\eqref{eq-knot-cusp-ratio}. Let $Y=M_K(\alpha)$ be a long filling with $\alpha=k\mu+l\lambda$ and $k\ge1$. We use the variables $Z$ of the three slopes $\alpha^{(j)}=\alpha+jk\beta$ for $j=0,1,2$, where $\beta$ is the page slope.
 
Each germ $T^{M_K,\alpha^{(j)}}_{n,p}(Z)$ has the form $|\Psi(Z)|^2=\Psi(Z)\,\overline{\Psi(Z)}$ with a holomorphic function $\Psi$ near $0$; see~\eqref{eq-holomorphic-square} and~\eqref{eq-square-germ}. We omit all terms of its Taylor series which contain a coordinate of $\overline Z$. What remains is a power series in the coordinates of $Z$, and its nonzero homogeneous part of lowest positive degree is called the \textbf{initial term} of the germ; see \S\ref{subsec-initial}. Let $\mathfrak I^{(j)}_{n,p}(Y)$ be the set of the initial terms for the two orientations of the page. It is a set of at most two homogeneous polynomials, and it depends only on $Y$; see~\eqref{eq-initial-set} and the explanation after it. For a finite nonempty set $\cP$ of such polynomials, let $\mathrm{size}(\cP)$ be the maximum of $|P(Z)|^{1/\deg P}$ over all $P\in\cP$ and all $Z\in\C^{n-1}$ of norm one; see~\eqref{eq-size}.
 
\begin{maintheorem}[One rank and one prime, Theorem~\ref{thm:onerank}]\label{thmOnerank}
Let $K$ be a fibered hyperbolic knot in $S^3$, and fix a rank $n\ge2$. Let $p$ be a sufficiently large prime, and let $\alpha=k\mu+l\lambda$ be a sufficiently long slope with $k\ge1$. Then the three sets $\mathfrak I^{(j)}_{n,p}(M_K(\alpha))$ are nonempty, and the numbers $\mathsf v_j=\mathrm{size}\bigl(\mathfrak I^{(j)}_{n,p}(M_K(\alpha))\bigr)^{-2}$ satisfy
\begin{align}\label{eq-intro-formula}
\frac lk=\frac{\mathsf v_1-\mathsf v_0}{\mathsf v_2-2\mathsf v_1+\mathsf v_0}-\frac12-\Ree\kappa .
\end{align}
In particular, for this rank and this prime, the three sets distinguish all oriented manifolds $M_K(\alpha)$ with $\alpha$ sufficiently long. The bound for $p$ depends only on $K$ and $n$, and the bound for the length depends only on $K$.
\end{maintheorem}
 
So a single prime distinguishes infinitely many closed hyperbolic manifolds, and the slope is given by an explicit formula. The proof does not use Theorem~\ref{thm:intro-input}. It uses that the polynomials for different slopes are obtained from one finite set of polynomials by rescaling the variable, where the scaling factor for $\alpha$ is $k\kappa+l$; see Lemma~\ref{lem:scaling}. The three slopes $\alpha^{(j)}$ give three such factors, and the unknown polynomials cancel in~\eqref{eq-intro-formula}. For many slopes, even the single set $\mathfrak I^{(0)}_{n,p}$ is sufficient (Corollary~\ref{cor:single}). That long fillings along different slopes are different manifolds is known from hyperbolic geometry~\cite{FPS,AJ}. The new point is that quantum invariants at one rank and one prime see the slope.
 
\subsection{All closed three-manifolds}\label{subsec-intro-closed}
 
Let $Y$ be an arbitrary closed oriented three-manifold. In general, there is no preferred link in $Y$. So we consider all links in $Y$ whose exterior is also the exterior of a fibered hyperbolic link $L^+$ in $S^3$ as in Theorem~\ref{thmRealization}. Roughly speaking, an \textbf{admissible drilling} of $Y$ is such a link in $Y$, together with a page of $L^+$, such that the page determines the meridians of $L^+$ and also the slopes along which we have to fill the exterior to obtain $Y$; see \S\ref{subsec-definition}. By Theorem~\ref{thmRealization}, every $Y$ has an admissible drilling. Among all of them we choose those whose pages have least complexity, where the complexity is defined in~\eqref{eq-grade}. We define $\mathfrak Q(Y)$ to be the set of the families $\cQ(\fS,\varphi)$ of these pages, with all orderings of the punctures; see Definition~\ref{def:closed-invariant}.
 
The following theorem gives a positive answer to Question~\ref{que:intro}, with no assumption on the geometry of $Y$. By condition (c), a single common family is already enough to identify two manifolds.
 
\begin{maintheorem}[Complete invariant, Theorem~\ref{thm:closed}]\label{thmClosed}
For every closed oriented three-manifold $Y$, the set $\mathfrak Q(Y)$ is nonempty and finite. For two such manifolds $Y$ and $Y'$, the following are equivalent:
\begin{enumerate}[label={\rm (\alph*)}]
\item $Y\cong_+Y'$;
\item $\mathfrak Q(Y)=\mathfrak Q(Y')$;
\item $\mathfrak Q(Y)\cap\mathfrak Q(Y')\ne\emptyset$.
\end{enumerate}
In particular, let $D$ and $D'$ be framed links in $S^3$ which are related by isotopies and Kirby moves (see \S\ref{subsec-dehn}), and let $Y_D$ and $Y_{D'}$ be the closed manifolds obtained by surgery along them, as in \S\ref{subsec-intro-diagrams}. Then $\mathfrak Q(Y_D)=\mathfrak Q(Y_{D'})$.
\end{maintheorem}
 
The set $\mathfrak Q(Y)$ is finite since there are only finitely many monodromies of bounded complexity (Lemma~\ref{lem:finiteness}). The implication from (c) to (a) follows from Corollary~\ref{cor:framed-links}: if the pages of two admissible drillings have the same QHTI, then they give the same framed link in $S^3$, and hence the same closed manifold. We give no procedure for finding all pages of least complexity. This is the price for the generality of Theorem~\ref{thmClosed}. To show that two given manifolds are different, finitely many ranks and one prime are sufficient; see Corollary~\ref{cor:blocks}. For hyperbolic manifolds, we obtain a complete invariant up to isometry; see Corollary~\ref{cor:hyperbolic}.
 
Appendix~\ref{sec-kirby} is a complement to Theorem~\ref{thmClosed}: by averaging functions of the QHTI, with fixed weights, over all admissible pages which present the same manifold, we obtain a projection operator, which we call the Kirby projection, and a holomorphic function for every closed oriented three-manifold, which is again a complete invariant. The appendix contains no part of the proofs of Theorems~\ref{thmRealization}--\ref{thmClosed}.
 
\subsection{Organization of the paper}
 
In \S\ref{sec-page} we recall the results of~\cite{SW}, and we introduce admissible pages. In \S\ref{sec-realization} we prove Theorem~\ref{thmRealization}. In \S\ref{sec-filling} we study the QHTI in the coordinates of the filling slopes. We use this in \S\ref{sec-canonical} to prove Theorem~\ref{thmCanonical}, and in \S\ref{sec-onerank} to prove Theorem~\ref{thmOnerank}. In \S\ref{sec-drilling} we define $\mathfrak Q(Y)$ and prove Theorem~\ref{thmClosed}. In \S\ref{sec-examples} we give examples, and we discuss the range of the constructions.
 
\subsection*{Conventions}
 
We fix some conventions. All manifolds are connected and oriented unless stated otherwise, $S^3$ is oriented, and $\cong_+$ denotes orientation-preserving homeomorphism. For a link $L\subset S^3$, let $\mathrm{Nb}(L)$ be a closed tubular neighborhood of $L$, that is, a disjoint union of solid tori whose cores are the components of $L$, and let $\intr\mathrm{Nb}(L)$ be its interior. The \textbf{exterior} of $L$ is the compact manifold $M_L=S^3\setminus\intr\mathrm{Nb}(L)$, whose boundary consists of one torus for each component of $L$. We call $L$ \textbf{hyperbolic} if the interior of $M_L$ has a complete hyperbolic metric of finite volume. We use the compact exterior $M_L$ when we specify boundary curves, and its interior when we speak of the complete hyperbolic metric. The boundary tori correspond to the cusps of this metric, so we also speak of the $i$-th \textbf{cusp} instead of the $i$-th boundary torus. For an oriented manifold $Y$, we denote by $-Y$ the same manifold with the opposite orientation. A \textbf{slope} on a torus is a primitive class in its first homology group with integral coefficients, where we identify a class with its negative. So a slope is the same as the isotopy class of an essential simple closed curve on the torus, without orientation. We use the same notation for a slope and for a curve or a class which represents it.
 
\subsection*{Acknowledgements}
Part of this research was performed while the second author (Z.W.) was visiting the Institute for Pure and Applied Mathematics (IPAM), which is supported by the National Science Foundation (Grant Nos. DMS-1925919 and DMS-2422832).
Z. S. was supported by the NSFC grant 12471068.
Z.W. was supported by a KIAS Individual Grant (MG104701) at the Korea Institute for Advanced Study.
The idea of this work arose when both authors attended the workshop ``Skein Algebra and related topics'' in Ho Chi Minh City and on Phu Quoc Island, Vietnam, in June 2023. We thank the organizers, Thang T. Q. L\^e and Hu\`ynh Quang V\~u, for organizing this workshop and for their hospitality.
 
\subsection*{AI Usage Disclosure}
The authors used AI to obtain the mathematical content, and to write the paper. All mathematical statements, proofs, and conclusions were critically checked and verified by the authors, who take full responsibility for the contents of this paper.

\section{The QHTI of fibered links and admissible pages}\label{sec-page}

In this section we collect what we need about pages. In \S\ref{subsec-intertwiner} we review the intertwiner of a pseudo-Anosov diffeomorphism. In \S\ref{subsec-input} we recall the QHTI of a fibered link and the rigidity theorem of~\cite{SW}. In \S\ref{subsec-dehn} we fix the notation for Dehn fillings. In \S\ref{subsec-ambiguity} we study homeomorphisms which preserve the page slopes, and we give a condition in first homology under which they also preserve the meridians. In \S\ref{subsec-test} we use this condition to define admissible pages, and we explain how an admissible page determines a framed link.
 
\subsection{The intertwiner of a pseudo-Anosov diffeomorphism}\label{subsec-intertwiner}
 
In this subsection we recall the inputs of the intertwiner of~\cite{SW}, with the same notation. We do not need the details of its construction. Let $\fS$ be a connected oriented surface of genus $g$ with $c\ge1$ punctures and $2g-2+c>0$. Let $\varphi\colon\fS\to\fS$ be an orientation-preserving pseudo-Anosov diffeomorphism which fixes every puncture, and let $M_\varphi$ be its mapping torus. We fix a rank $n$ and a prime $p\nmid2n$, and we put $\omega=\exp(2\pi\mathrm i/p)$.
 
\emph{Framed local systems.} A \textbf{flag} in $\C^n$ is a sequence of subspaces $0=\mathsf{Fl}_0\subset\mathsf{Fl}_1\subset\dots\subset\mathsf{Fl}_n=\C^n$ with $\dim\mathsf{Fl}_a=a$. A \textbf{framed ${\rm PGL}_n(\C)$-local system} $\gamma$ on $\fS$ is a homomorphism $\rho\colon\pi_1(\fS)\to{\rm PGL}_n(\C)$, called the \textbf{holonomy}, together with an invariant flag at each puncture. More precisely, the flags are given by a $\rho$-equivariant map from the set of the lifts of the punctures to the universal cover of $\fS$ to the set of flags in $\C^n$. We consider these pairs up to simultaneous conjugation. In particular, the holonomy of a loop around a puncture preserves the flag at this puncture. The diffeomorphism $\varphi$ acts on the framed local systems, and we say that $\gamma$ is \textbf{$\varphi$-invariant} if it is fixed by this action.
 
The complete hyperbolic structure of $M_\varphi$ gives a $\varphi$-invariant framed local system $\gamma_n(\varphi)$ on $\fS$ as follows. We compose the holonomy representation $\pi_1(M_\varphi)\to{\rm PSL}_2(\C)$ with the principal homomorphism ${\rm PSL}_2(\C)\to{\rm PGL}_n(\C)$, which is given by the action on $\Sym^{n-1}\C^2\cong\C^n$, and we restrict the composition to $\pi_1(\fS)$. A loop around a puncture is sent to a parabolic element of ${\rm PSL}_2(\C)$. It fixes exactly one line $\mathbf l\subset\C^2$, and we take the flag with the subspaces $\mathsf{Fl}_a=\mathbf l^{n-a}\Sym^{a-1}\C^2$ for $1\le a\le n$. A detailed explanation is given in~\cite[\S3.3]{SW}: the framed local system $\gamma_n(\varphi)$ is defined in~\cite[equation~(3.6)]{SW}, and its $\varphi$-invariance is proved in~\cite[Proposition~3.3]{SW}.
 
\emph{The Fock--Goncharov algebra.} Let $\cT$ be an \textbf{ideal triangulation} of $\fS$, that is, a triangulation without self-folded triangles whose vertices are the punctures; see~\cite[\S2.1]{SW}. A \textbf{flip} replaces one edge of $\cT$ by the other diagonal of the quadrilateral formed by the two adjacent triangles. We subdivide every triangle of $\cT$ into $n^2$ small triangles, by the points with integral barycentric coordinates of sum $n$. Let $V_\cT$ be the set of these points on $\fS$ without the punctures, called the \textbf{small vertices}. Inside each triangle of $\cT$, we orient the small edges parallel to the counterclockwise orientation of its boundary, where an edge has weight $1$ in the interior of the triangle and weight $\frac12$ on its sides. For $v,v'\in V_\cT$, let $Q_\cT(v,v')\in\Z$ be the total weight of the arrows from $v$ to $v'$ minus the total weight of the arrows from $v'$ to $v$. The \textbf{Fock--Goncharov algebra} of $(\fS,\cT)$ at $\omega$ is the following quantum torus, which was introduced by Fock and Goncharov~\cite{FG,FG2}; see also~\cite[\S2.1 and \S2.2]{SW}:
\begin{align}\label{eq-FG-algebra}
\cX^\omega(\fS,\cT)=\C\bigl\langle X_v^{\pm1},\ v\in V_\cT\bigr\rangle\big/\bigl(X_vX_{v'}=\omega^{2Q_\cT(v,v')}X_{v'}X_v\bigr).
\end{align}
Its classical version, where all $X_v$ commute, consists of functions on a chart of the moduli space of framed local systems~\cite{FG}. So a framed local system $\gamma$ in this chart has coordinates $x=(x_v)$ with $x_v\in\C^*$.
 
\emph{The intertwiner.} The construction has four inputs. The first one is $\varphi$, and the second one is a $\varphi$-invariant framed local system $\gamma$ near $\gamma_n(\varphi)$. We choose an ideal triangulation $\cT$ in which $\gamma$ has coordinates $x$. For the $i$-th puncture and $1\le a<n$, there is a central monomial $X^{\mathbf d_{ia}}$ in the $X_v$, and its classical value $x^{\mathbf d_{ia}}$ is the quotient of the $a$-th by the $(a+1)$-st eigenvalue of the holonomy of $\gamma$ around this puncture; see~\cite[\S4.5 and Lemma~4.6]{SW}. The third input is a choice of $\varphi$-invariant \textbf{puncture weights}, which are numbers $s=(s_{ia})$ with $s_{ia}^p=x^{\mathbf d_{ia}}$. Here $\varphi$-invariant means that $s_{ia}=s_{ja}$ for all $1\le a<n$ whenever $\varphi$ takes the $i$-th puncture to the $j$-th puncture; see~\cite[Definition~4.1]{SW}. In this paper $\varphi$ fixes every puncture, so this condition always holds. By~\cite[Corollary~2.9]{SW}, there is a unique irreducible representation $\varrho_\cT$ of $\cX^\omega(\fS,\cT)$, up to isomorphism, on which $X_v^p$ acts by $x_v$ and $X^{\mathbf d_{ia}}$ acts by $s_{ia}$. The last input is a connected component $\cC$ of the graph whose vertices are the ideal triangulations in which $\gamma$ has coordinates, and whose edges are the flips which are regular at $\gamma$~\cite[\S4.1]{SW}. We recall what regular means. The coordinate change of a flip is a composition of finitely many elementary steps, called mutations. The mutation at a vertex $v$ replaces $x_v$ by $x_v^{-1}$ and multiplies the other coordinates by powers of $x_v$ and of $1+x_v$, so we need $x_v\ne-1$. A flip is \textbf{regular} at $\gamma$ if $\gamma$ has coordinates in both triangulations and if, at every mutation of the flip, the current coordinate of the vertex to be mutated is different from $-1$; see~\cite[Definition~3.2]{SW}. We take the component which contains $\cT$ and a fixed sequence of flips from $\cT$ to $\varphi\cT$. For $\gamma$ near $\gamma_n(\varphi)$, this sequence is regular~\cite[Corollary~3.7]{SW}. The sequence gives a quantum coordinate change $\Phi^\omega_{\cT,\varphi\cT}$ from $\cX^\omega(\fS,\varphi\cT)$ to fractions of $\cX^\omega(\fS,\cT)$, and $\varphi$ gives an isomorphism $\varphi_\cT^*\colon\cX^\omega(\fS,\varphi\cT)\to\cX^\omega(\fS,\cT)$ with $\varphi^*_\cT(X_{\varphi(v)})=X_v$. Since $\gamma$ and $s$ are $\varphi$-invariant, the compositions of $\varrho_\cT$ with these two maps are isomorphic irreducible representations of $\cX^\omega(\fS,\varphi\cT)$. The \textbf{intertwiner} $\Lambda=\Lambda^\omega_{\varphi;\gamma,\cC,s}$ is an isomorphism between them of determinant one, that is,
\begin{align}\label{eq-intertwiner}
\varrho_\cT\circ\Phi^\omega_{\cT,\varphi\cT}(y)=\Lambda\,\varrho_\cT(\varphi^*_\cT y)\,\Lambda^{-1}\qquad\text{for all }y\in\cX^\omega(\fS,\varphi\cT).
\end{align}
By~\cite[Theorem~4.2]{SW}, the number $|\tr\Lambda|$ depends only on $\varphi$, $\gamma$, $\cC$ and $s$.
 
\subsection{The QHTI and the rigidity theorem}\label{subsec-input}
 
Let $L=L_1\cup\dots\cup L_c$ be a hyperbolic link in $S^3$. It is called \textbf{fibered} if its exterior $M_L$ is a fiber bundle over the circle whose fibers, called \textbf{compact pages}, are connected surfaces bounded by $L$, with exactly one boundary circle on each boundary torus of $M_L$. We fix such a fibration with oriented pages. We orient $L$ as the boundary of a page, and we orient the bundle by the orientation of the fiber followed by the orientation of the base. The interior $\fS$ of a page is a surface with $c$ punctures, and $S^3\setminus L$ is the mapping torus of the monodromy $\varphi\colon\fS\to\fS$, which fixes every puncture and which we may take to be pseudo-Anosov. The oriented boundary circle $\beta_i$ of the page on the $i$-th boundary torus is called the $i$-th \textbf{page slope}. We use the word \textbf{page} for a compact page and also for its interior $\fS$, together with $\varphi$.
 
\begin{figure}[ht]
\centering
\begin{tikzpicture}[scale=1.15,line join=round]
\draw[line width=1.5pt] (2.351,1.787) -- (2.308,1.820) -- (2.263,1.851) -- (2.216,1.880) -- (2.167,1.907) -- (2.116,1.932) -- (2.064,1.955) -- (2.010,1.976) -- (1.955,1.994) -- (1.898,2.011) -- (1.839,2.025) -- (1.780,2.037) -- (1.719,2.047) -- (1.656,2.054) -- (1.593,2.059) -- (1.529,2.062) -- (1.463,2.062) -- (1.397,2.060) -- (1.330,2.056) -- (1.262,2.049) -- (1.194,2.039) -- (1.125,2.027) -- (1.056,2.013) -- (0.986,1.996) -- (0.916,1.977) -- (0.846,1.956) -- (0.776,1.932) -- (0.705,1.905) -- (0.635,1.877) -- (0.565,1.845) -- (0.495,1.812) -- (0.425,1.776) -- (0.356,1.738) -- (0.287,1.697) -- (0.219,1.655) -- (0.151,1.610) -- (0.084,1.563) -- (0.071,1.553);
\draw[line width=1.5pt] (-0.066,1.447) -- (-0.130,1.393) -- (-0.156,1.371);
\draw[line width=1.5pt] (-0.237,1.297) -- (-0.298,1.239) -- (-0.358,1.178) -- (-0.416,1.115) -- (-0.473,1.051) -- (-0.529,0.985) -- (-0.583,0.918) -- (-0.636,0.849) -- (-0.687,0.779) -- (-0.737,0.707) -- (-0.785,0.634) -- (-0.831,0.560) -- (-0.875,0.485) -- (-0.917,0.409) -- (-0.957,0.331) -- (-0.996,0.253) -- (-1.032,0.174) -- (-1.067,0.094) -- (-1.099,0.014) -- (-1.130,-0.067) -- (-1.158,-0.148) -- (-1.184,-0.230) -- (-1.208,-0.312) -- (-1.230,-0.394) -- (-1.250,-0.477) -- (-1.267,-0.559) -- (-1.282,-0.641) -- (-1.295,-0.724) -- (-1.306,-0.806) -- (-1.315,-0.887) -- (-1.321,-0.968) -- (-1.325,-1.049) -- (-1.327,-1.129) -- (-1.327,-1.209) -- (-1.324,-1.288) -- (-1.320,-1.365) -- (-1.313,-1.442) -- (-1.304,-1.518) -- (-1.293,-1.593) -- (-1.280,-1.667) -- (-1.264,-1.739) -- (-1.247,-1.810) -- (-1.228,-1.880) -- (-1.207,-1.948) -- (-1.200,-1.968);
\draw[line width=1.5pt] (-1.161,-2.073) -- (-1.135,-2.136) -- (-1.107,-2.198) -- (-1.076,-2.258) -- (-1.045,-2.316) -- (-1.011,-2.371) -- (-0.976,-2.425) -- (-0.940,-2.477) -- (-0.902,-2.526) -- (-0.863,-2.574) -- (-0.822,-2.619) -- (-0.780,-2.662) -- (-0.737,-2.702) -- (-0.693,-2.740) -- (-0.647,-2.775) -- (-0.601,-2.808) -- (-0.554,-2.839) -- (-0.506,-2.867) -- (-0.457,-2.892) -- (-0.407,-2.915) -- (-0.357,-2.935) -- (-0.306,-2.952) -- (-0.255,-2.967) -- (-0.203,-2.979) -- (-0.152,-2.988) -- (-0.099,-2.995) -- (-0.047,-2.999) -- (0.005,-3.000) -- (0.058,-2.998) -- (0.110,-2.994) -- (0.162,-2.987) -- (0.214,-2.977) -- (0.229,-2.974);
\draw[line width=1.5pt] (0.372,-2.929) -- (0.422,-2.908) -- (0.471,-2.885) -- (0.520,-2.859) -- (0.568,-2.830) -- (0.615,-2.799) -- (0.661,-2.765) -- (0.706,-2.729) -- (0.750,-2.690) -- (0.793,-2.649) -- (0.834,-2.606) -- (0.875,-2.560) -- (0.913,-2.512) -- (0.951,-2.462) -- (0.987,-2.409) -- (1.021,-2.355) -- (1.054,-2.298) -- (1.086,-2.240) -- (1.115,-2.180) -- (1.143,-2.118) -- (1.169,-2.054) -- (1.193,-1.988) -- (1.216,-1.921) -- (1.236,-1.852) -- (1.254,-1.782) -- (1.271,-1.710) -- (1.285,-1.637) -- (1.297,-1.563) -- (1.308,-1.488) -- (1.316,-1.412) -- (1.322,-1.334) -- (1.326,-1.256) -- (1.327,-1.177) -- (1.327,-1.097) -- (1.324,-1.017) -- (1.319,-0.936) -- (1.312,-0.855) -- (1.310,-0.838);
\draw[line width=1.5pt] (1.286,-0.666) -- (1.272,-0.584) -- (1.265,-0.551);
\draw[line width=1.5pt] (1.242,-0.444) -- (1.222,-0.361) -- (1.199,-0.279) -- (1.174,-0.197) -- (1.147,-0.116) -- (1.118,-0.034) -- (1.087,0.046) -- (1.053,0.126) -- (1.018,0.206) -- (0.981,0.285) -- (0.942,0.362) -- (0.900,0.439) -- (0.857,0.515) -- (0.812,0.590) -- (0.766,0.664) -- (0.717,0.736) -- (0.667,0.807) -- (0.615,0.877) -- (0.562,0.945) -- (0.507,1.012) -- (0.451,1.077) -- (0.393,1.140) -- (0.334,1.202) -- (0.274,1.262) -- (0.212,1.321) -- (0.149,1.377) -- (0.086,1.431) -- (0.021,1.484) -- (-0.045,1.534) -- (-0.111,1.582) -- (-0.178,1.628) -- (-0.246,1.672) -- (-0.315,1.714) -- (-0.383,1.753) -- (-0.453,1.791) -- (-0.523,1.826) -- (-0.593,1.858) -- (-0.663,1.888) -- (-0.733,1.916) -- (-0.804,1.942) -- (-0.874,1.965) -- (-0.944,1.985) -- (-1.014,2.003) -- (-1.084,2.019) -- (-1.153,2.032) -- (-1.221,2.043) -- (-1.289,2.052) -- (-1.357,2.058) -- (-1.424,2.061) -- (-1.489,2.062) -- (-1.554,2.061) -- (-1.618,2.058) -- (-1.681,2.052) -- (-1.743,2.043) -- (-1.804,2.033) -- (-1.863,2.020) -- (-1.921,2.005) -- (-1.977,1.987) -- (-2.032,1.968) -- (-2.085,1.946) -- (-2.137,1.922) -- (-2.187,1.896) -- (-2.235,1.868) -- (-2.281,1.839) -- (-2.325,1.807) -- (-2.367,1.773) -- (-2.408,1.738) -- (-2.446,1.701) -- (-2.482,1.662) -- (-2.516,1.621) -- (-2.547,1.579) -- (-2.576,1.536) -- (-2.603,1.491) -- (-2.628,1.445) -- (-2.650,1.397) -- (-2.669,1.348) -- (-2.687,1.298) -- (-2.690,1.288);
\draw[line width=1.5pt] (-2.723,1.142) -- (-2.730,1.089) -- (-2.734,1.034) -- (-2.736,0.979) -- (-2.735,0.923) -- (-2.731,0.867) -- (-2.725,0.810) -- (-2.716,0.753) -- (-2.705,0.696) -- (-2.690,0.638) -- (-2.674,0.580) -- (-2.654,0.523) -- (-2.632,0.465) -- (-2.607,0.407) -- (-2.580,0.350) -- (-2.550,0.293) -- (-2.518,0.236) -- (-2.483,0.180) -- (-2.445,0.124) -- (-2.405,0.069) -- (-2.363,0.014) -- (-2.318,-0.039) -- (-2.271,-0.092) -- (-2.222,-0.144) -- (-2.170,-0.195) -- (-2.117,-0.245) -- (-2.061,-0.294) -- (-2.003,-0.342) -- (-1.943,-0.388) -- (-1.880,-0.434) -- (-1.816,-0.477) -- (-1.751,-0.520) -- (-1.683,-0.561) -- (-1.614,-0.600) -- (-1.543,-0.638) -- (-1.470,-0.674) -- (-1.396,-0.709) -- (-1.381,-0.715);
\draw[line width=1.5pt] (-1.220,-0.781) -- (-1.141,-0.810) -- (-1.110,-0.821);
\draw[line width=1.5pt] (-1.005,-0.854) -- (-0.924,-0.877) -- (-0.841,-0.899) -- (-0.758,-0.918) -- (-0.674,-0.936) -- (-0.589,-0.951) -- (-0.503,-0.964) -- (-0.417,-0.975) -- (-0.331,-0.985) -- (-0.244,-0.992) -- (-0.157,-0.997) -- (-0.070,-0.999) -- (0.017,-1.000) -- (0.105,-0.998) -- (0.192,-0.995) -- (0.279,-0.989) -- (0.365,-0.981) -- (0.452,-0.971) -- (0.537,-0.959) -- (0.623,-0.945) -- (0.707,-0.929) -- (0.791,-0.911) -- (0.874,-0.890) -- (0.956,-0.868) -- (1.038,-0.844) -- (1.118,-0.818) -- (1.197,-0.790) -- (1.274,-0.760) -- (1.351,-0.728) -- (1.426,-0.695) -- (1.499,-0.660) -- (1.571,-0.623) -- (1.642,-0.585) -- (1.710,-0.545) -- (1.777,-0.503) -- (1.842,-0.460) -- (1.906,-0.416) -- (1.967,-0.370) -- (2.026,-0.323) -- (2.083,-0.275) -- (2.138,-0.225) -- (2.191,-0.175) -- (2.242,-0.124) -- (2.290,-0.071) -- (2.337,-0.018) -- (2.380,0.036) -- (2.422,0.091) -- (2.461,0.146) -- (2.497,0.202) -- (2.531,0.259) -- (2.562,0.316) -- (2.591,0.373) -- (2.617,0.430) -- (2.641,0.488) -- (2.662,0.546) -- (2.681,0.603) -- (2.696,0.661) -- (2.710,0.719) -- (2.720,0.776) -- (2.728,0.833) -- (2.733,0.889) -- (2.736,0.946) -- (2.735,1.001) -- (2.733,1.056) -- (2.727,1.110) -- (2.719,1.164) -- (2.709,1.216) -- (2.696,1.268) -- (2.680,1.318) -- (2.662,1.368) -- (2.641,1.416) -- (2.618,1.463) -- (2.593,1.509) -- (2.565,1.553) -- (2.535,1.596) -- (2.502,1.638) -- (2.468,1.678) -- (2.461,1.685);
\draw[line width=0.7pt,blue!75!black] (2.772,1.313) -- (2.809,1.387) -- (2.833,1.463) -- (2.840,1.535) -- (2.826,1.601) -- (2.791,1.657) -- (2.738,1.699) -- (2.669,1.727) -- (2.590,1.741) -- (2.507,1.744) -- (2.424,1.739) -- (2.345,1.730) -- (2.273,1.721) -- (2.208,1.714) -- (2.149,1.710) -- (2.096,1.712) -- (2.047,1.717) -- (2.000,1.726) -- (1.954,1.737) -- (1.908,1.750) -- (1.862,1.763) -- (1.814,1.775) -- (1.765,1.785) -- (1.715,1.795) -- (1.663,1.802) -- (1.610,1.807) -- (1.556,1.811) -- (1.501,1.812) -- (1.444,1.812) -- (1.386,1.809) -- (1.328,1.804) -- (1.268,1.797) -- (1.208,1.788) -- (1.147,1.777) -- (1.085,1.763) -- (1.023,1.748) -- (0.961,1.730) -- (0.898,1.710) -- (0.835,1.687) -- (0.771,1.662) -- (0.708,1.636) -- (0.644,1.606) -- (0.581,1.575) -- (0.517,1.542) -- (0.454,1.506) -- (0.392,1.468) -- (0.329,1.428) -- (0.267,1.387) -- (0.267,1.387);
\draw[line width=0.7pt,blue!75!black] (0.128,1.282) -- (0.068,1.234) -- (0.045,1.214);
\draw[line width=0.7pt,blue!75!black] (-0.043,1.137) -- (-0.100,1.083) -- (-0.155,1.027) -- (-0.210,0.970) -- (-0.264,0.911) -- (-0.316,0.851) -- (-0.367,0.789) -- (-0.416,0.725) -- (-0.465,0.661) -- (-0.511,0.594) -- (-0.556,0.527) -- (-0.600,0.459) -- (-0.641,0.389) -- (-0.681,0.318) -- (-0.720,0.247) -- (-0.756,0.175) -- (-0.791,0.101) -- (-0.824,0.028) -- (-0.855,-0.047) -- (-0.884,-0.122) -- (-0.911,-0.197) -- (-0.936,-0.273) -- (-0.959,-0.349) -- (-0.980,-0.425) -- (-0.999,-0.501) -- (-1.016,-0.577) -- (-1.031,-0.653) -- (-1.043,-0.729) -- (-1.054,-0.805) -- (-1.063,-0.880) -- (-1.069,-0.955) -- (-1.074,-1.029) -- (-1.077,-1.103) -- (-1.077,-1.175) -- (-1.076,-1.248) -- (-1.072,-1.319) -- (-1.067,-1.389) -- (-1.059,-1.458) -- (-1.050,-1.526) -- (-1.039,-1.593) -- (-1.026,-1.658) -- (-1.012,-1.722) -- (-0.995,-1.785) -- (-0.977,-1.846) -- (-0.957,-1.905) -- (-0.936,-1.963) -- (-0.913,-2.019) -- (-0.889,-2.074) -- (-0.863,-2.126) -- (-0.836,-2.176) -- (-0.808,-2.225) -- (-0.778,-2.271) -- (-0.748,-2.316) -- (-0.716,-2.358) -- (-0.684,-2.398) -- (-0.650,-2.437) -- (-0.616,-2.473) -- (-0.582,-2.507) -- (-0.548,-2.541) -- (-0.514,-2.574) -- (-0.482,-2.609) -- (-0.452,-2.646) -- (-0.423,-2.688) -- (-0.396,-2.736) -- (-0.370,-2.792) -- (-0.346,-2.848);
\draw[line width=0.7pt,blue!75!black] (-0.249,-3.057) -- (-0.203,-3.127) -- (-0.150,-3.185) -- (-0.090,-3.227) -- (-0.026,-3.248) -- (0.039,-3.246) -- (0.102,-3.220) -- (0.161,-3.175) -- (0.213,-3.113) -- (0.257,-3.043) -- (0.294,-2.969) -- (0.326,-2.896) -- (0.354,-2.829) -- (0.380,-2.769) -- (0.407,-2.716) -- (0.434,-2.671) -- (0.464,-2.631) -- (0.495,-2.595) -- (0.527,-2.561) -- (0.561,-2.527) -- (0.595,-2.494) -- (0.630,-2.458) -- (0.664,-2.422) -- (0.697,-2.383) -- (0.729,-2.341) -- (0.760,-2.298) -- (0.790,-2.253) -- (0.819,-2.206) -- (0.847,-2.156) -- (0.874,-2.105) -- (0.899,-2.052) -- (0.923,-1.997) -- (0.945,-1.940) -- (0.965,-1.882) -- (0.985,-1.822) -- (1.002,-1.760) -- (1.018,-1.697) -- (1.032,-1.632) -- (1.044,-1.566) -- (1.054,-1.499) -- (1.063,-1.431) -- (1.069,-1.361) -- (1.074,-1.290) -- (1.076,-1.219) -- (1.077,-1.146) -- (1.076,-1.073) -- (1.072,-0.999) -- (1.067,-0.925) -- (1.067,-0.925);
\draw[line width=0.7pt,blue!75!black] (1.047,-0.752) -- (1.035,-0.676) -- (1.029,-0.646);
\draw[line width=0.7pt,blue!75!black] (1.006,-0.531) -- (0.988,-0.455) -- (0.967,-0.379) -- (0.945,-0.303) -- (0.921,-0.227) -- (0.895,-0.152) -- (0.866,-0.077) -- (0.836,-0.002) -- (0.804,0.072) -- (0.770,0.145) -- (0.735,0.218) -- (0.697,0.290) -- (0.658,0.361) -- (0.617,0.431) -- (0.574,0.500) -- (0.529,0.568) -- (0.483,0.634) -- (0.436,0.700) -- (0.387,0.764) -- (0.336,0.826) -- (0.285,0.887) -- (0.232,0.947) -- (0.177,1.005) -- (0.122,1.061) -- (0.066,1.115) -- (0.008,1.168) -- (-0.050,1.219) -- (-0.110,1.268) -- (-0.170,1.315) -- (-0.231,1.360) -- (-0.292,1.404) -- (-0.354,1.445) -- (-0.417,1.484) -- (-0.479,1.521) -- (-0.543,1.555) -- (-0.606,1.588) -- (-0.669,1.618) -- (-0.733,1.647) -- (-0.796,1.673) -- (-0.860,1.696) -- (-0.923,1.718) -- (-0.986,1.737) -- (-1.048,1.754) -- (-1.110,1.769) -- (-1.172,1.782) -- (-1.232,1.792) -- (-1.292,1.800) -- (-1.351,1.807) -- (-1.410,1.811) -- (-1.467,1.812) -- (-1.523,1.812) -- (-1.578,1.810) -- (-1.632,1.806) -- (-1.684,1.799) -- (-1.735,1.791) -- (-1.785,1.781) -- (-1.833,1.770) -- (-1.881,1.757) -- (-1.927,1.745) -- (-1.972,1.732) -- (-2.018,1.722) -- (-2.066,1.714) -- (-2.117,1.711) -- (-2.172,1.711) -- (-2.233,1.716) -- (-2.294,1.724);
\draw[line width=0.7pt,blue!75!black] (-2.523,1.744) -- (-2.606,1.739) -- (-2.683,1.722) -- (-2.750,1.692) -- (-2.800,1.647) -- (-2.830,1.589) -- (-2.840,1.521) -- (-2.830,1.448) -- (-2.803,1.372) -- (-2.764,1.299) -- (-2.718,1.229) -- (-2.671,1.166) -- (-2.627,1.108) -- (-2.588,1.055) -- (-2.556,1.006) -- (-2.530,0.959) -- (-2.510,0.914) -- (-2.495,0.869) -- (-2.481,0.824) -- (-2.469,0.778) -- (-2.457,0.731) -- (-2.444,0.684) -- (-2.429,0.636) -- (-2.412,0.588) -- (-2.392,0.539) -- (-2.370,0.491) -- (-2.346,0.442) -- (-2.320,0.393) -- (-2.291,0.345) -- (-2.260,0.296) -- (-2.227,0.248) -- (-2.191,0.200) -- (-2.153,0.152) -- (-2.112,0.105) -- (-2.070,0.058) -- (-2.025,0.012) -- (-1.978,-0.033) -- (-1.929,-0.077) -- (-1.878,-0.121) -- (-1.825,-0.163) -- (-1.770,-0.205) -- (-1.713,-0.245) -- (-1.654,-0.285) -- (-1.594,-0.323) -- (-1.531,-0.360) -- (-1.467,-0.395) -- (-1.402,-0.429) -- (-1.334,-0.462) -- (-1.334,-0.462);
\draw[line width=0.7pt,blue!75!black] (-1.174,-0.531) -- (-1.103,-0.558) -- (-1.074,-0.568);
\draw[line width=0.7pt,blue!75!black] (-0.963,-0.605) -- (-0.888,-0.628) -- (-0.812,-0.648) -- (-0.735,-0.667) -- (-0.657,-0.684) -- (-0.579,-0.699) -- (-0.500,-0.712) -- (-0.420,-0.723) -- (-0.340,-0.733) -- (-0.259,-0.740) -- (-0.178,-0.745) -- (-0.097,-0.749) -- (-0.016,-0.750) -- (0.065,-0.749) -- (0.146,-0.747) -- (0.227,-0.742) -- (0.308,-0.736) -- (0.388,-0.727) -- (0.468,-0.717) -- (0.547,-0.704) -- (0.626,-0.690) -- (0.704,-0.674) -- (0.781,-0.656) -- (0.858,-0.636) -- (0.933,-0.614) -- (1.008,-0.591) -- (1.081,-0.566) -- (1.153,-0.539) -- (1.224,-0.511) -- (1.293,-0.480) -- (1.362,-0.449) -- (1.428,-0.416) -- (1.493,-0.381) -- (1.557,-0.345) -- (1.618,-0.308) -- (1.678,-0.269) -- (1.736,-0.229) -- (1.792,-0.189) -- (1.847,-0.147) -- (1.899,-0.104) -- (1.949,-0.060) -- (1.997,-0.015) -- (2.043,0.031) -- (2.087,0.077) -- (2.129,0.124) -- (2.168,0.171) -- (2.205,0.219) -- (2.240,0.267) -- (2.273,0.315) -- (2.303,0.364) -- (2.331,0.413) -- (2.356,0.462) -- (2.379,0.510) -- (2.400,0.559) -- (2.419,0.607) -- (2.435,0.655) -- (2.449,0.703) -- (2.462,0.750) -- (2.474,0.796) -- (2.486,0.842) -- (2.500,0.887) -- (2.518,0.932) -- (2.540,0.978) -- (2.568,1.025) -- (2.603,1.076) -- (2.640,1.125);
\draw[line width=0.9pt,orange!90!black] (-1.184,-1.710) -- (-1.159,-1.710) -- (-1.135,-1.711) -- (-1.112,-1.714) -- (-1.091,-1.719) -- (-1.070,-1.726) -- (-1.052,-1.734) -- (-1.035,-1.744) -- (-1.021,-1.756) -- (-1.009,-1.768) -- (-0.999,-1.782) -- (-0.992,-1.797) -- (-0.988,-1.812) -- (-0.986,-1.828) -- (-0.987,-1.845) -- (-0.990,-1.862) -- (-0.996,-1.880) -- (-1.005,-1.897) -- (-1.016,-1.914) -- (-1.029,-1.930) -- (-1.045,-1.946) -- (-1.063,-1.961) -- (-1.082,-1.975) -- (-1.103,-1.988) -- (-1.126,-2.000) -- (-1.150,-2.010) -- (-1.174,-2.019) -- (-1.199,-2.026) -- (-1.225,-2.032) -- (-1.250,-2.036) -- (-1.276,-2.038) -- (-1.300,-2.038) -- (-1.324,-2.037) -- (-1.347,-2.033) -- (-1.369,-2.028) -- (-1.389,-2.022) -- (-1.408,-2.013) -- (-1.424,-2.004) -- (-1.438,-1.992) -- (-1.451,-1.980) -- (-1.460,-1.966) -- (-1.467,-1.951) -- (-1.472,-1.936) -- (-1.474,-1.919) -- (-1.473,-1.903) -- (-1.469,-1.886) -- (-1.463,-1.868) -- (-1.455,-1.851) -- (-1.444,-1.834) -- (-1.430,-1.818) -- (-1.414,-1.802) -- (-1.397,-1.787) -- (-1.377,-1.773) -- (-1.356,-1.760) -- (-1.347,-1.755);
\draw[line width=1.5pt,-{Stealth[length=7pt]}] (1.084,2.019) -- (1.000,2.000);
\draw[line width=0.7pt,blue!75!black,-{Stealth[length=5pt]}] (1.135,1.774) -- (1.061,1.757);
\draw[line width=0.9pt,orange!90!black,-{Stealth[length=4.5pt]}] (-1.029,-1.930) -- (-1.048,-1.948);
\fill (-0.990,-1.804) circle (0.05);
\node at (1.006,2.391) {$K$};
\node[blue!75!black] at (1.205,1.442) {$\lambda$};
\node[orange!90!black] at (-1.739,-2.022) {$\mu$};
\end{tikzpicture}
\caption{The positive meridian $\mu$ and the preferred longitude $\lambda$ of the right-handed trefoil $K$, as in~\cite[\S4.6]{SW}. They meet once on the boundary torus, at the marked point. By the definition~\eqref{eq-linking}, the three crossings of $K$ contribute $3$ to $\lk(\lambda,K)$, and the three full twists of $\lambda$ around $K$ contribute $-3$, so $\lk(\lambda,K)=0$. For a knot, the page slope is $\beta=\lambda$.}\label{fig:trefoil}
\end{figure}
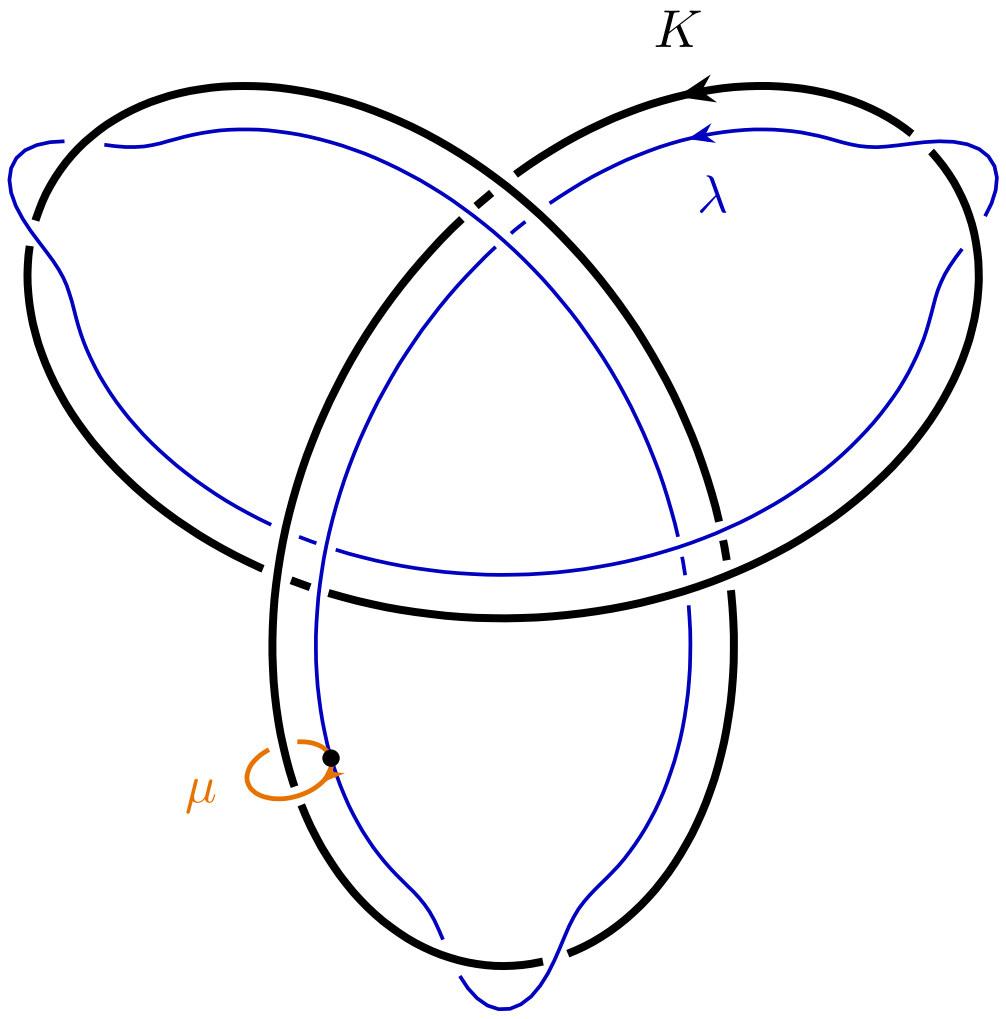

We now define the two standard curves on the $i$-th boundary torus $\dd_iM_L$. Recall that $\lk(\cdot,\cdot)$ is the linking number~\eqref{eq-linking} of two disjoint oriented closed curves in $S^3$. If $\delta$ is the oriented boundary of a compact oriented surface in $S^3$, then $\lk(\delta,\delta')$ is also the algebraic intersection number of this surface with $\delta'$.
\begin{enumerate}[label={\rm (\arabic*)}]
\item The \textbf{positive meridian} $\mu_i$ of $L_i$ is the simple closed curve on $\dd_iM_L$ which bounds a disk in the removed neighborhood of $L_i$ and is oriented such that $\lk(\mu_i,L_i)=1$.
\item The \textbf{preferred longitude} $\lambda_i$ of $L_i$ is the simple closed curve on $\dd_iM_L$ which is parallel to $L_i$ in the removed neighborhood of $L_i$, with the same orientation, and satisfies $\lk(\lambda_i,L_i)=0$.
\end{enumerate}
These curves are determined by $L$ up to isotopy, and their classes form a basis of $H_1(\dd_iM_L;\Z)$; see Figure~\ref{fig:trefoil}. We use the same definitions for every link in $S^3$, fibered or not.
 
The bundle projection $M_L\to S^1$ induces a homomorphism $\xi\colon H_1(M_L;\Z)\to H_1(S^1;\Z)=\Z$, which we call the \textbf{fibration class}. The value of $\xi$ on a curve is its \textbf{bundle degree}. We have, by~\cite[\S4.6, equation~(4.9)]{SW},
\begin{align}\label{eq-page-slope}
\xi(\mu_i)=1,\qquad\xi(\lambda_i)=\lk_i:=\sum_{j\ne i}\lk(L_i,L_j),\qquad\beta_i=\lambda_i-\lk_i\mu_i .
\end{align}
The linking numbers are defined in~\eqref{eq-linking}, and the last equation holds in the first homology group $H_1(\dd_iM_L;\Z)$ of the $i$-th boundary torus. We always use the ordered pairs $(\mu_i,\beta_i)$, whose intersection signs are consistent.
 
We now recall the QHTI from~\cite[\S4]{SW}. Since $S^3\setminus L$ is the mapping torus of $\varphi$, its complete hyperbolic structure gives a $\varphi$-invariant framed ${\rm PGL}_n(\C)$-local system on $\fS$, namely $\gamma_n(\varphi)$ of \S\ref{subsec-intertwiner}; see~\cite[Proposition~3.3]{SW}. We deform it. We consider the representations of $\pi_1(S^3\setminus L)$ in ${\rm PGL}_n(\C)$ which are close to the composition of the holonomy representation of the complete structure with the principal homomorphism, together with a flag at each boundary torus which is invariant under the peripheral subgroup and close to the given one. Up to conjugation, these pairs form a family, called the \textbf{framed geometric branch}. The restriction of each pair to $\pi_1(\fS)$ is a $\varphi$-invariant framed local system on $\fS$; see~\cite[\S4.3 and \S4.7]{SW}. Indeed, $S^3\setminus L$ is the mapping torus of $\varphi$, so there is an element $\mathsf t\in\pi_1(S^3\setminus L)$ with $\mathsf t\mathsf g\mathsf t^{-1}=\varphi_*(\mathsf g)$ for all $\mathsf g\in\pi_1(\fS)$. The matrix which represents $\mathsf t$ conjugates the restriction to its composition with $\varphi_*$, and it is compatible with the flags.
 
For a member of this family, let $\beta_{i1},\dots,\beta_{in}$ be the eigenvalues of a matrix representing the holonomy of $\beta_i$, in the order given by the invariant flag $(\mathsf{Fl}_{ia})_{0\le a\le n}$ at the $i$-th cusp. This means that the matrix acts on the line $\mathsf{Fl}_{ia}/\mathsf{Fl}_{i,a-1}$ by the scalar $\beta_{ia}$. For an admissible prime $p\nmid2n$, we put
\begin{align}\label{eq-U}
U_{ia}=\log(\beta_{ia}/\beta_{i,a+1}),\qquad s_{ia}=\exp(U_{ia}/p),\qquad\omega=\exp(2\pi\mathrm i/p),\qquad1\le i\le c,\ 1\le a<n.
\end{align}
The quotients do not depend on the choice of the matrix. At the complete structure, the holonomy of $\beta_i$ is represented by a unipotent matrix, so all the quotients are equal to one. We choose the branch of the logarithm with $\log1=0$. So the numbers $U_{ia}$ are zero at the complete structure, and $U=(U_{ia})\in\C^{c(n-1)}$ is a coordinate on the framed geometric branch, by~\cite[Lemma~4.7]{SW}: for every small $U$, there is exactly one member of the family with these eigenvalue quotients. We denote the corresponding $\varphi$-invariant framed local system on $\fS$ by $\gamma(U)$. So $\gamma(0)=\gamma_n(\varphi)$.
 
We can now apply \S\ref{subsec-intertwiner} to $\gamma(U)$. The puncture monomials of $\gamma(U)$ have the values $x^{\mathbf d_{ia}}=\beta_{ia}/\beta_{i,a+1}=\exp U_{ia}$, by~\cite[Lemma~4.6]{SW} and~\eqref{eq-U}. Since $s_{ia}^p=\exp U_{ia}$, the numbers $s=(s_{ia})$ are puncture weights for $\gamma(U)$. They are $\varphi$-invariant, since $\varphi$ fixes every puncture. We fix a sequence of flips from $\cT$ to $\varphi\cT$, and let $\cC$ be the component which contains it. So we obtain the intertwiner $\Lambda^\omega_{\varphi;\gamma(U),\cC,s}$ in~\eqref{eq-intertwiner}. The \textbf{QHTI} of $L$ of rank $n$ at $p$ is the germ at $0\in\C^{c(n-1)}$ of the function
\begin{align}\label{eq-germ}
T^L_{n,p}(U)=\bigl|\tr\Lambda^\omega_{\varphi;\gamma(U),\cC,s}\bigr|^2 .
\end{align}
The intertwiner on the right-hand side was denoted by $\Lambda^L_{n,p}(U)$ in~\eqref{eq-intro-germ}.
The word germ means that we identify two functions if they agree near $0$.
We also write $T_{n,p}$ if the link is clear. By~\cite[Lemma~4.9]{SW}, one can choose the intertwiners such that they depend holomorphically on $U$ near $0$. So there is a holomorphic function $\Theta$ near $0$ with
\begin{align}\label{eq-holomorphic-square}
T_{n,p}(U)=|\Theta(U)|^2=\Theta(U)\,\overline{\Theta(U)} .
\end{align}
In particular, $T_{n,p}$ is real analytic. This is the reason why we take the square of the absolute value. 
 
Let
\[
\cQ(\fS,\varphi)=(T_{n,p})_{n\ge2,\ p\nmid2n}
\]
be the family of all these germs, together with the ordering of the punctures. It is natural under orientation-preserving bundle isomorphisms which preserve the orientation of the base and the ordering of the cusps, by~\cite[Theorem~4.2 and Lemma~4.9]{SW}. In particular, it does not depend on a parametrization of the boundary of a compact page.
 
The construction only uses the fibration, and not the embedding of the exterior into $S^3$. So we consider more generally a hyperbolic link exterior $M$ in $S^3$ with any fibration over the circle whose fibers are connected and have exactly one boundary circle on each boundary torus. We also call its fibers compact pages, and we define the page slopes $\beta_i$, the fibration class, the bundle degree and the germs $T_{n,p}$ in the same way. The following theorem is the main input from~\cite{SW}. It is Theorem~\ref{thm:intro-input} of the introduction in a more precise form.
 
\begin{theorem}[{\cite[Theorem~B and Corollary~8.2]{SW}}]\label{thm:input}
Let $M$ and $M'$ be hyperbolic link exteriors in the oriented $S^3$ with fibrations as above. Fix a bijection of their cusps. Let $\cN\subset\{2,3,\dots\}$ be a set with the following property: for every $\ell\ge1$ there is an integer $n_\ell\ge2$ such that $n_\ell,n_\ell+1,\dots,n_\ell+\ell-1$ all belong to $\cN$. Suppose that for every $n\in\cN$ there are infinitely many primes $p\nmid2n$, which may depend on $n$, such that the germs~\eqref{eq-germ} of $M$ and $M'$ agree. Then there is an orientation-preserving isometry from $M$ to $M'$ which respects the bijection of the cusps and takes $\beta_i$ to $\pm\beta'_i$ for every $i$.
\end{theorem}
 
The germs are compared on a neighborhood of $0$ in the real vector space underlying $\C^{c(n-1)}$. In particular, all directions at all cusps occur in the same germ.
 
\subsection{Dehn filling}\label{subsec-dehn}
 
Let $M$ be a compact oriented three-manifold, and let $\alpha$ be a slope on a boundary torus of $M$. The \textbf{Dehn filling} of $M$ along $\alpha$ is the manifold obtained by gluing a solid torus to $M$ along this boundary torus, such that the boundary of a meridian disk of the solid torus is glued to $\alpha$. It is oriented by the orientation of $M$, and up to orientation-preserving homeomorphism it depends only on $M$ and $\alpha$; see~\cite[\S5.3]{GSt}. If we fill several boundary tori, then we choose one slope on each of them. The \textbf{core} of a solid torus $D^2\times S^1$ is the curve $\{0\}\times S^1$, and the cores of the attached solid tori are called the \textbf{cores of the filling}.
 
Let $K\subset S^3$ be a knot with positive meridian $\mu$ and preferred longitude $\lambda$. These curves are defined as in \S\ref{subsec-input}, where we do not need that $K$ is fibered or hyperbolic; see Figure~\ref{fig:trefoil}. Every slope on $\dd M_K$ has the form $\alpha=k\mu+l\lambda$ with coprime integers $k$ and $l$. We denote by $M_K(\alpha)$ the closed oriented manifold obtained by filling $M_K$ along $\alpha$. The pairs $(k,l)$ and $(-k,-l)$ give the same slope, so $M_K(\alpha)$ depends only on $K$ and on $k/l\in\Q\cup\{\infty\}$. We also write
\begin{align}\label{eq-knot-surgery}
S^3_{k/l}(K)=M_K(k\mu+l\lambda),
\end{align}
and we say that this manifold is obtained by \textbf{surgery} on $K$ with coefficient $k/l$. For example, $S^3_{1/0}(K)=S^3$, and the integral surgeries are those with $l=\pm1$. For $l=1$ we write $S^3_k(K)$.
 
A \textbf{framed link} $D=(L,\mathbf f)$ consists of a link $L=L_1\cup\dots\cup L_r$ in $S^3$ and integers $\mathbf f=(f_1,\dots,f_r)$. We allow $r=0$. The closed oriented manifold $Y_D$ is the Dehn filling of $M_L$ along the \textbf{attaching slopes}
\begin{align}\label{eq-attaching}
\alpha_i=f_i\mu_i+\lambda_i\qquad(1\le i\le r).
\end{align}
We also call $D$ an \textbf{integral surgery diagram} of $Y_D$. An \textbf{enlargement} of $L$ is a link $L^+\subset S^3$ which contains $L$ as a sublink. The \textbf{linking matrix} of $D$ is the symmetric matrix with the framings $f_i$ on the diagonal and the entries $\lk(L_i,L_j)$ for $i\ne j$, where $\lk$ is the linking number~\eqref{eq-linking}. The framings do not depend on the orientation of $L$. Two framed links are \textbf{equivalent} if there is an orientation-preserving homeomorphism of $S^3$ which takes the first link to the second one and preserves the framings, where we ignore the orientations and the order of the components. This is the same as an isotopy of framed links, since every orientation-preserving homeomorphism of $S^3$ is isotopic to the identity.
 
The \textbf{Kirby moves} are the following two moves on framed links~\cite{Kir}. The \textbf{stabilization} adds or removes a split unknot with framing $+1$ or $-1$. The \textbf{handle slide} replaces one component by its band sum with the framed parallel of another component; if the $i$-th component slides over the $j$-th one, then its new framing is $f_i+f_j+2\lk(L_i,L_j)$ or $f_i+f_j-2\lk(L_i,L_j)$, depending on the band, with the linking number~\eqref{eq-linking}. By Kirby's theorem~\cite{Kir}, we have $Y_D\cong_+Y_{D'}$ if and only if $D$ and $D'$ are related by isotopies and Kirby moves.
 
\subsection{Homeomorphisms which preserve the page slopes}\label{subsec-ambiguity}
 
Let $h$ be an orientation-preserving homeomorphism between two link exteriors with fibrations as in Theorem~\ref{thm:input}, and suppose that $h$ matches the page slopes. Since the boundary maps have determinant one in the bases $(\mu_i,\beta_i)$ and $(\mu'_i,\beta'_i)$, there are integers $m_i$ and signs $\epsilon_i$ such that
\begin{align}\label{eq-ambiguity}
h_*\beta_i=\epsilon_i\beta'_i,\qquad h_*\mu_i=\epsilon_i(\mu'_i+m_i\beta'_i),\qquad m_i\in\Z,\ \epsilon_i\in\{1,-1\}.
\end{align}
In general, the integers $m_i$ are not zero. For example, one can change a meridian of the Borromean rings in this way without changing the punctured page and the monodromy, and the result is a different link~\cite[Example~8.1]{SW}. Our next goal is a condition which implies that all $m_i$ vanish.
 
Suppose that we have chosen curves $\mu_i$ of bundle degree one on the boundary tori of $M$ such that the simultaneous filling along them is $S^3$. They are the meridians of the link formed by the cores $L_i$ of the filling, and they give a basis of $H_1(M;\Z)$. We define a matrix $\mathbf A$, which we call the \textbf{page matrix}, and a subspace $\mathcal H$ by
\begin{align}\label{eq-page-matrix}
[\beta_i]=\sum_j\mathbf A_{ji}[\mu_j],\qquad\mathcal H=\Bigl\{\mathbf x\in\R^c\ \Big|\ \sum_i\mathbf x_i=0\Bigr\}.
\end{align}
Let $\mathbf e_1,\dots,\mathbf e_c$ be the standard basis of $\R^c$, and let $\mathbf 1=\sum_{1\leq i\leq c}\mathbf e_i$. We use the standard inner product and the Euclidean norm on $\R^c$.
 
An \textbf{open book} of a closed oriented three-manifold $Y$ consists of a link $\Delta\subset Y$, called the \textbf{binding}, and a fibration of $Y\setminus\Delta$ over the circle, which is given by the angular coordinate of $D^2$ near each component of $\Delta$, where a neighborhood of the component is identified with $D^2\times S^1$. In our case, the fibration extends to an open book of $S^3$ with binding $L=L_1\cup\dots\cup L_c$. Indeed, on a boundary torus we can use the page circle and a section of degree one as coordinates. In these coordinates the bundle projection is a product projection, which extends as the angular coordinate to the complement of the core. So~\eqref{eq-page-slope} applies, and with the linking numbers~\eqref{eq-linking} we get
\begin{align}\label{eq-page-matrix-entries}
\mathbf A_{ji}=\lk(L_i,L_j)\ (j\ne i),\qquad\mathbf A_{ii}=-\lk_i,\qquad\mathbf A=\mathbf A^{\mathsf T},\qquad\mathbf A\mathbf 1=0 .
\end{align}
In particular, $\beta_i=\lambda_i+\mathbf A_{ii}\mu_i$ in the first homology group $H_1(\dd_iM;\Z)$ of the $i$-th boundary torus.
 
The next proposition gives the required condition. It says that the meridians are determined by the page slopes as soon as the inverse of the page matrix on $\mathcal H$ is sufficiently small. It is a variant of~\cite[Proposition~8.5]{SW}, where the matrix was assumed to be negative definite on $\mathcal H$. This assumption would be too restrictive here. By~\eqref{eq-page-matrix-entries}, the framing $f_i$ is a diagonal entry of $\mathbf A$, and it is the value of the quadratic form of $\mathbf A$ at the projection of the $i$-th basis vector to $\mathcal H$. So a definite form would exclude the framing zero.
 
\begin{proposition}[Rigidity of the meridians]\label{prop:meridians}
Let $c\ge3$. For each of two systems as above, suppose that $\mathbf A|_{\mathcal H}$ is invertible and that
\begin{align}\label{eq-small-inverse}
\bigl|\bigl\langle(\mathbf A|_{\mathcal H})^{-1}(\mathbf e_i-\mathbf e_j),\,\mathbf e_i-\mathbf e_j\bigr\rangle\bigr|<\tfrac12\qquad(i\ne j).
\end{align}
Then every orientation-preserving homeomorphism which matches the page slopes also matches the meridians, up to orientation. After reordering the cusps, the two page matrices are equal, and all signs $\epsilon_i$ in~\eqref{eq-ambiguity} are equal.
\end{proposition}
 
\begin{proof}
We reorder the cusps, and we put $\boldsymbol\epsilon=\diag(\epsilon_i)$ and $\mathbf m=\diag(m_i)$. In the two bases of meridians, the map induced by $h$ on first homology is $(I+\mathbf A'\mathbf m)\boldsymbol\epsilon$. Applying it to the classes of the page slopes gives
\begin{align}\label{eq-homology-relation}
\mathbf A'\boldsymbol\epsilon=(I+\mathbf A'\mathbf m)\boldsymbol\epsilon\mathbf A .
\end{align}
We apply this identity to $\mathbf 1$. Since the kernel of $\mathbf A'$ is $\R\mathbf 1$, we get $\boldsymbol\epsilon=\pm I$. We cancel the common sign, and we obtain $\mathbf A'-\mathbf A=\mathbf A'\mathbf m\mathbf A$. Let $\mathrm{pr}$ be the orthogonal projection onto $\mathcal H$. Since $\mathbf A'$ kills the component of a vector along $\mathbf 1$, multiplying with the two inverses on $\mathcal H$ gives
\begin{align}\label{eq-inverse-difference}
(\mathbf A|_{\mathcal H})^{-1}-(\mathbf A'|_{\mathcal H})^{-1}=\mathrm{pr}\,\mathbf m|_{\mathcal H}.
\end{align}
The quadratic form of the right-hand side takes the value $m_i+m_j$ at $\mathbf e_i-\mathbf e_j$. By~\eqref{eq-small-inverse}, this value has absolute value less than one. It is an integer, so $m_i+m_j=0$ for all $i\ne j$. For three different indices $i,j,j'$ we get
\[
2m_i=(m_i+m_j)+(m_i+m_{j'})-(m_j+m_{j'})=0 .
\]
Hence all $m_i$ vanish, and~\eqref{eq-homology-relation} gives $\mathbf A=\mathbf A'$.
\end{proof}
 
Since $\|\mathbf e_i-\mathbf e_j\|^2=2$, the condition~\eqref{eq-small-inverse} follows from the estimate
\begin{align}\label{eq-norm-bound}
\|(\mathbf A|_{\mathcal H})^{-1}\|<\tfrac14
\end{align}
for the operator norm. This is the form in which we verify it in \S\ref{sec-realization}.
 
\subsection{Admissible pages}\label{subsec-test}
 
We now use the page matrix to decide which cusps will be filled along the page slope. In the construction of \S\ref{sec-realization}, the diagonal entries of $\mathbf A$ which belong to the surgery link are the fixed framings, while all other diagonal entries are large. To separate the two types, we put
\begin{align}\label{eq-active}
\|\mathbf A\|_{\max}=\max_{i,j}|\mathbf A_{ij}|,\qquad\mathrm{Act}(\mathbf A)=\bigl\{i\ \big|\ \mathbf A_{ii}^2<\|\mathbf A\|_{\max}\bigr\}.
\end{align}
The precise form of the threshold is not important. We only need that it separates bounded entries from entries of linear growth.
 
\begin{definition}\label{def:admissible-page}
Let $M$ be a compact oriented three-manifold with $c\ge3$ boundary tori, whose interior is hyperbolic of finite volume, and let $M$ be fibered over the oriented circle with connected fibers which have exactly one boundary circle on each boundary torus. The page of $M$ is called \textbf{admissible} if there are curves $\mu_i$ of bundle degree one on the boundary tori such that the filling along them, which we call the \textbf{meridional filling}, is $S^3$, and such that the page matrix satisfies the conditions of Proposition~\ref{prop:meridians}. The indices in $\mathrm{Act}(\mathbf A)$ and the corresponding cusps are called \textbf{active}, and the other ones are called \textbf{auxiliary}. We associate to an admissible page the slopes and the framed link
\begin{align}\label{eq-page-data}
\alpha_i(M)=\begin{cases}\beta_i&\text{if $i$ is active},\\\mu_i&\text{if $i$ is auxiliary},\end{cases}\qquad D(M)=\bigl(L_i,\mathbf A_{ii}\bigr)_{i\in\mathrm{Act}(\mathbf A)},
\end{align}
where $L_i\subset S^3$ is the core of the filling along $\mu_i$.
\end{definition}
 
The curves $\mu_i$ are not part of the data of an admissible page, but they are determined by it. Indeed, if we apply Proposition~\ref{prop:meridians} to the identity map of $M$ and to two choices of the curves $\mu_i$, then we see that the two choices define the same slopes. Their orientations are determined by the bundle degree. So $\alpha_i(M)$ and $D(M)$ are well defined, where $D(M)$ is considered up to equivalence of framed links in the oriented $S^3$.
 
\begin{lemma}\label{lem:page-filling}
Let $M$ and $M'$ have admissible pages.
\begin{enumerate}[label={\rm (\arabic*)}]
\item The filling of $M$ along the slopes $\alpha_i(M)$ is $Y_{D(M)}$.
\item Every orientation-preserving homeomorphism $M\to M'$ which matches the page slopes extends over the solid tori of the meridional fillings to a homeomorphism of $S^3$ which takes $D(M)$ to $D(M')$ as framed links.
\end{enumerate}
\end{lemma}
 
\begin{proof}
(1) Filling the auxiliary cusps along their meridians erases the components $L_i$ for these cusps. The preferred longitude of an active component is the parallel curve in $S^3$ whose linking number~\eqref{eq-linking} with this component is zero, and it does not change when we erase other components. By~\eqref{eq-page-matrix-entries}, we have $\beta_i=\mathbf A_{ii}\mu_i+\lambda_i$ in the first homology group of the boundary torus of an active cusp, and this is the attaching slope for the framing $\mathbf A_{ii}$.
 
(2) By Proposition~\ref{prop:meridians}, the homeomorphism matches the meridians. So it extends over the solid tori and takes cores to cores. The page matrices agree, so by~\eqref{eq-active} active components are taken to active components, with the same framings.
\end{proof}

\section{Realizing a surgery diagram}\label{sec-realization}
 
In this section we prove Theorem~\ref{thmRealization}. By Proposition~\ref{prop:meridians}, property (2) in the theorem holds for every link whose page is admissible with respect to the meridians of the link. So it remains to construct enlargements with an admissible page and with the given attaching slopes as page slopes. The difficulty is that the diagonal entries of the page matrix on the components of $L$ are prescribed, so we cannot make them large. Instead, we make the entries large which connect the components of $L$ with a second collection of components. In \S\ref{subsec-adding} we recall how to add a component with prescribed linking numbers~\eqref{eq-linking}. In \S\ref{subsec-enlargement} we construct a sequence of enlargements, and in \S\ref{subsec-estimate} we estimate the inverse of the page matrix and complete the proof. In \S\ref{subsec-five} we give an explicit example with five components.
 
\subsection{Adding a component}\label{subsec-adding}
 
We use two results of Detcherry and Kalfagianni~\cite{DK}. By~\cite[Theorem~4.1]{DK}, every link is a sublink of a hyperbolic link. Now let $L$ be an arbitrary hyperbolic link which is presented as an oriented closed braid. By the construction of Stallings in~\cite[\S4.1, item~(2)]{DK}, one can add an unknotted component with arbitrarily prescribed linking numbers~\eqref{eq-linking} with the components of $L$, such that the resulting closed braid is homogeneous. It is fibered by~\cite{Sta}. By~\cite[Definition~4.2 and Proposition~4.6]{DK}, the new link is hyperbolic if the vector of the prescribed linking numbers is primitive and if the added circle is not freely homotopic into a boundary torus of $M_L$. The next lemma gives a sufficient condition for the latter property in first homology.
 
\begin{lemma}\label{lem:nonperipheral}
Let $L_0$ be a sublink of $L$ with $\widetilde r$ components. For an additional component $\widehat K$, let $\mathbf u(\widehat K)\in\Z^{\widetilde r}$ be the vector of its linking numbers~\eqref{eq-linking} with the components of $L_0$. Let $H_1(M_L;\Q)\to\Q^{\widetilde r}$ be the projection to the coordinates of the meridians of $L_0$.
\begin{enumerate}[label={\rm (\arabic*)}]
\item If $\mathbf u(\widehat K)$ does not lie in the image of the first homology of any boundary torus of $M_L$, then $\widehat K$ is not freely homotopic into a boundary torus of $M_L$.
\item If $\widehat K$ has been added to $L$, then the image of the first homology of its boundary torus is spanned by $\mathbf u(\widehat K)$, and the images for the boundary tori of $M_L$ do not change.
\end{enumerate}
\end{lemma}
 
\begin{proof}
An element of $\pi_1(M_L)$ which is conjugate into a peripheral subgroup has its homology class in the image of the first homology of the boundary torus. This proves (1). The projection is induced by the meridional filling of all components outside $L_0$. It kills the meridian of $\widehat K$, and it takes its longitude to $\mathbf u(\widehat K)$. On the old boundary tori it factors through the old exterior. This proves (2).
\end{proof}
 
\subsection{A sequence of enlargements}\label{subsec-enlargement}
 
Let $D=(L,\mathbf f)$ be a framed link, where $L$ has $r\ge0$ components. We first add at least five components to $L$, and then we apply~\cite[Theorem~4.1]{DK}. So we obtain a hyperbolic link
\[
\widehat L=L\cup\widetilde L,\qquad\widetilde L=\widetilde L_1\cup\dots\cup\widetilde L_{\widetilde r},\qquad \widetilde r\ge5 .
\]
We present $\widehat L$ as a closed braid and use the braid orientations. Let $\mathsf b_i$ be the sum of the linking numbers~\eqref{eq-linking} of $L_i$ with all other components of $\widehat L$. Let $\mathcal E$ be the finite collection of the images of the first homology of the boundary tori of $M_{\widehat L}$ in $\Q^{\widetilde r}$, as in Lemma~\ref{lem:nonperipheral} for the sublink $\widetilde L$. Each of these subspaces has dimension at most two.
 
\emph{Choice of the linking numbers.} We choose vectors $\mathbf u_1,\dots,\mathbf u_r\in\Z^{\widetilde r}$ with positive entries and first entry one, which do not lie in any subspace in $\mathcal E$ and which are pairwise nonproportional. Then we choose a vector
\[
\mathbf h=(1,2,\mathbf h_3,\dots,\mathbf h_{\widetilde r})\in\Z^{\widetilde r}
\]
with positive entries and $\sum_j\mathbf h_j>r$, which does not lie in any subspace in $\mathcal E$ and not on any of the lines $\Q\mathbf u_i$. These choices are possible. Indeed, the vectors with first entry one form an affine space of dimension $\widetilde r-1$, and those with first two entries $1,2$ form an affine space of dimension $\widetilde r-2$. Both dimensions are greater than two, so the subspaces which we have to avoid intersect these affine spaces in proper affine subspaces. A finite union of proper affine subspaces does not contain all points with positive integral coordinates. To see this, one takes the product of one nonzero affine equation for each subspace, and uses induction on the number of variables to find a point of the grid where the product is not zero.
 
\emph{The added components.} For every positive integer $R$, we add $r+1$ components to $\widehat L$, one after the other, by the construction of \S\ref{subsec-adding}.
\begin{enumerate}[label={\rm (\arabic*)}]
\item We add $\widehat K_1,\dots,\widehat K_r$ in this order, with the linking numbers
\[
\lk(\widehat K_i,L_i)=R,\qquad\lk(\widehat K_i,L_j)=0\ (j\ne i),\qquad\lk(\widehat K_i,\widetilde L_j)=\mathbf u_{ij},\qquad\lk(\widehat K_i,\widehat K_j)=0\ (j<i),
\]
where $\mathbf u_{ij}$ is the $j$-th entry of $\mathbf u_i$. The vector of the linking numbers is primitive, since $\mathbf u_{i1}=1$. By Lemma~\ref{lem:nonperipheral} and the choice of $\mathbf u_i$, the new component is not freely homotopic into an old boundary torus, including those of $\widehat K_1,\dots,\widehat K_{i-1}$.
\item We add one last component $\widehat C$ with the linking numbers
\begin{align}\label{eq-last-component}
\lk(\widehat C,L_i)=-R-\mathsf b_i-f_i,\qquad\lk(\widehat C,\widehat K_i)=0,\qquad\lk(\widehat C,\widetilde L_j)=R\,\mathbf h_j+1 .
\end{align}
The entries $R+1$ and $2R+1$ are coprime, so the vector of the linking numbers is primitive. The vector $R\mathbf h+\mathbf 1$ does not lie in any of the subspaces in $\mathcal E$ or on any of the lines $\Q\mathbf u_i$ if $R$ is sufficiently large, since its direction $\mathbf h$ does not lie in them.
\end{enumerate}
In every step, the previous oriented link is a sublink of the new closed braid, so the construction can be repeated. The final link
\[
L^+(R)=L\cup\widehat K_1\cup\dots\cup\widehat K_r\cup\widetilde L\cup\widehat C
\]
is a fibered hyperbolic link for every sufficiently large $R$. For a component $L_i$ of the original link, the sum of the linking numbers is
\begin{align}\label{eq-prescribed}
\lk_{L_i}=\mathsf b_i+R+(-R-\mathsf b_i-f_i)=-f_i,\qquad\text{so that}\qquad\beta_{L_i}=\lambda_i+f_i\mu_i=\alpha_i .
\end{align}
The two terms of order $R$ cancel at $L_i$; see Figure~\ref{fig:linking}.
 
\begin{figure}[h]
\centering
\begin{tikzpicture}
\tikzset{n/.style={circle,draw,inner sep=1pt,minimum size=22pt}}
\node[n] (K) at (0,2.2) {$\widehat K_i$};\node[n] (R) at (5,2.2) {$\widetilde L_j$};
\node[n,line width=1.2pt] (L) at (0,0) {$L_i$};\node[n] (C) at (5,0) {$\widehat C$};
\draw (K)--(R) node[midway,above] {$\mathbf u_{ij}$};
\draw[line width=1.1pt] (K)--(L) node[midway,left] {$R$};
\draw[line width=1.1pt] (L)--(C) node[midway,below] {$-R-\mathsf b_i-f_i$};
\draw[line width=1.1pt] (R)--(C) node[midway,right] {$R\mathbf h_j+1$};
\draw[dashed] (L)--(R) node[midway,above left=-2pt] {fixed};
\node[right] at (7.1,2.1) {$\mathbf A_{L_iL_i}=f_i$};
\node[right] at (7.1,1.4) {$\mathbf A_{\widehat K_i\widehat K_i}=-R+O(1)$};
\node[right] at (7.1,0.7) {$\mathbf A_{\widetilde L_j\widetilde L_j}=-R\mathbf h_j+O(1)$};
\node[right] at (7.1,0) {$\mathbf A_{\widehat C\widehat C}=R\bigl(r-\sum_j\mathbf h_j\bigr)+O(1)$};
\end{tikzpicture}
\caption{The linking numbers~\eqref{eq-linking} for one component $L_i$ of the surgery link and one component $\widetilde L_j$. There is one component $\widehat K_i$ for each $L_i$, and one component $\widehat C$ for the whole diagram. The thick lines have linking numbers of order $R$. On the right are the diagonal entries of the page matrix.}\label{fig:linking}
\end{figure}
 
\subsection{The inverse of the page matrix}\label{subsec-estimate}
 
We can now prove Theorem~\ref{thmRealization}, in the following stronger form. It also compares the exteriors of two different links, and it shows that the framed link $(L,\mathbf f)$ can be read off from the page. We need this in \S\ref{sec-drilling}.
 
\begin{theorem}[Realization]\label{thm:realization}
Let $D=(L,\mathbf f)$ be a framed link in $S^3$. For every sufficiently large $R$, the link $L^+(R)$ is a fibered hyperbolic link with an admissible page, its active components are exactly the components of $L$, and its page slope on every $L_i$ is $\alpha_i$. In particular, $D(M_{L^+(R)})=D$. If $L^+$ and $(L')^+$ are enlargements of two framed links $D$ and $D'$ with these properties, then every orientation-preserving homeomorphism $M_{L^+}\to M_{(L')^+}$ which takes page slopes to page slopes extends over the meridional fillings to an equivalence of the framed links $D$ and $D'$.
\end{theorem}
 
\begin{proof}
The assertion on two enlargements is Lemma~\ref{lem:page-filling}~(2). For $L^+=(L')^+$ it implies property (2) of Theorem~\ref{thmRealization}. The page slopes on $L$ are given by~\eqref{eq-prescribed}. It remains to show that the page of $L^+(R)$ is admissible, with the given meridians, and to find the active components.
 
\emph{The leading part.} Let $\mathbf A(R)$ be the page matrix of $L^+(R)$, where we order the components as $L,\widehat K,\widetilde L,\widehat C$. By construction, $\mathbf A(R)=R\mathbf A_0+\mathbf A_1$ with fixed symmetric matrices $\mathbf A_0$ and $\mathbf A_1$ whose rows have sum zero. If we delete the last row and the last column of $\mathbf A_0$, then we obtain
\begin{align}\label{eq-leading-matrix}
\mathbf M_0=\begin{pmatrix}0&I_r&0\\I_r&-I_r&0\\0&0&-\diag(\mathbf h_1,\dots,\mathbf h_{\widetilde r})\end{pmatrix}.
\end{align}
This matrix is nonsingular. Since $\mathbf A_0\mathbf 1=0$, the kernel of $\mathbf A_0$ is exactly $\R\mathbf 1$.
 
\emph{The estimate.} Let $\sigma_{\min}>0$ be the smallest singular value of $\mathbf A_0|_{\mathcal H}$. By the triangle inequality for $\mathbf A(R)\mathbf x$ with $\mathbf x\in\mathcal H$, we have
\begin{align}\label{eq-inverse-estimate}
\|(\mathbf A(R)|_{\mathcal H})^{-1}\|\le(R\sigma_{\min}-\|\mathbf A_1\|)^{-1}\qquad\text{if }R\sigma_{\min}>\|\mathbf A_1\| .
\end{align}
So~\eqref{eq-norm-bound} holds for all sufficiently large $R$. In fact, $\sigma_{\min}\ge(\sqrt5-1)/2$, independently of the diagram. To see this, let $\mathrm{del}$ be the map which deletes the last coordinate. Then
\[
(\mathbf A_0|_{\mathcal H})^{-1}=\mathrm{pr}\,\mathrm{del}^{\mathsf T}\,\mathbf M_0^{-1}\,\mathrm{del}|_{\mathcal H}.
\]
Indeed, we solve the equation $\mathbf A_0\mathbf y=\mathbf x$ with last coordinate zero and subtract the mean; the last equation of the system holds since both sides have coordinate sum zero. The inverse of $\mathbf M_0$ consists of the blocks $\bigl(\begin{smallmatrix}1&1\\1&0\end{smallmatrix}\bigr)$ of norm $(1+\sqrt5)/2$ and of the entries $-1/\mathbf h_j$ of absolute value at most one. Hence $\|(\mathbf A_0|_{\mathcal H})^{-1}\|\le(1+\sqrt5)/2$.
 
\emph{The active components.} The diagonal entries of $\mathbf A(R)$ on $L$ are the fixed numbers $f_i$. The leading coefficients of the other diagonal entries, on $\widehat K_i$, $\widetilde L_j$ and $\widehat C$, are
\[
-1,\qquad-\mathbf h_j,\qquad r-\sum_j\mathbf h_j ,
\]
and all of them are nonzero. Since $\|\mathbf A(R)\|_{\max}$ grows linearly in $R$, the squares of these diagonal entries exceed it for large $R$, while $f_i^2$ does not. So the active components are exactly those of $L$. If $r=0$, then only $\widetilde L$ and $\widehat C$ occur, and there are no active components.
\end{proof}
 
We now combine this result with the rigidity theorem for the QHTI. The following corollary is the form in which we use both of them in \S\ref{sec-drilling}.
 
\begin{corollary}\label{cor:framed-links}
Let $M$ and $M'$ have admissible pages. If their QHTI agree as in Theorem~\ref{thm:input}, then $D(M)$ and $D(M')$ are equivalent framed links in the oriented $S^3$. In particular, there is an orientation-preserving homeomorphism between $Y_{D(M)}$ and $Y_{D(M')}$ which matches the cores of the fillings of $M$ and $M'$ along the slopes $\alpha_i(M)$ and $\alpha_i(M')$.
\end{corollary}
 
\begin{proof}
The meridional filling shows that $M$ and $M'$ are link exteriors in $S^3$, so Theorem~\ref{thm:input} applies. The isometry extends to the compact exteriors, by using horospherical cross sections of the cusps. It matches the page slopes, so the assertion follows from Lemma~\ref{lem:page-filling}. When a boundary map takes a meridian to a meridian, it extends over the attached solid torus together with its core, since the remaining freedom is a twist along the meridian disk.
\end{proof}
 
\subsection{An explicit example with five components}\label{subsec-five}
 
We illustrate the construction by a small example, where the conditions can be checked by hand. Let $L\cup\widetilde L_1\cup\widetilde L_2$ be the Borromean rings, and let $D$ be the unknot $L$ with framing $3$. The exterior of the Borromean rings is hyperbolic~\cite[\S3.4]{Thu}, and the three longitudes are zero in first homology. So we can check the peripheral subspaces directly, and two components $\widetilde L_j$ are sufficient. We first add a component $\widehat K$ whose vector of linking numbers~\eqref{eq-linking} with $(L,\widetilde L_1,\widetilde L_2)$ is $(12,1,1)$. Then we add a component $\widehat C$ whose vector of linking numbers with $(L,\widetilde L_1,\widetilde L_2,\widehat K)$ is $(-15,13,25,0)$. Both vectors are primitive. The first one does not lie on a coordinate axis of $\Q^3$. The projection of the second one to $\Q^3$ does not lie on a coordinate axis, and it is not a multiple of the first one. So both steps satisfy the conditions of \S\ref{subsec-adding}.
 
In the order $L,\widehat K,\widetilde L_1,\widetilde L_2,\widehat C$, the page matrix is
\[
\mathbf A=\begin{pmatrix}3&12&0&0&-15\\12&-14&1&1&0\\0&1&-14&0&13\\0&1&0&-26&25\\-15&0&13&25&-23\end{pmatrix}.
\]
Let $\mathbf M$ be the submatrix of the first four rows and columns. A direct calculation gives
\[
\mathbf M^{-1}=\frac1{67584}\begin{pmatrix}5056&4368&312&168\\4368&-1092&-78&-42\\312&-78&-4833&-3\\168&-42&-3&-2601\end{pmatrix}.
\]
For $\mathbf x=\mathbf e_i-\mathbf e_j$, let $\widehat{\mathbf x}$ be the vector obtained by deleting the last entry. As in the proof of Theorem~\ref{thm:realization}, we have $\langle(\mathbf A|_{\mathcal H})^{-1}\mathbf x,\mathbf x\rangle=\widehat{\mathbf x}^{\mathsf T}\mathbf M^{-1}\widehat{\mathbf x}$, since solving $\mathbf A\mathbf y=\mathbf x$ with last entry zero changes the solution in $\mathcal H$ only by a constant vector. All these values have absolute value at most $4\cdot5056/67584<\frac12$, so~\eqref{eq-small-inverse} holds. Moreover, $\|\mathbf A\|_{\max}=26$, and $3^2<26<14^2$, so $L$ is the only active component. After filling the four auxiliary cusps along their meridians, there remains the slope $3\mu+\lambda$ on the unknot $L$.

\section{The coordinates of the filling slopes}\label{sec-filling}
 
The QHTI of a fibered link are functions of the holonomies of the page slopes. If we fill the exterior, then the holonomies of the filling slopes are the natural variables. In this section we prove that the germs in the new variables still determine the exterior and the filling slopes, if we know the bundle degrees of the slopes (Theorem~\ref{thm:filling}). This is the main tool for Theorem~\ref{thmCanonical}. In \S\ref{subsec-filling-coordinates} we define the coordinates, and in \S\ref{subsec-local-inputs} we recall what we need from~\cite{SW}. In \S\ref{subsec-field} we show that the QHTI determine the field generated by the puncture weights, and in \S\ref{subsec-rescaling} we determine the change of coordinates. In \S\ref{subsec-filling-proof} we recover the slopes. We do not assume that the pages are admissible.
 
\subsection{Definition of the coordinates}\label{subsec-filling-coordinates}
 
Let $M$ be a hyperbolic link exterior in $S^3$ with a fibration over the oriented circle whose fibers are connected and have exactly one boundary circle on each boundary torus. This fibration need not come from the given embedding into $S^3$. Let $\xi$ be the fibration class, and let $\beta_1,\dots,\beta_c$ be the page slopes. We choose curves $\mu_i$ of bundle degree one on the boundary tori. For the exterior of a fibered link we can take the positive meridians, but here $\mu_i$ can be any curve of bundle degree one. Let $\alpha=(\alpha_1,\dots,\alpha_c)$ be a system of slopes, one on each boundary torus. We write
\begin{align}\label{eq-slope-coefficients}
\alpha_i=k_i\mu_i+l_i\beta_i,\qquad k_i=\xi(\alpha_i)\ge0,\qquad\gcd(k_i,l_i)=1,
\end{align}
where we orient $\alpha_i$ such that $k_i>0$, or $\alpha_i=\beta_i$ if $k_i=0$. We always use these orientations. The \textbf{degree} $k_i$ does not depend on the choice of $\mu_i$. If we replace $\mu_i$ by $\mu_i+m\beta_i$, then $l_i$ is replaced by $l_i-mk_i$.
 
Let $U$ be the coordinate~\eqref{eq-U} on the framed geometric branch. Let $\mu_{i1},\dots,\mu_{in}$ be the eigenvalues of a matrix representing the holonomy of $\mu_i$, in the order given by the same flag as for $\beta_i$. As in~\cite[\S4.7]{SW}, we put
\[
W_{M,n}(U)_{ia}=\log(\mu_{ia}/\mu_{i,a+1}),\qquad W_{M,n}(0)=0,
\]
and we call these numbers the \textbf{transverse logarithms}. They are holomorphic functions of $U$. Let $W_{M,n}(U)_i\in\C^{n-1}$ be the block which belongs to the $i$-th cusp. We put
\begin{align}\label{eq-filling-germ}
Z_i=k_iW_{M,n}(U)_i+l_iU_i,\qquad T^{M,\alpha}_{n,p}(Z)=T_{n,p}(U(Z)).
\end{align}
So $Z_i$ consists of the logarithms of the eigenvalue quotients of the holonomy of $\alpha_i$. In particular, it does not depend on the choice of $\mu_i$. The next lemma shows that $Z=(Z_1,\dots,Z_c)$ is a coordinate near $0$, so that $U(Z)$ is well defined. For the puncture weights, we use the branch $s_{ia}=\exp(U_{ia}(Z)/p)$, which is $1$ at $Z=0$. The data in~\eqref{eq-filling-germ} consist of the function of $Z$ alone: the change of coordinates $U(Z)$ is not part of the data.
 
We need one geometric quantity for each cusp. The complete hyperbolic structure identifies the interior of $M$, with its orientation, with the quotient of the upper half-space $\C\times\R_{>0}$ by a discrete subgroup of ${\rm PSL}_2(\C)$. We choose this identification such that the point $\infty$ corresponds to the $i$-th cusp. Then every class $\delta\in H_1(\dd_iM;\Z)$ acts on $\C\times\R_{>0}$ by a translation of the first factor. We call the corresponding complex number $\trans_i(\delta)$ the \textbf{complex translation} of $\delta$. The map $\trans_i\colon H_1(\dd_iM;\Z)\to\C$ is an injective homomorphism, its image is a lattice in $\C$, and the quotient of $\C$ by this lattice is a horospherical cross section of the cusp. Another choice of the identification multiplies $\trans_i$ by a nonzero complex number. So the quotient
\begin{align}\label{eq-cusp-ratio}
\kappa_i=\frac{\trans_i(\mu_i)}{\trans_i(\beta_i)}\in\C
\end{align}
depends only on $M$ and on the curves $\mu_i$ and $\beta_i$. We call it the \textbf{cusp ratio} of the $i$-th cusp. If we replace $\mu_i$ by $\mu_i+m\beta_i$, then $\kappa_i$ is replaced by $\kappa_i+m$.
 
\begin{lemma}\label{lem:cusp-ratio}
Let $\kappa_i$ be the cusp ratio~\eqref{eq-cusp-ratio}. Then $\kappa_i\notin\R$, and
\begin{align}\label{eq-dV}
dW_{M,n}(0)=\diag(\kappa_1,\dots,\kappa_c)\otimes I_{n-1},\qquad dZ(0)=\diag(k_1\kappa_1+l_1,\dots,k_c\kappa_c+l_c)\otimes I_{n-1}.
\end{align}
In particular, $Z$ is a coordinate near $U=0$.
\end{lemma}
 
\begin{proof}
The complex translations $\trans_i(\mu_i)$ and $\trans_i(\beta_i)$ form a basis of a lattice in $\C$, so their quotient is not real. In rank two, we remove the signs of the unipotent matrices. Then the local matrix logarithms of the two commuting peripheral matrices are proportional. The logarithm for $\beta_i$ does not vanish at the complete structure, so the factor is holomorphic there and equals $\kappa_i$ at the origin.
 
In higher rank, the eigenlines at each cusp can be reordered simultaneously for the two curves. So $W_{M,n}$ is equivariant under the product of $c$ symmetric groups of degree $n$ on the locus with simple spectrum, and hence everywhere by holomorphic continuation. The derivative $dW_{M,n}(0)$ is an equivariant map between sums of reflection representations. As in~\cite[\S6.9]{SW}, its blocks for two different cusps vanish, and each diagonal block is a scalar. The principal image of the rank-two family shows that this scalar is $\kappa_i$. This proves the first equation in~\eqref{eq-dV}, and the second one follows from~\eqref{eq-filling-germ}. Since $\kappa_i$ is not real and $(k_i,l_i)\ne(0,0)$, all numbers $k_i\kappa_i+l_i$ are nonzero.
\end{proof}
 
\subsection{Local properties of the QHTI}\label{subsec-local-inputs}
 
We fix a rank $n$. We write $z=\exp U$ and $s=\exp(U/p)$, componentwise, for the vectors with entries $z_{ia}$ and $s_{ia}$. We use the following three facts from~\cite[\S6]{SW}. Each of them concerns one bundle at a time, and none of them requires that the coordinates of two different pages have been compared before.
 
\emph{Algebraicity.} Let $x(U)$ be the coordinates of $\gamma(U)$ in a fixed ideal triangulation $\cT$ of the page. The monodromy acts on the coordinates by the classical version of the coordinate change in \S\ref{subsec-intertwiner}, and $x(U)$ is a fixed point of this action. The coordinates $x(U)$ and the functions
\[
\mathsf y_{ia}=\exp(\epsilon_0W_{M,n}(U)_{ia}),\qquad1\le i\le c,\ 1\le a<n,
\]
are algebraic over $\C(z)$, by~\cite[\S6.2]{SW}. Here $\epsilon_0\in\{1,-1\}$ is the convention for the bundle in~\cite[Lemma~6.8]{SW}. We use the same convention for all bundles. We call the coordinates $x(U)$, the $z_{ia}$ and the $\mathsf y_{ia}$ the \textbf{classical data}. If we change a curve $\mu_i$, then the functions $\mathsf y_{ia}$ are multiplied by integral powers of the $z_{ia}$.
 
\emph{The trace.} Let $\cA$ be the algebra which is obtained from the Fock--Goncharov algebra of the page by imposing the relations $X_v^p=x_v(U)$ and $X^{\mathbf d_{ia}}=s_{ia}$, over the field generated by the classical data and the $s_{ia}$; see~\cite[\S6.3]{SW}. By~\cite[Lemma~6.3]{SW}, it is a central simple algebra, and the monodromy induces an automorphism of $\cA$. Let $\mathsf d_p$ be the degree of $\cA$, which is denoted by $D_p$ in~\cite{SW}. It is a power of $p$ with positive exponent. An \textbf{implementer} of the monodromy is an element $\widehat\Lambda\in\cA^\times$ such that this automorphism is the conjugation by $\widehat\Lambda$. It exists and is unique up to a central scalar, by the Skolem--Noether theorem. Let $\Trd$ and $\Nrd$ be the reduced trace and the reduced norm of $\cA$; if $\cA$ is a matrix algebra, then these are the trace and the determinant. We put
\begin{align}\label{eq-R}
\sR_\omega=\frac{(\Trd\widehat\Lambda)^{\mathsf d_p}}{\Nrd\widehat\Lambda}.
\end{align}
This does not depend on the choice of $\widehat\Lambda$. It belongs to the field which is obtained from the field of the classical data by adjoining the $s_{ia}$. Locally it is the $\mathsf d_p$-th power of the trace of a holomorphic implementer of determinant one. By~\cite[Lemma~6.5]{SW}, we have $\sR_\omega\ne0$ at $U=0$ for all sufficiently large primes $p$.
 
\emph{Peripheral commutation.} Let $(\mathsf a_{ab})$ be the Cartan matrix of type $A_{n-1}$. The \textbf{deck transformation} $\dk_{ia}$ fixes the classical data, it multiplies $s_{ib}$ by $\omega^{2\mathsf a_{ab}}$ for $1\le b<n$, and it fixes $s_{jb}$ for $j\ne i$. By~\cite[Lemma~6.8 and \S6.9]{SW}, there is a nonzero element $\mathsf f_{ia}$ of the same field such that
\begin{align}\label{eq-deck}
\frac{\sR_\omega}{\dk_{ia}\sR_\omega}=\mathsf f_{ia}^{\,\mathsf d_p}\,\mathsf y_{ia}^{-\mathsf d_p/p}.
\end{align}
Indeed, $\widehat\Lambda$ and a transported deck transform of $\widehat\Lambda$ implement the same automorphism up to an inner one. They differ by a central scalar, whose reduced norm is its $\mathsf d_p$-th power, and by an element of reduced norm $\mathsf y_{ia}^{\mathsf d_p/p}$. In~\cite{SW} this is stated for the meridians, but the proof only uses that they have bundle degree one. So it holds for the curves $\mu_i$; see the proof of~\cite[Corollary~8.2]{SW}.
 
\subsection{The field of the puncture weights}\label{subsec-field}
 
We now compare two pairs $(M,\alpha)$ and $(M',\alpha')$ in the common coordinate $Z$. We write a prime for the functions and numbers which belong to $(M',\alpha')$. So $U$, $U'$, $z$, $z'$, $s$, $s'$ are functions of $Z$. Inside the field of germs of meromorphic functions at $Z=0$, let $\mathbf E$ be the field generated over $\C(\exp Z)$ by the classical data of both sides. It does not depend on $p$.
 
The field $\mathbf E$ is a finite extension of each of the fields $\C(\exp Z)$, $\C(z)$ and $\C(z')$. Indeed, on each side the classical data generate a finite extension of $\C(z)$, respectively $\C(z')$, which contains $\exp Z$ by~\eqref{eq-filling-germ}. The entries of $\exp Z$ are algebraically independent, since $Z$ is a coordinate. So each of these finitely generated extensions has the same transcendence degree as $\C(\exp Z)$, and the assertion follows for each side and then for the compositum.
 
We put $\mathbf E_p=\mathbf E(s)$ and $\mathbf E'_p=\mathbf E(s')$. For all sufficiently large $p$, the degree of $\mathbf E$ over $\C(z)$ is prime to $p$. So $\mathbf E_p$ is a Galois extension of $\mathbf E$ of degree $p^{c(n-1)}$. Its Galois group is generated by the $\dk_{ia}$, since $\det(\mathsf a_{ab})=n$ and $p\nmid2n$. The same holds for $\mathbf E'_p$ with the deck transformations $\dk'_{ia}$.
 
The following lemma is a statement on functions in $\mathbf E$. It is the point where we use that the cusp ratios are not real.
 
\begin{lemma}\label{lem:independence}
\begin{enumerate}[label={\rm (\arabic*)}]
\item For all sufficiently large primes $p$, the images of the functions $\mathsf y_{ia}$ in $\mathbf E_p^\times/(\mathbf E_p^\times)^p$ are linearly independent over the field with $p$ elements.
\item If $\mathsf m\in\mathbf E^\times$ is a $p$-th power in $\mathbf E_p$ for infinitely many primes $p$, then some positive power of $\mathsf m$ is a constant times a Laurent monomial in the $z_{ia}$.
\end{enumerate}
\end{lemma}
 
\begin{proof}
We choose a normal projective model of $\mathbf E$ over $\C$ and consider the divisors of functions on it.
 
\emph{The divisors of all $z_{ia}$ and $\mathsf y_{ia}$ are linearly independent over $\Q$.} Otherwise, after clearing denominators, there are integers $\mathfrak a_{ia}$ and $\mathfrak b_{ia}$, not all zero, such that the function $\prod_{i,a}z_{ia}^{\mathfrak a_{ia}}\mathsf y_{ia}^{\mathfrak b_{ia}}$ has divisor zero, so it is constant. We take its logarithmic differential at the complete structure, in the coordinate $U$. By~\eqref{eq-dV}, we get $\mathfrak a_{ia}+\epsilon_0\kappa_i\mathfrak b_{ia}=0$ for all $i,a$. Since $\kappa_i$ is not real, all $\mathfrak a_{ia}$ and $\mathfrak b_{ia}$ are zero, which is a contradiction.
 
The divisors of these $2c(n-1)$ functions have finitely many components. So the matrix of their coefficients has a nonzero minor of size $2c(n-1)$, which is also nonzero modulo $p$ for all sufficiently large $p$.
 
\emph{$p$-th powers.} Let $\mathsf m\in\mathbf E^\times$ have a $p$-th root in $\mathbf E_p$. This root is a simultaneous eigenvector of all deck transformations. The monomials in the $s_{ia}$ with exponents between $0$ and $p-1$ form a basis of $\mathbf E_p$ over $\mathbf E$, and they have different characters. So the root is an element of $\mathbf E^\times$ times one of these monomials, and
\begin{align}\label{eq-pth-power}
\mathsf m=\mathsf n^p\prod_{i,a}z_{ia}^{\mathfrak a_{ia}},\qquad\mathsf n\in\mathbf E^\times,\ 0\le\mathfrak a_{ia}<p .
\end{align}
 
(1) Suppose that a product $\mathsf m$ of powers of the $\mathsf y_{ia}$ is a $p$-th power in $\mathbf E_p$. We take divisors in~\eqref{eq-pth-power} and reduce modulo $p$. By the independence modulo $p$, all exponents of the $\mathsf y_{ia}$ are divisible by $p$.
 
(2) We add the components of the divisor of $\mathsf m$ to the finite set above. If the divisor of $\mathsf m$ is not a rational linear combination of the divisors of the $z_{ia}$, then the matrix formed by the divisors of $\mathsf m$ and of all $z_{ia}$ has a nonzero maximal minor. It is nonzero modulo $p$ for all large $p$, and this contradicts~\eqref{eq-pth-power}. So a rational relation exists. After clearing denominators, a positive power of $\mathsf m$ and a Laurent monomial in the $z_{ia}$ have the same divisor, so their quotient is constant.
\end{proof}
 
The next proposition says that the quantum trace remembers all puncture weights.
 
\begin{proposition}\label{prop:field}
For every sufficiently large prime $p$ and every integer $\mathsf r\ge1$, we have $\mathbf E(\sR_\omega^{\mathsf r})=\mathbf E_p$.
\end{proposition}
 
\begin{proof}
Every deck transformation has the form $\dk=\prod_{i,a}\dk_{ia}^{t_{ia}}$ with $0\le t_{ia}<p$. The functions $\mathsf y_{ia}$ belong to $\mathbf E$, so they are fixed by all deck transformations. Iterating~\eqref{eq-deck}, we get
\[
\frac{\sR_\omega}{\dk\sR_\omega}=\mathsf f^{\,\mathsf d_p}\prod_{i,a}\mathsf y_{ia}^{-t_{ia}\mathsf d_p/p}\qquad\text{for some }\mathsf f\in\mathbf E_p^\times .
\]
Suppose that $\dk$ fixes $\sR_\omega^{\mathsf r}$. Then the left-hand side is a root of unity, and hence $\mathsf f^p\prod_{i,a}\mathsf y_{ia}^{-t_{ia}}$ is a root of unity as well. Roots of unity are constants and have $p$-th roots in $\C$. So $\prod_{i,a}\mathsf y_{ia}^{t_{ia}}$ is a $p$-th power in $\mathbf E_p$, and Lemma~\ref{lem:independence}~(1) gives $t_{ia}=0$ for all $i,a$. Therefore only the identity fixes $\sR_\omega^{\mathsf r}$, and the assertion follows by Galois theory.
\end{proof}
 
\subsection{The change of coordinates}\label{subsec-rescaling}
 
We can now determine the relation between the two page coordinates $U$ and $U'$, as functions of the common variable $Z$. The following proposition is the main step in the proof of Theorem~\ref{thmCanonical}. It works at every fixed rank, and it shows that the only information which is missing in the germs is the quotient of the degrees.
 
\begin{proposition}\label{prop:rescaling}
Fix a rank $n$ and a bijection of the cusps of $M$ and $M'$. Suppose that $T^{M,\alpha}_{n,p}=T^{M',\alpha'}_{n,p}$ as germs at $Z=0$ for infinitely many primes $p\nmid2n$. Then for every $i$, the degrees $k_i$ and $k'_i$ are both zero or both positive, and
\begin{align}\label{eq-rescaling}
U'_i=\mathfrak q_iU_i,\qquad\mathfrak q_i=\begin{cases}1&\text{if }k_i=k'_i=0,\\k'_i/k_i&\text{if }k_i,k'_i>0.\end{cases}
\end{align}
\end{proposition}
 
\begin{proof}
We consider sufficiently large primes at which the germs agree. Let $\mathsf d_p^*$ be the larger of the two powers $\mathsf d_p$ and $\mathsf d'_p$ of $p$. We write $\sR_\omega^\circ$ for $\sR_\omega$ divided by its value at $Z=0$, and similarly for $\sR_\omega'$.
 
\emph{Equality of the fields.} By the equality of the germs, the quotient of the holomorphic functions $\sR_\omega^{\mathsf d_p^*/\mathsf d_p}$ and $(\sR_\omega')^{\mathsf d_p^*/\mathsf d'_p}$ has constant absolute value on an open subset of a complex vector space, so it is constant. This gives
\begin{align}\label{eq-equal-traces}
(\sR_\omega^\circ)^{\mathsf d_p^*/\mathsf d_p}=\bigl((\sR_\omega')^\circ\bigr)^{\mathsf d_p^*/\mathsf d'_p}.
\end{align}
By Proposition~\ref{prop:field}, the two sides generate $\mathbf E_p$ and $\mathbf E'_p$ over $\mathbf E$. So $\mathbf E_p=\mathbf E'_p$ as fields of germs.
 
\emph{The change of coordinates is linear with rational coefficients.} Every $z'_{ia}$ has the $p$-th root $s'_{ia}$ in $\mathbf E'_p=\mathbf E_p$, for infinitely many $p$. By Lemma~\ref{lem:independence}~(2), a positive power of $z'_{ia}$ is a constant times a Laurent monomial in the $z_{jb}$. Taking logarithms which vanish at $0$, we see that $U'$ is a linear function of $U$ with rational coefficients. We compute this linear function by differentiating at $0$. Since $Z$ is the same function on both sides, \eqref{eq-dV} gives $U'_i=\mathfrak q_iU_i$ with
\begin{align}\label{eq-rational-factors}
\mathfrak q_i=\frac{k_i\kappa_i+l_i}{k'_i\kappa'_i+l'_i}\in\Q\setminus\{0\}.
\end{align}
The number $k_i\kappa_i+l_i$ is real if and only if $k_i=0$, and similarly on the other side. So $k_i$ and $k'_i$ are both zero or both positive. If both are zero, then $\alpha_i=\beta_i$ and $\alpha'_i=\beta'_i$, so $l_i=l'_i=1$ and $\mathfrak q_i=1$.
 
\emph{Comparison of the deck transformations.} Suppose that $k_i$ and $k'_i$ are positive. We write $\mathfrak q_i=\mathfrak x/\mathfrak y$ with integers $\mathfrak y>0$ and $\mathfrak x\ne0$. We exclude the finitely many primes which divide $k_i$, $k'_i$, or the numerator or the denominator of one of the numbers $\mathfrak q_1,\dots,\mathfrak q_c$. We have $(s'_{ib})^{\mathfrak y}=s_{ib}^{\mathfrak x}$ for $1\le b<n$. Let $0<\mathsf u<p$ be the integer with $\mathfrak y\,\mathsf u\equiv\mathfrak x\pmod p$. We apply $\dk_{ia}$ to this relation, and use that $\mathfrak y$ is invertible modulo $p$. We see that $\dk_{ia}$ multiplies $s'_{ib}$ by $\omega^{2\mathsf u\mathsf a_{ab}}$. In the same way, it fixes $s'_{jb}$ for $j\ne i$. This gives
\begin{align}\label{eq-two-decks}
\dk_{ia}=(\dk'_{ia})^{\mathsf u}\qquad\text{on }\mathbf E_p=\mathbf E'_p .
\end{align}
 
We divide~\eqref{eq-equal-traces} by its image under $\dk_{ia}$. On the left-hand side we use~\eqref{eq-deck}, and on the right-hand side we use~\eqref{eq-two-decks} and iterate~\eqref{eq-deck} for $\dk'_{ia}$. We obtain
\[
\bigl(\mathsf y_{ia}\,(\mathsf y'_{ia})^{-\mathsf u}\bigr)^{\mathsf d_p^*/p}=\mathsf f^{\,\mathsf d_p^*}\qquad\text{for some }\mathsf f\in\mathbf E_p^\times .
\]
As in the proof of Proposition~\ref{prop:field}, it follows that $\mathsf y_{ia}(\mathsf y'_{ia})^{-\mathsf u}$ is a $p$-th power in $\mathbf E_p$.
 
\emph{The factor is the quotient of the degrees.} All $z_{ia}=s_{ia}^p$ and all $z'_{ia}=(s'_{ia})^p$ are $p$-th powers in $\mathbf E_p$. For $\mathsf m,\mathsf n\in\mathbf E_p^\times$ we write $\mathsf m\sim\mathsf n$ if $\mathsf m/\mathsf n$ is a $p$-th power in $\mathbf E_p$. By~\eqref{eq-filling-germ}, applied to both sides, we have
\[
\mathsf y_{ia}^{k_i}\sim\exp(\epsilon_0Z_{ia})\sim(\mathsf y'_{ia})^{k'_i}.
\]
We raise the relation $\mathsf y_{ia}\sim(\mathsf y'_{ia})^{\mathsf u}$ to the power $k'_i$ and obtain
\[
\mathsf y_{ia}^{k'_i}\sim(\mathsf y'_{ia})^{\mathsf uk'_i}\sim\mathsf y_{ia}^{\mathsf uk_i}.
\]
By Lemma~\ref{lem:independence}~(1), we get $k'_i\equiv\mathsf uk_i\pmod p$. We multiply by $\mathfrak y$ and obtain $\mathfrak yk'_i\equiv\mathfrak xk_i\pmod p$. The integers $\mathfrak yk'_i$ and $\mathfrak xk_i$ do not depend on $p$, and the congruence holds for infinitely many $p$. So $\mathfrak yk'_i=\mathfrak xk_i$, which means $\mathfrak q_i=k'_i/k_i$.
\end{proof}
 
\subsection{Recovering the filling slopes}\label{subsec-filling-proof}
 
If the degrees of the slopes agree, then the change of coordinates is the same on both sides, and we can apply the rigidity theorem of~\cite{SW}. This gives the following theorem, which is the general form of Theorem~\ref{thmCanonical} for exteriors with several cusps. The degrees are the only additional information: neither the page slopes nor the meridians are given.
 
\begin{theorem}[QHTI in filling coordinates]\label{thm:filling}
Let $M$ and $M'$ be hyperbolic link exteriors in $S^3$ with fibrations as in \S\ref{subsec-filling-coordinates}, with the same number $c$ of cusps and a fixed bijection between them. Let $\alpha$ and $\alpha'$ be systems of slopes on $\partial M$ and $\partial M'$. Suppose that one of the following holds:
\begin{enumerate}[label={\rm (\roman*)}]
\item $k_i=k'_i$ for all $i$;
\item all degrees $k_i$ and $k'_i$ are $0$ or $1$.
\end{enumerate}
Let $\cN\subset\{2,3,\dots\}$ be a set with the following property: for every $\ell\ge1$ there is an integer $n_\ell\ge2$ such that $n_\ell,n_\ell+1,\dots,n_\ell+\ell-1$ all belong to $\cN$. Suppose that for every $n\in\cN$ there are infinitely many primes $p\nmid2n$, which may depend on $n$, such that $T^{M,\alpha}_{n,p}=T^{M',\alpha'}_{n,p}$ as germs at $0$. Then there is an orientation-preserving isometry from $M$ to $M'$ which respects the bijection of the cusps and takes $\beta_i$ to $\pm\beta'_i$ and $\alpha_i$ to $\pm\alpha'_i$ for every $i$. It extends to an orientation-preserving homeomorphism of the filled manifolds which takes the cores of the filling to the cores of the filling.
\end{theorem}
 
\begin{proof}
In case (ii), Proposition~\ref{prop:rescaling} shows that $k_i$ and $k'_i$ are both $0$ or both $1$. So in both cases we have $k_i=k'_i$, and Proposition~\ref{prop:rescaling} gives $U'(Z)=U(Z)$ at every rank $n\in\cN$. We invert this common change of coordinates, and we see that the original germs $T_{n,p}(U)$ of the two sides agree for the given ranks and primes. By Theorem~\ref{thm:input}, there is an orientation-preserving isometry $h\colon M\to M'$ which respects the bijection of the cusps and the page slopes.
 
It remains to compare the filling slopes. If $k_i=0$, then $\alpha_i=\beta_i$ and $\alpha'_i=\beta'_i$, and there is nothing to prove. Let $k_i>0$. By~\eqref{eq-ambiguity}, there are $m_i\in\Z$ and a sign $\epsilon_i$ with
\[
h_*\beta_i=\epsilon_i\beta'_i,\qquad h_*\mu_i=\epsilon_i(\mu'_i+m_i\beta'_i).
\]
The isometry acts on the horospheres by orientation-preserving similarities, so $\kappa_i=\kappa'_i+m_i$. Since $\mathfrak q_i=1$ and $k_i=k'_i$, equation~\eqref{eq-rational-factors} gives $k_i\kappa_i+l_i=k_i\kappa'_i+l'_i$. Hence $l'_i=k_im_i+l_i$, and
\[
h_*\alpha_i=\epsilon_i\bigl(k_i\mu'_i+(k_im_i+l_i)\beta'_i\bigr)=\epsilon_i\alpha'_i .
\]
So the isometry takes all filling slopes to filling slopes, and it extends over the solid tori of the filling together with their cores.
\end{proof}
 
\begin{remark}\label{rem:degrees}
If the degrees are not known, then the proof still gives $U'_i=(k'_i/k_i)U_i$. We do not know whether two different exteriors can have the same germs for all $n$ and $p$ in such a situation.
\end{remark}

\section{Closed hyperbolic manifolds with fibered cores}\label{sec-canonical}
 
In this section we prove Theorem~\ref{thmCanonical}. In \S\ref{subsec-unique-page} we show that a fibered knot exterior has only one page, and we define the invariant $\mathfrak T(Y)$. In \S\ref{subsec-canonical-proof} we prove that it is complete, and in \S\ref{subsec-long} we apply it to long fillings.
 
\subsection{The invariant $\mathfrak T(Y)$}\label{subsec-unique-page}
 
Let $Y$ be a closed oriented hyperbolic three-manifold. We say that $Y$ has a \textbf{fibered core} if its shortest closed geodesic is unique and embedded, and if the exterior $M$ of this geodesic is homeomorphic to the exterior of a fibered hyperbolic knot in $S^3$. Here we consider the geodesic without orientation. Let $\alpha$ be the slope on $\partial M$ along which we fill $M$ to recover $Y$, that is, the meridian of the geodesic in $Y$. The homeomorphism with the knot exterior is not part of the data. It may reverse the orientation, but then we can use the mirror image of the knot. So $M$ with the orientation of $Y$ is a hyperbolic knot exterior in the oriented $S^3$.
 
The following lemma says that there is no choice of the page.
 
\begin{lemma}\label{lem:unique-page}
Let $M$ be the exterior of a fibered hyperbolic knot in $S^3$. Up to isotopy, there is exactly one fibration of $M$ over the circle with connected fibers, if we allow to reverse the orientations of the fiber and of the base simultaneously. Its fibers have exactly one boundary circle, and the page slope is the preferred longitude of the knot, up to orientation.
\end{lemma}
 
\begin{proof}
Since $M$ is a knot exterior, $H_1(M;\Z)$ is an infinite cyclic group generated by the meridian~\cite[Theorem~1.5]{Lic3}, and hence $H^1(M;\Z)\cong\Z$. A fibration with connected fibers defines a primitive class in $H^1(M;\Z)$, so its fibration class is one of the two generators. They are exchanged if we reverse the orientations of the base and of the fiber. By a theorem of Thurston~\cite{Thu2}, two fibrations with the same class are isotopic. The boundary circles of a fiber are parallel on $\partial M$ and have parallel orientations, since the fibration restricts to a fibration of $\partial M$. Their algebraic intersection number with the meridian is the value of the fibration class on the meridian, which is $\pm1$. So there is exactly one boundary circle. It is nullhomologous in $M$, so it is the preferred longitude, up to orientation.
\end{proof}
 
Let $M$ and $\alpha$ be as above. We choose one of the two orientations of the page of $M$. Then we have the page slope $\beta$ and the fibration class $\xi$, and we orient $\alpha$ as in~\eqref{eq-slope-coefficients}, such that its degree $k=\xi(\alpha)$ is positive, or $\alpha=\beta$ if $k=0$. So the germs $T^{M,\alpha}_{n,p}(Z)$ in~\eqref{eq-filling-germ} are defined. They only depend on $Y$ and on the orientation of the page.
 
\begin{definition}\label{def:canonical}
Let $Y$ be a closed oriented hyperbolic three-manifold with fibered core. We define $\mathfrak T(Y)$ to be the set of the two families
\[
(T^{M,\alpha}_{n,p})_{n\ge2,\ p\nmid2n}
\]
for the two orientations of the page of $M$, where $p$ runs over primes. If the two families are equal, then $\mathfrak T(Y)$ has one element.
\end{definition}
 
Let $|H_1(Y)|\in\{1,2,\dots\}\cup\{\infty\}$ be the order of $H_1(Y;\Z)$. The degree of the filling slope has a simple topological meaning.
 
\begin{lemma}\label{lem:order}
We have $|H_1(Y)|=k$ if $k>0$, and $H_1(Y;\Z)\cong\Z$ if $k=0$.
\end{lemma}
 
\begin{proof}
The fibration class is an isomorphism $\xi\colon H_1(M;\Z)\to\Z$, and $H_1(Y;\Z)$ is the quotient of $H_1(M;\Z)$ by the class of $\alpha$.
\end{proof}
 
\subsection{Proof of the completeness}\label{subsec-canonical-proof}
 
We can now prove Theorem~\ref{thmCanonical}. The first homology gives the degree, and the results of \S\ref{sec-filling} give the rest.
 
\begin{theorem}\label{thm:canonical}
Let $Y$ and $Y'$ be closed oriented hyperbolic three-manifolds with fibered cores. The following are equivalent:
\begin{enumerate}[label={\rm (\alph*)}]
\item $Y\cong_+Y'$;
\item $|H_1(Y)|=|H_1(Y')|$ and $\mathfrak T(Y)=\mathfrak T(Y')$;
\item $|H_1(Y)|=|H_1(Y')|$ and $\mathfrak T(Y)\cap\mathfrak T(Y')\ne\emptyset$.
\end{enumerate}
In \textup{(c)} it is enough that one family in $\mathfrak T(Y)$ and one family in $\mathfrak T(Y')$ agree for all $n$ in a set $\cN$ with the property in Theorem~\ref{thm:input}, and for each such $n$ at infinitely many primes $p\nmid2n$.
\end{theorem}
 
\begin{proof}
(a)$\Rightarrow$(b): By Mostow rigidity~\cite{Mos}, an orientation-preserving homeomorphism $Y\to Y'$ is homotopic to an orientation-preserving isometry. It takes the shortest geodesic to the shortest geodesic. So it induces an orientation-preserving homeomorphism of the exteriors which takes $\alpha$ to $\pm\alpha'$. By Lemma~\ref{lem:unique-page}, it takes the page of $M$ to the page of $M'$ after an isotopy, where the two orientations of the page may be exchanged. The orientation of the filling slope is determined by the orientation of the page. By the naturality of the QHTI, we get $\mathfrak T(Y)=\mathfrak T(Y')$.
 
(b)$\Rightarrow$(c): This is clear.
 
(c)$\Rightarrow$(a): We choose the orientations of the two pages which belong to the common family. By Lemma~\ref{lem:order}, the degrees of $\alpha$ and $\alpha'$ are equal. By Theorem~\ref{thm:filling}~(i), there is an orientation-preserving homeomorphism of the filled manifolds $Y$ and $Y'$. In this step, we only use the ranks and primes which are mentioned at the end of the theorem.
\end{proof}
 
An \textbf{integral homology sphere} is a closed three-manifold $Y$ with $H_1(Y;\Z)=0$, so $|H_1(Y)|=1$. Hence we obtain the following.
 
\begin{corollary}\label{cor:spheres}
For integral homology spheres which are hyperbolic and have fibered cores, $\mathfrak T(Y)$ is a complete invariant up to orientation-preserving homeomorphism.
\end{corollary}
 
We do not know whether the condition on $|H_1(Y)|$ in Theorem~\ref{thm:canonical} can be omitted in general; see Remark~\ref{rem:degrees}.
 
\subsection{Long fillings}\label{subsec-long}
 
We now show that the assumption of a fibered core is satisfied for all long fillings of fibered hyperbolic knots. For a slope $\alpha$ on the boundary of a one-cusped hyperbolic manifold and a horospherical cross section $\bT$ of the cusp, the \textbf{normalized length} of $\alpha$ is
\begin{align}\label{eq-normalized-length}
\mathrm{nl}(\alpha)=\frac{\mathrm{length}_{\bT}(\alpha)}{\sqrt{\mathrm{area}(\bT)}},
\end{align}
where we take the length of a geodesic representative in the flat metric. It does not depend on the choice of the cross section. For manifolds with several cusps, we use the same definition at each cusp. For a given exterior, only finitely many slopes satisfy a given bound on the normalized length. By a \textbf{sufficiently long} slope we mean a slope whose normalized length is larger than a constant which only depends on the exterior.
 
\begin{proposition}\label{prop:long}
Let $K$ be a fibered hyperbolic knot in $S^3$. For every sufficiently long slope $\alpha$ on $\partial M_K$, the manifold $M_K(\alpha)$ is hyperbolic and has a fibered core. The exterior of its shortest geodesic is $M_K$, up to isotopy, and the slope which restores $M_K(\alpha)$ is $\alpha$.
\end{proposition}
 
\begin{proof}
The knot $K$ is fixed, so the lengths of the closed geodesics in its complement are bounded from below by a positive number. By~\cite[Theorem~7.28 and the proof of Theorem~7.29]{FPS}, if the normalized length of $\alpha$ is sufficiently large, then $M_K(\alpha)$ is hyperbolic, and the core of the filling is isotopic to its unique shortest closed geodesic. So the exterior of this geodesic is $M_K$.
\end{proof}
 
This completes the proof of Theorem~\ref{thmCanonical}. For long fillings, we recover more than the closed manifold.
 
\begin{corollary}\label{cor:knot-and-slope}
Let $K$ and $K'$ be fibered hyperbolic knots in the oriented $S^3$, and let $\alpha$ and $\alpha'$ be slopes on $\partial M_K$ and $\partial M_{K'}$ which are sufficiently long for $K$ and $K'$, respectively. Suppose that $Y=M_K(\alpha)$ and $Y'=M_{K'}(\alpha')$ satisfy condition \textup{(c)} of Theorem~\ref{thm:canonical}. Then there is an orientation-preserving homeomorphism of $S^3$ which takes $K$ to $K'$, up to the orientation of the knots, and $\alpha$ to $\pm\alpha'$.
\end{corollary}
 
\begin{proof}
By Proposition~\ref{prop:long}, the exteriors of the shortest geodesics are $M_K$ and $M_{K'}$. The proof of Theorem~\ref{thm:canonical} gives an orientation-preserving homeomorphism $M_K\to M_{K'}$ which takes $\alpha$ to $\pm\alpha'$. By the theorem of Gordon and Luecke~\cite{GL}, it takes the meridian of $K$ to the meridian of $K'$, up to orientation, so it extends to $S^3$.
\end{proof}

\section{One rank and one prime for long fillings}\label{sec-onerank}
 
In the previous section we used infinitely many ranks and primes, but we compared fillings of different knots. In this section we fix the knot, and we prove Theorem~\ref{thmOnerank}, which needs only one rank and one prime. We use the results of \S\ref{subsec-filling-coordinates}--\S\ref{subsec-field} and some facts from \S\ref{sec-canonical}, but we do not use Theorem~\ref{thm:input}. In \S\ref{subsec-initial} we define the sets $\mathfrak I^{(j)}_{n,p}(Y)$, in \S\ref{subsec-onerank-proof} we prove the formula for the filling slope, and in \S\ref{subsec-single} we discuss when one variable is sufficient.
 
\subsection{The initial terms}\label{subsec-initial}
 
Let $\Upsilon$ be a germ at $0\in\C^{n-1}$ of the form
\begin{align}\label{eq-square-germ}
\Upsilon(Z)=|\Psi(Z)|^2=\Psi(Z)\,\overline{\Psi(Z)},
\end{align}
where $\Psi$ is a holomorphic function near $0$. For a manifold $M$ with one cusp, the germs $T^{M,\alpha}_{n,p}(Z)$ in~\eqref{eq-filling-germ} have this form. Indeed, $T_{n,p}(U)$ has this form by~\eqref{eq-holomorphic-square}, and $U$ is a holomorphic function of $Z$ by Lemma~\ref{lem:cusp-ratio}.
 
The germ $\Upsilon$ is real-valued, so it is not holomorphic, unless it is constant. Its Taylor series at $0$ contains the coordinates of $Z$, which come from the factor $\Psi(Z)$, and the coordinates of $\overline Z$, which come from the factor $\overline{\Psi(Z)}$. We omit all terms which contain a coordinate of $\overline Z$. This means that we replace the second factor by its constant term $\overline{\Psi(0)}$. So we obtain the power series
\begin{align}\label{eq-holomorphic-part}
\overline{\Psi(0)}\,\Psi(Z).
\end{align}
It depends only on $\Upsilon$, and not on the choice of $\Psi$, since $\Upsilon$ determines its Taylor coefficients. We define the \textbf{initial term} $\mathrm{in}(\Upsilon)$ to be the nonzero homogeneous part of lowest positive degree of~\eqref{eq-holomorphic-part}. It is a homogeneous polynomial in the coordinates of $Z$ with complex coefficients. If~\eqref{eq-holomorphic-part} is constant, then $\mathrm{in}(\Upsilon)$ is not defined. For example, if $n=2$ and $\Psi(Z)=2+3Z$, then
\[
\Upsilon(Z)=4+6Z+6\overline Z+9Z\overline Z .
\]
So~\eqref{eq-holomorphic-part} is $4+6Z$, and $\mathrm{in}(\Upsilon)=6Z$.
 
Let $Y$ be a closed oriented hyperbolic three-manifold with fibered core, and let $M$ and $\alpha$ be as in \S\ref{subsec-unique-page}. For an orientation of the page, with page slope $\beta$ and fibration class $\xi$, we put
\begin{align}\label{eq-twisted-slopes}
\alpha^{(j)}=\alpha+j\,\xi(\alpha)\,\beta,\qquad j=0,1,2 .
\end{align}
If $\alpha=k\mu_1+l\beta$ as in~\eqref{eq-slope-coefficients}, then $\alpha^{(j)}=k\mu_1+(l+jk)\beta$. So $\alpha^{(j)}$ is again a slope of degree $k$. We define
\begin{align}\label{eq-initial-set}
\mathfrak I^{(j)}_{n,p}(Y)=\bigl\{\mathrm{in}\bigl(T^{M,\alpha^{(j)}}_{n,p}\bigr)\bigr\},\qquad j=0,1,2,
\end{align}
where we take the two orientations of the page, and omit an initial term which is not defined. We still consider the exterior of the same geodesic for all $j$. Only the variable $Z$ changes. By the proof of (a)$\Rightarrow$(b) in Theorem~\ref{thm:canonical}, the sets $\mathfrak I^{(j)}_{n,p}(Y)$ depend only on the oriented homeomorphism type of $Y$. Each of them has at most two elements.
 
\subsection{The formula for the slope}\label{subsec-onerank-proof}
 
Let $K$ be a fibered hyperbolic knot in $S^3$ with exterior $M_K$, positive meridian $\mu$ and preferred longitude $\lambda$. Let $\trans_1$ be the map in~\eqref{eq-cusp-ratio} for the only cusp of $M_K$. We put
\begin{align}\label{eq-knot-cusp-ratio}
\kappa=\frac{\trans_1(\mu)}{\trans_1(\lambda)}\in\C\setminus\R .
\end{align}
This number depends only on $K$. It is not real by Lemma~\ref{lem:cusp-ratio}, since $\lambda$ is the page slope up to orientation. By Lemma~\ref{lem:unique-page}, there is an orientation of the page with $\beta=\lambda$ and $\xi(\mu)=1$. For the other orientation, the page slope is $-\lambda$ and the fibration class takes the value $1$ on $-\mu$. We write a slope as $\alpha=k\mu+l\lambda$ with coprime integers $k\ge0$ and $l$, and with $l=1$ if $k=0$. Then the coefficients in~\eqref{eq-slope-coefficients} are $k$ and $l$ for both orientations of the page, where the curve $\mu_1$ of bundle degree one in~\eqref{eq-slope-coefficients} is $\mu$ and $-\mu$, respectively, and the cusp ratio is $\kappa$ in both cases.
 
Let $\cP_{n,p}$ be the set of the initial terms $\mathrm{in}(T_{n,p})$ of the QHTI of $M_K$ in the variable $U$ of the page slope, for the two orientations of the page. It depends only on $K$, $n$ and $p$. The following lemma shows that the closed manifolds $M_K(\alpha)$ see these polynomials with a scaling factor.
 
\begin{lemma}\label{lem:scaling}
Fix $n\ge2$. For every sufficiently large prime $p$, the set $\cP_{n,p}$ has one or two elements, and for every sufficiently long slope $\alpha=k\mu+l\lambda$ with $k\ge0$ we have
\begin{align}\label{eq-scaling}
\mathfrak I^{(j)}_{n,p}(M_K(\alpha))=\Bigl\{P\Bigl(\frac Z{k\kappa+l+jk}\Bigr)\ \Big|\ P\in\cP_{n,p}\Bigr\},\qquad j=0,1,2 .
\end{align}
The bound for $p$ depends only on $K$ and $n$.
\end{lemma}
 
\begin{proof}
\emph{The set $\cP_{n,p}$ is not empty.} We fix an orientation of the page, and we apply Proposition~\ref{prop:field} to $M_K$ alone, with the field $\mathbf E$ generated by its own classical data over $\C(z)$. For all sufficiently large $p$, the element $\sR_\omega$ generates a nontrivial extension of $\mathbf E$. So the trace $\Theta(U)$ of the holomorphic implementer of determinant one is not constant, and $\Theta(0)\ne0$ by \S\ref{subsec-local-inputs}. We have $T_{n,p}(U)=|\Theta(U)|^2$ as in~\eqref{eq-holomorphic-square}. So the power series~\eqref{eq-holomorphic-part} for $\Upsilon=T_{n,p}$, with $\Psi=\Theta$ and in the variable $U$, is $\overline{\Theta(0)}\,\Theta(U)$, which is not constant. Hence the initial term is defined.
 
\emph{Dependence on the slope.} By Proposition~\ref{prop:long}, the exterior of the shortest geodesic of $M_K(\alpha)$ is $M_K$, and the filling slope is $\alpha$. The slope $\alpha^{(j)}$ has the coefficients $k$ and $l+jk$. By Lemma~\ref{lem:cusp-ratio}, the corresponding variable $Z$ is a holomorphic function of $U$ with $dZ(0)=(k\kappa+l+jk)I_{n-1}$. The initial term of the composition with a holomorphic germ which fixes $0$ and has invertible derivative is obtained by substituting this derivative. So the initial term in the variable $Z$ is $P(Z/(k\kappa+l+jk))$, where $P$ is the initial term in the variable $U$.
\end{proof}
 
For a finite nonempty set $\cP$ of nonzero homogeneous polynomials of positive degrees on $\C^{n-1}$, we put
\begin{align}\label{eq-size}
\mathrm{size}(\cP)=\max_{P\in\cP}\ \max_{\|Z\|=1}|P(Z)|^{1/\deg P}>0 .
\end{align}
Here $\|Z\|=\bigl(\sum_{a=1}^{n-1}|Z_a|^2\bigr)^{1/2}$ is the standard Hermitian norm of $Z=(Z_1,\dots,Z_{n-1})\in\C^{n-1}$.
If we replace every $P(Z)$ by $P(Z/\varsigma)$ with $\varsigma\in\C\setminus\{0\}$, then the size is multiplied by $|\varsigma|^{-1}$. The next theorem is Theorem~\ref{thmOnerank}. It shows that three variables are enough to eliminate the unknown set $\cP_{n,p}$.
 
\begin{theorem}[One rank and one prime]\label{thm:onerank}
Let $K$ be a fibered hyperbolic knot in $S^3$, and fix a rank $n\ge2$. Let $p$ be a sufficiently large prime, and let $\alpha=k\mu+l\lambda$ be a sufficiently long slope with $k\ge1$. Then the three sets $\mathfrak I^{(j)}_{n,p}(M_K(\alpha))$ are nonempty, and the numbers $\mathsf v_j=\mathrm{size}\bigl(\mathfrak I^{(j)}_{n,p}(M_K(\alpha))\bigr)^{-2}$ satisfy
\begin{align}\label{eq-slope-formula}
\frac lk=\frac{\mathsf v_1-\mathsf v_0}{\mathsf v_2-2\mathsf v_1+\mathsf v_0}-\frac12-\Ree\kappa .
\end{align}
In particular, for this rank and this prime, the three sets distinguish all oriented manifolds $M_K(\alpha)$ with $\alpha$ sufficiently long. The bound for $p$ depends only on $K$ and $n$, and the bound for the length depends only on $K$.
\end{theorem}
 
\begin{proof}
By Lemma~\ref{lem:scaling}, the three sets are nonempty, and
\begin{align}\label{eq-three-values}
\mathsf v_j=\frac{|k\kappa+l+jk|^2}{\mathrm{size}(\cP_{n,p})^2}=\frac{k^2}{\mathrm{size}(\cP_{n,p})^2}\,\Bigl|\kappa+\frac lk+j\Bigr|^2,\qquad j=0,1,2 .
\end{align}
We put $\mathfrak z=\kappa+l/k$. Then $|\mathfrak z+j|^2=|\mathfrak z|^2+2j\Ree\mathfrak z+j^2$, so
\[
\mathsf v_1-\mathsf v_0=\frac{k^2(2\Ree\mathfrak z+1)}{\mathrm{size}(\cP_{n,p})^2},\qquad\mathsf v_2-2\mathsf v_1+\mathsf v_0=\frac{2k^2}{\mathrm{size}(\cP_{n,p})^2}\ne0 .
\]
The quotient of these two numbers is $\Ree\mathfrak z+\frac12=\Ree\kappa+\frac lk+\frac12$, which is~\eqref{eq-slope-formula}. The number $\kappa$ depends only on $K$, so the three sets determine $l/k$, and hence the slope. The slope $\lambda$ is the only one with $k=0$, and we choose the bound for the length such that $\lambda$ is excluded.
\end{proof}
 
\begin{figure}[ht]
\centering
\begin{tikzpicture}
\draw[-{Stealth}] (-0.6,0)--(8,0);\draw[-{Stealth}] (0,-0.3)--(0,2.6);
\draw[dashed] (0,1.8)--(7.6,1.8);\node[left] at (0,1.8) {$|\mathrm{Im}\,\mathfrak z|$};
\foreach \x/\l in {1.4/$\Ree\mathfrak z$,3.8/$\Ree\mathfrak z+1$,6.2/$\Ree\mathfrak z+2$}{\draw (0,0)--(\x,1.8);\fill (\x,1.8) circle (0.06);\draw[dotted] (\x,1.8)--(\x,0) node[below] {\l};}
\draw[{Stealth}-{Stealth}] (1.4,2.1)--(3.8,2.1) node[midway,above] {$1$};
\draw[{Stealth}-{Stealth}] (3.8,2.1)--(6.2,2.1) node[midway,above] {$1$};
\node[right] at (8.3,1.2) {$\mathsf v_j=\mathrm{const}\cdot|\mathfrak z+j|^2$};
\end{tikzpicture}
\caption{The three slopes $\alpha^{(0)},\alpha^{(1)},\alpha^{(2)}$ correspond to the points $\mathfrak z,\mathfrak z+1,\mathfrak z+2$, where $\mathfrak z=\kappa+l/k$. The picture shows the case $\mathrm{Im}\,\mathfrak z>0$. The unknown constant is determined by the second difference of the three numbers $\mathsf v_j$.}\label{fig:twists}
\end{figure}
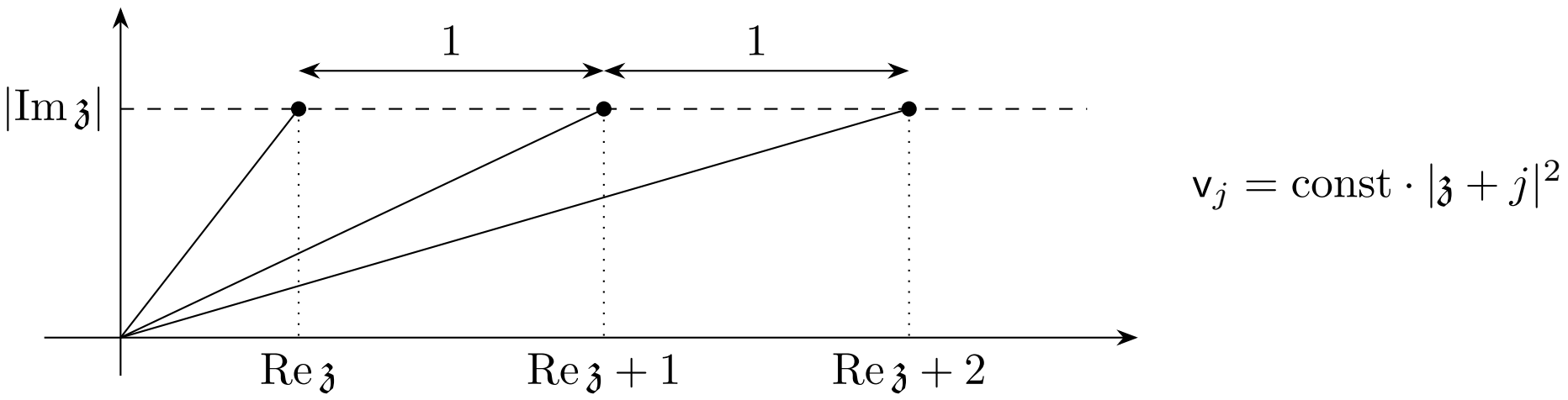

Figure~\ref{fig:twists} shows the geometric meaning of the proof. The three numbers $\mathsf v_j$ are, up to a common factor, the squared distances from the origin to three points on a horizontal line, and three such distances determine the position of the points up to a reflection in the real axis. We also obtain
\begin{align}\label{eq-cusp-point}
\frac{2\mathsf v_0}{\mathsf v_2-2\mathsf v_1+\mathsf v_0}=|\mathfrak z|^2,\qquad\text{and hence}\qquad\Ree\mathfrak z\quad\text{and}\quad|\mathrm{Im}\,\mathfrak z|=|\mathrm{Im}\,\kappa| .
\end{align}
This does not use that we know the knot. So for two fibered hyperbolic knots, and for a prime which is sufficiently large for both of them, the three sets distinguish all sufficiently long fillings of one knot from those of the other one if the numbers $|\mathrm{Im}\,\kappa|$ of the two knots are different, or if the difference of the numbers $\Ree\kappa$ is irrational.
 
\subsection{One variable}\label{subsec-single}
 
In many cases, the variable $Z$ of the filling slope itself is sufficient. We use the notation $S^3_{k/l}(K)=M_K(k\mu+l\lambda)$ of~\eqref{eq-knot-surgery}.
 
\begin{corollary}\label{cor:single}
Let $K$ be a fibered hyperbolic knot in $S^3$, and fix a rank $n\ge2$. For every sufficiently large prime $p$, the following hold.
\begin{enumerate}[label={\rm (\arabic*)}]
\item The sets $\mathfrak I^{(0)}_{n,p}(S^3_{1/l}(K))$ distinguish all oriented manifolds $S^3_{1/l}(K)$ with $|l|$ sufficiently large, including both signs of $l$. These manifolds are integral homology spheres.
\item If $\kappa\notin\Q(\mathrm i)\cup\Q(\sqrt{-3})$, then the sets $\mathfrak I^{(0)}_{n,p}(M_K(\alpha))$ distinguish all oriented manifolds $M_K(\alpha)$ with $\alpha$ sufficiently long.
\end{enumerate}
\end{corollary}
 
\begin{proof}
Suppose that the slopes with coefficients $(k,l)$ and $(k',l')$ give the same set, where $k,k'\ge1$. We put
\[
\vartheta=\frac{k\kappa+l}{k'\kappa+l'} .
\]
By~\eqref{eq-scaling}, the substitution $Z\mapsto\vartheta Z$ permutes the finite set $\cP_{n,p}$. So for every $P\in\cP_{n,p}$, some positive power of the substitution fixes $P$. Since $P$ is homogeneous of positive degree, $\vartheta$ is a root of unity. It belongs to $\Q(\kappa)$. This field contains only finitely many roots of unity: if $\kappa$ is algebraic, this follows from the degrees of the cyclotomic fields, and if $\kappa$ is transcendental, then the algebraic elements of $\Q(\kappa)$ are rational. If $\vartheta$ is real, then $\vartheta=\pm1$. Since $1$ and $\kappa$ are linearly independent over $\R$ and $k,k'>0$, we get $\vartheta=1$ and $(k,l)=(k',l')$. It remains to consider the finitely many possible values $\vartheta\notin\R$.
 
(1) For $k=k'=1$, we have $\kappa+l=\vartheta(\kappa+l')$. Since $1$ and $\vartheta$ are linearly independent over $\R$, this equation has at most one solution $(l,l')$ for each $\vartheta$. So we have to exclude finitely many values of $l$. By Lemma~\ref{lem:order}, the manifolds are integral homology spheres.
 
(2) Let $\mathfrak V_\kappa=\Q+\Q\kappa\subset\C$. The number $k\kappa+l$ belongs to $\mathfrak V_\kappa\cap\vartheta\mathfrak V_\kappa$. Suppose first that this intersection has dimension two over $\Q$. Then $\vartheta\mathfrak V_\kappa=\mathfrak V_\kappa$. Since $1\in\mathfrak V_\kappa$, we get $\vartheta\in\mathfrak V_\kappa$, so $\mathfrak V_\kappa=\Q+\Q\vartheta$, and then $\vartheta^2\in\mathfrak V_\kappa$. So $\Q(\vartheta)=\mathfrak V_\kappa$ is a quadratic field which contains $\kappa$. The roots of unity of degree two over $\Q$ have order $3$, $4$ or $6$, so $\kappa\in\Q(\sqrt{-3})$ or $\kappa\in\Q(\mathrm i)$. This is excluded by assumption. So the intersection has dimension at most one, and it contains at most one number $k\kappa+l$ with coprime $k\ge1$ and $l$. Since there are finitely many $\vartheta$, we have to exclude finitely many slopes, which only depend on $\kappa$.
\end{proof}
 
\begin{example}[The figure-eight knot]\label{ex:figure-eight}
For the figure-eight knot, the quotient of the translations of $\lambda$ and $\mu$ is $\pm2\sqrt{-3}$, see~\cite[Example~5.16]{KKY}, so $\kappa=\pm1/(2\sqrt{-3})$ lies in $\Q(\sqrt{-3})$. So Corollary~\ref{cor:single}~(2) does not apply, and for general slopes we use the three variables of Theorem~\ref{thm:onerank}. Since $\Ree\kappa=0$, the formula~\eqref{eq-slope-formula} becomes
\[
\frac lk=\frac{\mathsf v_1-\mathsf v_0}{\mathsf v_2-2\mathsf v_1+\mathsf v_0}-\frac12 .
\]
Corollary~\ref{cor:single}~(1) holds for this knot without change.
\end{example}
 
\begin{remark}\label{rem:cosmetic}
The geometric results of Futer, Purcell and Schleimer already show that long fillings of a fixed exterior along different slopes are different oriented manifolds~\cite[Theorem~7.30]{FPS}. The new information in Theorem~\ref{thm:onerank} is that a quantum invariant at one rank and one prime sees this difference, and that it determines the slope. We do not have a bound on the degrees of the initial terms when the prime varies.
\end{remark}

\section{A complete invariant of closed three-manifolds}\label{sec-drilling}
 
In this section we consider an arbitrary closed oriented three-manifold $Y$. In general it has no preferred link, so we cannot proceed as in \S\ref{sec-canonical}. Instead, we define the set $\mathfrak Q(Y)$ by a minimum over the links in $Y$ whose exterior has an admissible page. In \S\ref{subsec-definition} we give the definition, in \S\ref{subsec-finiteness} we prove finiteness, and in \S\ref{subsec-closed-proof} we prove Theorem~\ref{thmClosed} and a version of it for finitely many ranks and one prime. In \S\ref{subsec-open-books} we give a version which only uses open books.
 
\subsection{Definition}\label{subsec-definition}
 
For a link $\Delta\subset Y$, let $M=Y\setminus\intr\mathrm{Nb}(\Delta)$, and let $\mathfrak d_i$ be the meridians of $\Delta$ in $Y$. We consider all links $\Delta\subset Y$ and all admissible pages of $M$ such that
\begin{align}\label{eq-restoring}
\mathfrak d_i=\alpha_i(M)\quad\text{as slopes, for every }i,
\end{align}
where $\alpha_i(M)$ is defined in~\eqref{eq-page-data}. We call such a link together with the page an \textbf{admissible drilling} of $Y$. Note that there are two systems of meridians: if we fill $M$ along the slopes $\mathfrak d_i$, then we get $Y$, and if we fill $M$ along the curves $\mu_i$ of Definition~\ref{def:admissible-page}, then we get $S^3$. On an active cusp these slopes are different, and they intersect once.
 
We need a notion of complexity. For a punctured page $\fS$ of genus $g$ with $c$ punctures and monodromy $\varphi$, we use the height of~\cite[\S8.3]{SW} and the number of punctures,
\begin{align}\label{eq-grade}
\height(\fS,\varphi)=2g-2+c+\min_\cT d_{\rm flip}(\cT,\varphi\cT),\qquad\mathrm{gr}(\fS,\varphi)=(\height(\fS,\varphi),c),
\end{align}
where the minimum is taken over all ideal triangulations $\cT$ of $\fS$, and $d_{\rm flip}$ is the distance in the graph of ideal triangulations whose edges are the flips. We order the pairs $\mathrm{gr}(\fS,\varphi)$ lexicographically. We only use the flips to define an integer, and we do not transport quantum representations along a shortest path.
 
Two pages with ordered punctures are \textbf{equivalent} if there is an orientation-preserving isomorphism of the two bundles which preserves the orientation of the base and the ordering of the punctures. Here we use the punctured monodromies, so we forget the parametrizations of the boundary circles.
 
\begin{definition}\label{def:closed-invariant}
Let $Y$ be a closed oriented three-manifold. Let $\mathrm{Min}(Y)$ be the set of the equivalence classes of pages $(\fS,\varphi)$ of least grade $\mathrm{gr}(\fS,\varphi)$ among all admissible drillings of $Y$, with all orderings of the punctures. We define
\begin{align}\label{eq-closed-invariant}
\mathfrak Q(Y)=\bigl\{\cQ(\fS,\varphi)\ \big|\ (\fS,\varphi)\in\mathrm{Min}(Y)\bigr\}.
\end{align}
\end{definition}
 
If several elements of $\mathrm{Min}(Y)$ have the same family of QHTI, then this family gives only one element of $\mathfrak Q(Y)$. The grade is not recorded.
 
\subsection{Finiteness}\label{subsec-finiteness}
 
The following lemma is a version of~\cite[Lemma~8.3]{SW}.
 
\begin{lemma}\label{lem:finiteness}
For every integer $N$, there are only finitely many equivalence classes of pages with ordered punctures and with $\height(\fS,\varphi)\le N$. The class of an admissible page determines the framed link $D(M)$ up to equivalence, and it determines the family $\cQ(\fS,\varphi)$.
\end{lemma}
 
\begin{proof}
A bound on $2g-2+c$ leaves finitely many surface types. For each of them, the graph of ideal triangulations is connected and locally finite, and the mapping class group acts on it with finitely many orbits of vertices and with finite stabilizers~\cite[Lemma~2.3 and its proof]{DP}. We conjugate $\varphi$ such that a triangulation which realizes the minimum in~\eqref{eq-grade} belongs to a fixed finite list of representatives of the orbits. Then its image lies in a finite ball. For each possible image, the mapping classes which take the triangulation to this image form a coset of a finite stabilizer. So there are finitely many conjugacy classes, and there are finitely many orderings of the punctures.
 
A conjugacy between two monodromies gives an isomorphism of the mapping tori which takes page slopes to page slopes. After an isotopy near the punctures, it extends to the boundary circles. The boundary twists which depend on this choice disappear when we forget the parametrizations of the boundary circles. Now the last assertion follows from Lemma~\ref{lem:page-filling} and from the naturality of the QHTI.
\end{proof}
 
\subsection{Proof of Theorem~\ref{thmClosed}}\label{subsec-closed-proof}
 
All ingredients for Theorem~\ref{thmClosed} are now available. The existence of admissible drillings comes from the realization of surgery diagrams, and the implication from (c) to (a) comes from Corollary~\ref{cor:framed-links}, which recovers a framed link from the QHTI.
 
\begin{theorem}\label{thm:closed}
Let $Y$ and $Y'$ be closed oriented three-manifolds. The sets $\mathfrak Q(Y)$ and $\mathfrak Q(Y')$ are nonempty and finite, and the following are equivalent:
\begin{enumerate}[label={\rm (\alph*)}]
\item $Y\cong_+Y'$;
\item $\mathfrak Q(Y)=\mathfrak Q(Y')$;
\item $\mathfrak Q(Y)\cap\mathfrak Q(Y')\ne\emptyset$.
\end{enumerate}
\end{theorem}
 
\begin{proof}
By the theorem of Lickorish and Wallace~\cite{Lic,Wal}, there is an integral surgery diagram $D$ with $Y\cong_+Y_D$. We take an enlargement $L^+$ of $D$ as in Theorem~\ref{thm:realization}. By Lemma~\ref{lem:page-filling}, the filling of $M_{L^+}$ along the slopes~\eqref{eq-page-data} is $Y_D$. If we drill out all cores of this filling, then we recover $M_{L^+}$ up to collars, and the meridians of the drilled link are the slopes required in~\eqref{eq-restoring}. So $Y$ has an admissible drilling. The possible grades are well ordered, so there is a least one, and Lemma~\ref{lem:finiteness} shows that $\mathfrak Q(Y)$ is nonempty and finite.
 
(a)$\Rightarrow$(b): An orientation-preserving homeomorphism $Y\to Y'$ transports the admissible drillings, their fibrations, and both systems of slopes. It preserves the grades and the QHTI. The same holds for its inverse, so the two sets are equal.
 
(b)$\Rightarrow$(c): This holds since $\mathfrak Q(Y)$ is nonempty.
 
(c)$\Rightarrow$(a): We take a common family, and we choose an admissible drilling on each side which realizes it. By Corollary~\ref{cor:framed-links}, the two framed links are equivalent, so the fillings along the slopes~\eqref{eq-page-data} are orientation-preservingly homeomorphic. By~\eqref{eq-restoring}, these fillings are $Y$ and $Y'$.
\end{proof}
 
Theorem~\ref{thm:closed} compares infinite families of germs. The following corollary says that finitely many ranks and one prime are sufficient to distinguish two given manifolds. For a page $w\in\mathrm{Min}(Y)$, we denote its QHTI by $T^w_{n,p}$. We regard the QHTI of two pages with different numbers of punctures as different.
 
\begin{corollary}[Finitely many ranks and one prime]\label{cor:blocks}
Let $Y$ and $Y'$ be closed oriented three-manifolds with $Y\not\cong_+Y'$. Then there is an integer $\ell\ge1$ with the following property. Let $\mathcal I$ be a set of $\ell$ consecutive integers $n\ge2$. Then for all but finitely many primes $p$ which are admissible for all $n\in\mathcal I$, and for all pages $w\in\mathrm{Min}(Y)$ and $w'\in\mathrm{Min}(Y')$, there is a rank $n\in\mathcal I$ with
\[
T^w_{n,p}\ne T^{w'}_{n,p}.
\]
If $N$ is an integer, then we can choose one $\ell$ for all pairs $Y\not\cong_+Y'$ for which the pages in $\mathrm{Min}(Y)$ and $\mathrm{Min}(Y')$ have height at most $N$.
\end{corollary}
 
\begin{proof}
We first consider one pair $(w,w')$. We claim that there is an $\ell$ such that for every set $\mathcal I$ of $\ell$ consecutive ranks, the equalities $T^w_{n,p}=T^{w'}_{n,p}$ for all $n\in\mathcal I$ hold for only finitely many primes $p$ which are admissible for all $n\in\mathcal I$. Suppose that there is no such $\ell$. Then for every $\ell\ge1$ there is a set $\mathcal I_\ell$ of $\ell$ consecutive ranks such that these equalities hold for infinitely many primes. The union $\cN=\bigcup_\ell\mathcal I_\ell$ has the property which is required in Theorem~\ref{thm:input}, and for every $n\in\cN$ the germs $T^w_{n,p}$ and $T^{w'}_{n,p}$ agree for infinitely many primes $p$. So Corollary~\ref{cor:framed-links} and~\eqref{eq-restoring} give $Y\cong_+Y'$, which is a contradiction.
 
If a number $\ell$ has the property of the claim, then every larger number also has it, since a set of consecutive ranks contains the smaller sets of consecutive ranks. There are only finitely many pairs $(w,w')$ by Lemma~\ref{lem:finiteness}, so we can take the largest $\ell$ which is needed for one of them. For a given $\mathcal I$, we exclude the finitely many primes which belong to one of these pairs. This proves the first assertion. By Lemma~\ref{lem:finiteness}, there are also only finitely many pages of height at most $N$, so the same argument proves the second assertion.
\end{proof}
 
\begin{remark}\label{rem:minimum}
The proof of the implication from (c) to (a) works for all admissible drillings, and not only for those of least grade. We use the minimum to obtain a finite set which does not depend on choices. The definition of $\mathfrak Q(Y)$ does not involve a comparison of two closed manifolds.
\end{remark}
 
For closed hyperbolic three-manifolds, Mostow rigidity~\cite{Mos} turns homeomorphisms into isometries, and we obtain the following.
 
\begin{corollary}\label{cor:hyperbolic}
Two closed oriented hyperbolic three-manifolds $Y$ and $Y'$ are orientation-preservingly isometric if and only if $\mathfrak Q(Y)\cap\mathfrak Q(Y')\ne\emptyset$. For closed orientable hyperbolic three-manifolds without a chosen orientation, $\mathfrak Q(Y)\cup\mathfrak Q(-Y)$ is a complete invariant up to isometry.
\end{corollary}
 
\begin{proof}
The first assertion follows from Theorem~\ref{thm:closed} and Mostow rigidity. For the second one, a common family of the two unions matches one of the two orientations of $Y$ with one of the two orientations of $Y'$.
\end{proof}

\subsection{Open books}\label{subsec-open-books}
 
The results of \S\ref{sec-filling} have two consequences for arbitrary closed manifolds.
 
First, we can use the coordinates of the filling slopes in the definition of $\mathfrak Q(Y)$. For an admissible page, the slopes~\eqref{eq-page-data} have degree $0$ on the active cusps and degree $1$ on the auxiliary cusps. So we can replace the germs $T_{n,p}(U)$ by the germs $T^{M,\alpha}_{n,p}(Z)$ for these slopes, and Theorem~\ref{thm:closed} remains true, with Theorem~\ref{thm:filling}~(ii) instead of Corollary~\ref{cor:framed-links} in the proof.
 
Second, there is a complete invariant which is defined by open books alone. Let $Y$ be a closed oriented three-manifold. We consider all oriented open books of $Y$ (see \S\ref{subsec-ambiguity}) with connected pages and with nonempty binding $\Delta$ for which $M=Y\setminus\intr\mathrm{Nb}(\Delta)$ is hyperbolic and homeomorphic to a link exterior in $S^3$. We use the fibration of the open book, and we take the meridians of $\Delta$ in $Y$ for $\alpha$. They have degree $1$. We measure the complexity of the open book by
\begin{align}\label{eq-open-book-height}
\height(\fS,\varphi)+\sum_i\mathrm{nl}(\alpha_i)^2 ,
\end{align}
where $\mathrm{nl}(\alpha_i)$ is the normalized length~\eqref{eq-normalized-length} at the $i$-th cusp. Let $\mathfrak W(Y)$ be the set of the families $(T^{M,\alpha}_{n,p})_{n\ge2,\,p\nmid2n}$ of all open books of $Y$ for which~\eqref{eq-open-book-height} is minimal, with all orderings of the cusps.
 
\begin{corollary}\label{cor:open-books}
For every closed oriented three-manifold $Y$, the set $\mathfrak W(Y)$ is nonempty and finite. For two such manifolds, $Y\cong_+Y'$ if and only if $\mathfrak W(Y)\cap\mathfrak W(Y')\ne\emptyset$, and in this case $\mathfrak W(Y)=\mathfrak W(Y')$.
\end{corollary}
 
\begin{proof}
\emph{Existence.} Let $D=(L,\mathbf f)$ be an integral surgery diagram of $Y$. In the construction of \S\ref{subsec-enlargement}, we replace the first number in~\eqref{eq-last-component} by
\[
\lk(\widehat C,L_i)=1-R-\mathsf b_i-f_i .
\]
This changes neither the primitivity of the vector of the linking numbers~\eqref{eq-linking} nor the condition in Lemma~\ref{lem:nonperipheral}. So for large $R$ we again obtain a fibered hyperbolic link. Now $\lk_{L_i}=1-f_i$, so by~\eqref{eq-page-slope} we have, in the first homology group of the boundary torus of $L_i$,
\[
\alpha_i=f_i\mu_i+\lambda_i=\mu_i+\beta_i .
\]
This slope has degree $1$. The other components are filled along their meridians, which also have degree $1$. As we have seen in \S\ref{subsec-ambiguity}, the fibration extends to an open book of $Y$ whose binding is the link of all cores of the filling.
 
\emph{Finiteness.} If~\eqref{eq-open-book-height} is bounded, then the height is bounded, so there are finitely many punctured bundles by Lemma~\ref{lem:finiteness}. By rigidity~\cite{Mos,Pra}, each of them has a unique complete hyperbolic metric. A bound on the normalized lengths leaves finitely many slopes at every cusp. So the minimum exists, and it is attained by finitely many pairs of a bundle and a system of slopes. Such a pair determines the family $(T^{M,\alpha}_{n,p})$, so $\mathfrak W(Y)$ is nonempty and finite.
 
\emph{Completeness.} An orientation-preserving homeomorphism transports the open books, their complexities and their families. Conversely, a common family identifies the two filled manifolds by Theorem~\ref{thm:filling}~(ii).
\end{proof}
 
The second term in~\eqref{eq-open-book-height} is necessary. For a fixed punctured bundle, we can replace a slope $\alpha_i$ of degree $1$ by $\alpha_i+m\beta_i$ for every integer $m$, and we obtain infinitely many slopes of degree $1$. In Definition~\ref{def:closed-invariant}, this ambiguity was removed by the condition of Proposition~\ref{prop:meridians}.

\section{Examples and range of the constructions}\label{sec-examples}
 
In this section we illustrate Theorem~\ref{thmClosed} for two pairs of closed manifolds which are obtained from the figure-eight knot $K$. For the long fillings of this knot, see also Example~\ref{ex:figure-eight}. In \S\ref{subsec-same-homology} we consider two closed manifolds with the same first homology, and in \S\ref{subsec-orientation} a closed manifold with its two orientations. In \S\ref{subsec-range} we comment on rational surgery coefficients and on the limits of our constructions.
 
\subsection{Two fillings with the same first homology}\label{subsec-same-homology}
 
We consider the closed manifolds
\[
Y_1=S^3_{13}(K),\qquad Y_2=S^3_{13/2}(K),
\]
which are both hyperbolic by Thurston's classification of the fillings of the figure-eight knot~\cite[Theorem~1.2]{Wu}. The manifold $Y_1$ is presented by $K$ with framing $13$. The manifold $Y_2$ is presented by $K$ with framing $7$ together with a small meridian of $K$ with framing $2$, since $7-\frac12=\frac{13}2$; see~\cite[\S5.3]{GSt}. The linking matrices, which are defined in \S\ref{subsec-dehn}, are
\[
(13)\qquad\text{and}\qquad\begin{pmatrix}7&1\\1&2\end{pmatrix},
\]
and both have determinant $13$. So $H_1(Y_1;\Z)\cong H_1(Y_2;\Z)\cong\Z/13$.
 
The two manifolds are distinguished by their linking forms. Recall that the \textbf{linking form} of a closed oriented three-manifold $Y$ with finite $H_1(Y;\Z)$ is the symmetric bilinear form on $H_1(Y;\Z)$ with values in $\Q/\Z$ which is defined as follows: if $k$ times a curve $\delta$ is the boundary of a two-chain, then the value at $\delta$ and a disjoint curve $\delta'$ is $1/k$ times the intersection number of this two-chain with $\delta'$. For surgery with coefficient $k/l$ on a knot, the meridian $\mu$ generates the first homology, with the relation $k[\mu]=0$. We take a meridian disk of the new solid torus and subtract $l$ copies of a Seifert surface of the knot, and we use a chain on the gluing torus to connect their boundaries. The result is a chain with boundary $k\mu$, and it intersects a parallel copy of $\mu$ algebraically $-l$ times, if $\mu$ is oriented such that its linking number~\eqref{eq-linking} with $K$ is $\lk(\mu,K)=1$. So the linking form takes the value $-l/k\in\Q/\Z$ at $([\mu],[\mu])$. This is $-1/13$ for $Y_1$ and $-2/13$ for $Y_2$. If we choose another generator, then the numerator is multiplied by a square, and if we change the orientation of the manifold, then it changes the sign. The nonzero squares modulo $13$ are $1,3,4,9,10,12$. So $-1$ is a square and $2$ is not. Therefore $Y_1$ and $Y_2$ are not homeomorphic, even if we ignore the orientations. By Corollary~\ref{cor:hyperbolic}, we get
\[
\bigl(\mathfrak Q(Y_1)\cup\mathfrak Q(-Y_1)\bigr)\cap\bigl(\mathfrak Q(Y_2)\cup\mathfrak Q(-Y_2)\bigr)=\emptyset .
\]
This is a consequence of Theorem~\ref{thmClosed}, and not of a computation of the QHTI. In particular, we do not know the first rank and prime which separate these two manifolds. Since $|H_1(Y_1)|=|H_1(Y_2)|$, the order of the first homology does not help here. The slopes $13$ and $13/2$ are not known to us to be sufficiently long in the sense of Proposition~\ref{prop:long}, so we do not apply Theorem~\ref{thmCanonical}.
 
\subsection{Detecting the orientation}\label{subsec-orientation}
 
Let $Y=S^3_7(K)$, which is again hyperbolic. An orientation-reversing homeomorphism from $Y$ to itself would take a generator of $H_1(Y;\Z)\cong\Z/7$ to a multiple by an integer whose square is $-1$ modulo $7$, by the same calculation of the linking form. The nonzero squares modulo $7$ are $1,2,4$, so there is no such homeomorphism. By Theorem~\ref{thmClosed}, the sets $\mathfrak Q(Y)$ and $\mathfrak Q(-Y)$ are disjoint. So although we take the absolute value of the trace in~\eqref{eq-germ}, the QHTI are not the same for the two orientations. When we compare the two germs, we keep the complex variable $U$ fixed.
 
\subsection{Range of the constructions}\label{subsec-range}
 
\emph{Rational surgery coefficients.} Consider a filling of a link exterior in $S^3$ along arbitrary rational slopes. A component with a meridional slope can be deleted. For every other component, we can replace the rational coefficient by integers, by adding a chain of small meridians~\cite[\S5.3]{GSt}. The coefficients are given by the continued fraction
\[
\mathsf c_0-\cfrac1{\mathsf c_1-\cfrac1{\ddots-\cfrac1{\mathsf c_{\mathrm{end}}}}}\ .
\]
All choices of such a chain present the same oriented closed manifold. So by Theorem~\ref{thmClosed}, they give the same set $\mathfrak Q(Y)$. We do not claim that one can recover the original rational slopes from the QHTI in an arbitrary coordinate on the original exterior. Theorem~\ref{thm:filling} assumes that the degrees of the slopes are known.
 
\emph{Effectiveness.} The definition of $\mathfrak Q(Y)$ requires a minimum over all admissible drillings of $Y$, and we do not have a bound for the search for the minimum. For manifolds with fibered cores, this problem does not occur: the invariant $\mathfrak T(Y)$ is formed from one exterior, and for long fillings of a fixed knot, Theorem~\ref{thm:onerank} even gives a formula for the slope. We also do not have a local formula, like the Kirby color in the construction of the Reshetikhin--Turaev invariants, which gives an invariant of the closed manifold from one diagram.
 
\emph{Relation with~\cite{SW}.} The new topological step in this paper is Theorem~\ref{thm:realization}: on one enlargement of a surgery link, we realize all attaching slopes as page slopes, and at the same time the page slopes determine the meridians. This is why the QHTI of~\cite{SW} can be used for closed manifolds without changing their definition.

\appendix
\renewcommand{\thesection}{\Roman{section}}
 
\section{The Kirby projection}\label{sec-kirby}
 
This appendix is a complement to Theorem~\ref{thm:closed}. It uses the results of the main text, but it contains no part of the proofs of Theorems~\ref{thmRealization}--\ref{thmClosed}, and nothing in the main text depends on it.
 
The set $\mathfrak Q(Y)$ of \S\ref{sec-drilling} is invariant under the Kirby moves because it is defined without diagrams. Here we proceed in the opposite direction. We start with all admissible pages, we record in a graph which of them are related by a Kirby move, and we average functions over the connected components of this graph. In \S\ref{subsec-graph} we define the graph, in \S\ref{subsec-singlemove} we explain why a single page is not sufficient, and in \S\ref{subsec-projection} we construct the averaging operator, which we call the \textbf{Kirby projection}. In \S\ref{subsec-moments} and \S\ref{subsec-exhaustion} we apply it to the QHTI and obtain a holomorphic function for every closed manifold.
 
The construction of the projection uses only the graph and no property of the QHTI. The result is a complete invariant because the QHTI determine the framed link of a page, by Corollary~\ref{cor:framed-links}.
 
\subsection{The graph of presentations}\label{subsec-graph}
 
\begin{figure}[h]
\centering
\begin{tikzpicture}
\tikzset{n/.style={circle,draw,inner sep=1pt,minimum size=20pt}}
\foreach \i/\x in {0/0,1/3.4,2/6.8,3/10.2} \node[n] (v\i) at (\x,1.5) {$\mathfrak v_\i$};
\draw (v0)--(v1) node[midway,above] {\small stabilization};
\draw (v1)--(v2) node[midway,above] {\small handle slide};
\draw (v2)--(v3) node[midway,above] {\small change of page};
\node (d0) at (0,0) {$D$};\node (d1) at (3.4,0) {$D\sqcup \mathsf O_{+1}$};\node (d2) at (6.8,0) {$D'$};\node (d3) at (10.2,0) {$D'$};
\foreach \i in {0,1,2,3} \draw[-{Stealth}] (v\i)--(d\i);
\draw[{Stealth}-{Stealth}] (d0)--(d1);\draw[{Stealth}-{Stealth}] (d1)--(d2);\node at (8.5,0) {$=$};
\end{tikzpicture}
\caption{A path in the graph of presentations. The lower row shows the framed links of the active components, where $\mathsf O_{+1}$ is a split unknot with framing $+1$. In the upper row, every vertex may have a different page.}\label{fig:moves}
\end{figure}
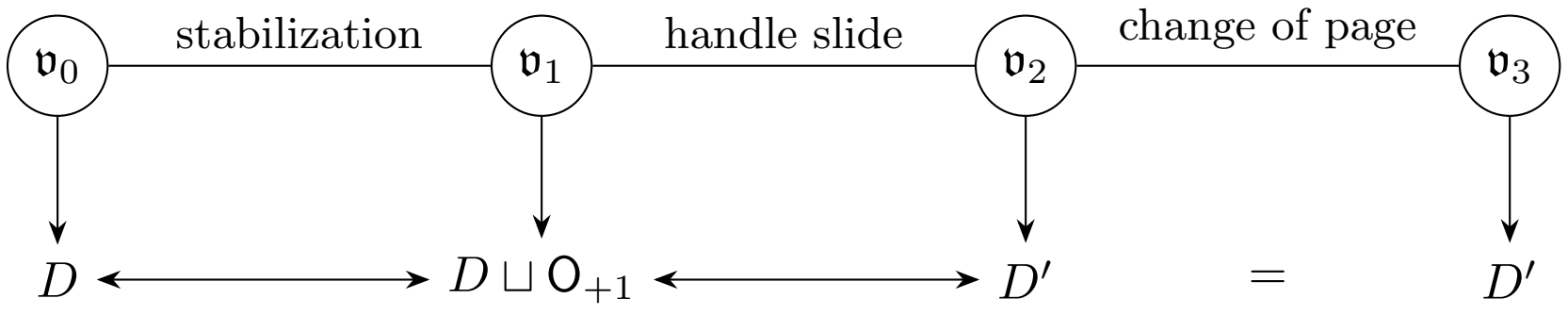

Let $\mathcal V$ be the set of equivalence classes of all admissible pages with ordered punctures, where two pages are equivalent as in \S\ref{subsec-definition}. It is countable by Lemma~\ref{lem:finiteness}. For $\mathfrak v\in\mathcal V$, let $M_{\mathfrak v}$ be the corresponding exterior, and let $D_{\mathfrak v}=D(M_{\mathfrak v})$ be the framed link~\eqref{eq-page-data}. We consider $D_{\mathfrak v}$ up to equivalence in the oriented $S^3$, and we forget the orientations and the order of its components. We connect two distinct elements of $\mathcal V$ by an unoriented edge if one of the following holds.
\begin{enumerate}[label={\rm (\arabic*)}]
\item Their framed links are equivalent. Such an edge allows us to change the enlargement, the page, or the ordering of the cusps.
\item One framed link is obtained from the other by adding a split unknot with framing $+1$ or $-1$.
\item One framed link is obtained from the other by sliding one component over the framed parallel of another component along a band.
\end{enumerate}
The moves (2) and (3) are the two Kirby moves of \S\ref{subsec-dehn}: the stabilization and the handle slide. The definition of an edge only uses the active components, so the two ends of an edge can have completely different auxiliary components; see Figure~\ref{fig:moves}.
 
For later use, we recall how the framings change under a handle slide. Let the $i$-th component slide over the $j$-th one, with a choice of orientations and with band sign $\eta\in\{1,-1\}$. Let $\mathbf B_D$ be the linking matrix of $D$; see \S\ref{subsec-dehn}. By adding the framed parallels with the same band sign, we obtain
\begin{align}\label{eq-slide}
\mathbf B_{D'}=\mathbf G^{\mathsf T}\mathbf B_D\mathbf G,\qquad\mathbf G=I+\eta\,\mathbf e_j\mathbf e_i^{\mathsf T},\qquad f'_i=f_i+f_j+2\eta\lk(L_i,L_j).
\end{align}
Here $\lk$ is the linking number~\eqref{eq-linking}. An edge requires the geometric move. A congruence of the two matrices is not sufficient.
 
The following lemma translates Kirby's theorem into a statement on the graph. For $\mathfrak v\in\mathcal V$, let $\mathcal K(\mathfrak v)$ be the set of all vertices which can be connected with $\mathfrak v$ by a finite path.
 
\begin{lemma}\label{lem:components}
Every integral surgery diagram is equivalent to $D_{\mathfrak v}$ for some $\mathfrak v\in\mathcal V$. The set $\mathcal K(\mathfrak v)$ consists of all equivalence classes of admissible pages, with all orderings, which occur in the admissible drillings of $Y_{D_{\mathfrak v}}$. In particular,
\[
\mathcal K(\mathfrak v)=\mathcal K(w)\quad\Longleftrightarrow\quad Y_{D_{\mathfrak v}}\cong_+Y_{D_w}.
\]
\end{lemma}
 
\begin{proof}
The first assertion is Theorem~\ref{thm:realization}. The two ends of an edge give the same oriented closed manifold, since the Kirby moves preserve it. Conversely, suppose that $Y_{D_{\mathfrak v}}\cong_+Y_{D_w}$. By Kirby's theorem~\cite{Kir}, there is a finite sequence of isotopies and Kirby moves from $D_{\mathfrak v}$ to $D_w$. By Theorem~\ref{thm:realization}, every diagram in this sequence is the framed link of some vertex. By the definition of the edges, these vertices form a path, where at both ends we may need an edge of type (1). So $\mathfrak v$ and $w$ lie in the same component.
 
If an admissible drilling of $Y_{D_{\mathfrak v}}$ is given, then its page is a vertex $w$ with $Y_{D_w}\cong_+Y_{D_{\mathfrak v}}$, by~\eqref{eq-restoring} and Lemma~\ref{lem:page-filling}. Conversely, let $w\in\mathcal K(\mathfrak v)$. We transport the link of the filling cores from $Y_{D_w}$ to $Y_{D_{\mathfrak v}}$ and drill it. This gives an admissible drilling of $Y_{D_{\mathfrak v}}$ with the page $w$.
\end{proof}
 
\subsection{The effect of a single move}\label{subsec-singlemove}
 
For a diagram $D$, let $\mathcal F(D)$ be the set of the families $\cQ(\fS,\varphi)$ of all vertices $\mathfrak v$ with $D_{\mathfrak v}$ equivalent to $D$. By Corollary~\ref{cor:framed-links}, two inequivalent framed links $D$ and $D'$ give disjoint sets $\mathcal F(D)$ and $\mathcal F(D')$. So the QHTI of a single page are far from being invariant under the Kirby moves. For example, a stabilization increases the number of components, so it replaces $\mathcal F(D)$ by a disjoint set. For a handle slide, we take the positive Hopf link with framings $(0,0)$. If we slide the second component over the first one with positive sign, then by~\eqref{eq-slide} its framing becomes $2$. So the set of framings changes, and again we get two disjoint sets. On the other hand, the two diagrams lie in the same component of the graph. This is why we have to average over whole components.
 
\subsection{Averaging along the edges}\label{subsec-projection}
 
We choose numbers $\varpi_{\mathfrak v}>0$ with $\sum_{\mathfrak v}\varpi_{\mathfrak v}<\infty$, once and for all, independently of any closed manifold. For example, for every integer $N$ which occurs as a height, we can distribute the total weight $2^{-N}$ equally over the finitely many vertices of height $N$. Let $\mathfrak H=\ell^2(\mathcal V,\varpi)$ be the Hilbert space of functions $\psi$ on $\mathcal V$ with $\sum_{\mathfrak v}\varpi_{\mathfrak v}|\psi(\mathfrak v)|^2<\infty$. For an edge $e$ with ends $\mathfrak v$ and $w$, let $\mathsf A_e$ be the operator on $\mathfrak H$ which does not change the values of $\psi$ at the other vertices, and with
\begin{align}\label{eq-edge-average}
(\mathsf A_e\psi)(\mathfrak v)=(\mathsf A_e\psi)(w)=\frac{\varpi_{\mathfrak v}\psi(\mathfrak v)+\varpi_w\psi(w)}{\varpi_{\mathfrak v}+\varpi_w}.
\end{align}
This is the orthogonal projection onto the functions which take the same value at $\mathfrak v$ and $w$. We have
\begin{align}\label{eq-edge-energy}
\langle(I-\mathsf A_e)\psi,\psi\rangle=\frac{\varpi_{\mathfrak v}\varpi_w}{\varpi_{\mathfrak v}+\varpi_w}\,|\psi(\mathfrak v)-\psi(w)|^2 .
\end{align}
 
The following proposition replaces the infinitely many conditions of Kirby invariance by one operator, and it gives an explicit formula for this operator. The proof uses only the graph, and in particular no property of the QHTI.
 
\begin{proposition}[Kirby projection]\label{prop:projection}
Let $\theta_e>0$ be numbers with $\sum_e\theta_e=1$. The powers of $\sum_e\theta_e\mathsf A_e$ converge strongly to an orthogonal projection $\mathsf\Pi$ on $\mathfrak H$, which does not depend on the numbers $\theta_e$. For every edge $e$ we have
\begin{align}\label{eq-projection}
\mathsf A_e\mathsf\Pi=\mathsf\Pi\mathsf A_e=\mathsf\Pi .
\end{align}
With $\varpi(\mathcal K)=\sum_{w\in\mathcal K}\varpi_w$, it is given by
\begin{align}\label{eq-average}
(\mathsf\Pi\psi)(\mathfrak v)=\frac1{\varpi(\mathcal K(\mathfrak v))}\sum_{w\in\mathcal K(\mathfrak v)}\varpi_w\psi(w).
\end{align}
\end{proposition}
 
\begin{proof}
The series $\mathsf S=\sum_e\theta_e\mathsf A_e$ converges in the operator norm, and $0\le\mathsf S\le I$. By~\eqref{eq-edge-energy} and since all $\theta_e$ are positive, the kernel of $I-\mathsf S$ is the intersection of the images of all $\mathsf A_e$. So it consists of the functions in $\mathfrak H$ which are constant on every connected component of the graph. The powers of a number in $[0,1]$ are bounded by one, and they converge to one if the number is one, and to zero otherwise. So by the spectral theorem, $\mathsf S^{\mathsf r}$ converges strongly to the orthogonal projection $\mathsf\Pi$ onto the kernel of $I-\mathsf S$. This space does not depend on the $\theta_e$. It is contained in the image of $\mathsf A_e$, so $\mathsf A_e\mathsf\Pi=\mathsf\Pi$, and by taking adjoints we get $\mathsf\Pi\mathsf A_e=\mathsf\Pi$. The indicator function of every component belongs to $\mathfrak H$, since the weights are summable. Taking the inner product with it proves~\eqref{eq-average}, where the sum converges absolutely by the Cauchy--Schwarz inequality.
\end{proof}
 
Equation~\eqref{eq-projection} contains the invariance under both signs of the stabilization and under all handle slides. The inverse of a move belongs to the same unoriented edge, so it gives the same condition. It remains to choose functions on $\mathcal V$ which keep the information in the QHTI after the averaging. We do this in the next subsection.

\subsection{The function $\mathcal Z_Y$}\label{subsec-moments}
 
For $\mathfrak v\in\mathcal V$, let $c(\mathfrak v)$ be the number of cusps of $M_{\mathfrak v}$. The Taylor coefficients of the QHTI~\eqref{eq-germ} of $\mathfrak v$, in the real and imaginary parts of $U$, are real numbers. They are indexed by the number $c$ of cusps, the rank $n$, the prime $p$, and a multi-index $\nu$. We fix an enumeration of all these indices, for example by increasing $c+n+p+|\nu|$ and then lexicographically. For $j\ge1$, let $\mathsf x_j(\mathfrak v)$ be the coefficient of $\mathfrak v$ with the $j$-th index if $c=c(\mathfrak v)$, and zero otherwise. We also put $\mathsf x_0(\mathfrak v)=c(\mathfrak v)$. We define
\begin{align}\label{eq-moments}
\mathsf w_j(\mathfrak v)=\frac{\mathsf x_j(\mathfrak v)}{1+|\mathsf x_j(\mathfrak v)|},\qquad F_{\mathfrak v}(\zeta)=\sum_{j\ge0}\mathsf w_j(\mathfrak v)\zeta^j,\qquad|\zeta|<1 .
\end{align}
The map $\mathsf x\mapsto\mathsf x/(1+|\mathsf x|)$ on $\R$ is injective with values in $(-1,1)$. So the series converges, and $F_{\mathfrak v}=F_w$ if and only if $\mathfrak v$ and $w$ have the same family of QHTI, with the given orderings. For a closed oriented three-manifold $Y$, we choose $\mathfrak v\in\mathcal V$ with $Y\cong_+Y_{D_{\mathfrak v}}$, and we define
\begin{align}\label{eq-ZY}
\mathcal Z_Y(\zeta,\tau)=\mathsf\Pi\bigl[w\mapsto\exp(\tau F_w(\zeta))\bigr](\mathfrak v)=\frac1{\varpi(\mathcal K(\mathfrak v))}\sum_{w\in\mathcal K(\mathfrak v)}\varpi_w\exp(\tau F_w(\zeta)) .
\end{align}
By Lemma~\ref{lem:components}, such a $\mathfrak v$ exists, and the result does not depend on it. The parameters $\zeta$ and $\tau$ only organize the information. The deformation parameters $U$ of the QHTI enter by the coefficients of $F_w$.
 
The next theorem says that this average over infinitely many pages still determines the manifold. The reason is that the powers of $\tau$ give all moments of the values $F_w(\zeta)$, and that a probability measure on a bounded interval is determined by its moments.
 
\begin{theorem}\label{thm:moments}
For every closed oriented three-manifold $Y$, the function $\mathcal Z_Y$ is well defined and holomorphic on $\{|\zeta|<1\}\times\C$. Two closed oriented three-manifolds $Y$ and $Y'$ satisfy $Y\cong_+Y'$ if and only if $\mathcal Z_Y$ and $\mathcal Z_{Y'}$ have the same germ at $(0,0)$.
\end{theorem}
 
\begin{proof}
For $|\zeta|\le\zeta_1<1$ and $|\tau|\le C$, the exponential in~\eqref{eq-ZY} has absolute value at most $\exp(C/(1-\zeta_1))$. So the function $w\mapsto\exp(\tau F_w(\zeta))$ belongs to $\mathfrak H$, and the sum in~\eqref{eq-ZY} converges locally uniformly. By Lemma~\ref{lem:components}, it depends only on the oriented homeomorphism type of $Y$.
 
Suppose now that the two germs agree. Then the two functions agree on the connected set $\{|\zeta|<1\}\times\C$. We choose a real number $\zeta_0\in(0,\frac12)$ such that $F_{\mathfrak v}(\zeta_0)\ne F_w(\zeta_0)$ whenever $F_{\mathfrak v}\ne F_w$. This is possible, since there are only countably many pairs $(\mathfrak v,w)$, and since each nonzero difference $F_{\mathfrak v}-F_w$ has only countably many zeros. We only need this choice for the proof. The derivatives of $\mathcal Z_Y$ in $\tau$ at $(\zeta_0,0)$ are the moments of the probability measure
\[
\mathfrak M_Y=\frac1{\varpi(\mathcal K(\mathfrak v))}\sum_{w\in\mathcal K(\mathfrak v)}\varpi_w\,\boldsymbol\delta_{F_w(\zeta_0)} ,
\]
where $\boldsymbol\delta_{\mathsf x}$ is the unit mass at $\mathsf x\in\R$. This measure is supported in $[-2,2]$, so it is determined by its moments, by polynomial approximation. Hence $\mathfrak M_Y=\mathfrak M_{Y'}$. We take one vertex $w$ in the sum for $Y$. The point $F_w(\zeta_0)$ has positive mass for $\mathfrak M_Y$, and hence also for $\mathfrak M_{Y'}$. A countable sum of point masses gives mass zero to every point which is not in the list, so $F_w(\zeta_0)=F_{w'}(\zeta_0)$ for some $w'$ in the sum for $Y'$. By the choice of $\zeta_0$, we have $F_w=F_{w'}$, so $w$ and $w'$ have the same family of QHTI. By Corollary~\ref{cor:framed-links}, the closed manifolds $Y_{D_w}\cong_+Y$ and $Y_{D_{w'}}\cong_+Y'$ are orientation-preservingly homeomorphic.
\end{proof}
 
In the proof it is essential to compare points of positive mass. The points $F_w(\zeta_0)$ can accumulate, so a common point of the supports of the two measures would not be sufficient. The function $\mathcal Z_Y$ depends on the choice of the weights $\varpi_{\mathfrak v}$ and of the enumeration, but the theorem holds for every choice.
 
\subsection{Finite approximations}\label{subsec-exhaustion}
 
The definition of $\mathcal Z_Y$ uses infinitely many vertices and edges. We now show that it can be approximated by finite graphs. We choose an increasing sequence of finite sets of edges, whose union is the set of all edges. Let $\mathcal K_q(\mathfrak v)$ be the connected component of $\mathfrak v$ in the graph with the $q$-th set of edges, where all vertices which do not occur in these edges are isolated. Let $\mathsf\Pi_q$ be the corresponding projection, which is given by~\eqref{eq-average} with $\mathcal K_q(\mathfrak v)$ instead of $\mathcal K(\mathfrak v)$. Let $F_{w,q}$ be the partial sum of $F_w$ up to degree $q$. We define a polynomial
\[
\mathcal Z_q(\mathfrak v;\zeta,\tau)=\mathsf\Pi_q\Bigl[w\mapsto\sum_{j=0}^q\frac{\tau^jF_{w,q}(\zeta)^j}{j!}\Bigr](\mathfrak v)\pmod{\zeta^{q+1}},
\]
where we take the representative of degree at most $q$ in $\zeta$. Its computation involves only finitely many vertices.
 
\begin{proposition}\label{prop:exhaustion}
\begin{enumerate}[label={\rm (\arabic*)}]
\item If the $q$-th set of edges contains an edge with ends $\mathfrak v$ and $w$, then for all $q'\ge q$ we have $\mathcal Z_{q'}(\mathfrak v;\zeta,\tau)=\mathcal Z_{q'}(w;\zeta,\tau)$.
\item For every $\mathfrak v$, the polynomials $\mathcal Z_q(\mathfrak v;\zeta,\tau)$ converge coefficientwise to $\mathcal Z_{Y_{D_{\mathfrak v}}}$.
\item We have $Y_{D_{\mathfrak v}}\cong_+Y_{D_w}$ if and only if $\mathcal Z_q(\mathfrak v;\zeta,\tau)=\mathcal Z_q(w;\zeta,\tau)$ for all sufficiently large $q$.
\end{enumerate}
\end{proposition}
 
\begin{proof}
(1) The two ends of the edge have the same component $\mathcal K_{q'}$ for $q'\ge q$.
 
(2) Every finite path is contained in the $q$-th graph for large $q$, so the sets $\mathcal K_q(\mathfrak v)$ increase to $\mathcal K(\mathfrak v)$. For a fixed pair of degrees in $\zeta$ and $\tau$, the truncations have no effect if $q$ is large, and the coefficient which we average is bounded uniformly in $w$, since $|\mathsf w_j(w)|<1$. So the convergence follows from the summability of the weights.
 
(3) If the two closed manifolds are homeomorphic, then $\mathfrak v$ and $w$ are connected by a finite path, and (1) applies to all edges of this path. Otherwise, some coefficients of the two limits are different by Theorem~\ref{thm:moments}, so by (2) the polynomials are different for all large $q$.
\end{proof}
 
The set $\mathfrak Q(Y)$ can be found in the same way.
 
\begin{proposition}\label{prop:stabilization}
For every $\mathfrak v\in\mathcal V$ and every sufficiently large $q$, the vertices of least grade in $\mathcal K_q(\mathfrak v)$ are exactly the elements of $\mathrm{Min}(Y_{D_{\mathfrak v}})$.
\end{proposition}
 
\begin{proof}
By Lemma~\ref{lem:components}, $\mathrm{Min}(Y_{D_{\mathfrak v}})$ is the set of the vertices of least grade in $\mathcal K(\mathfrak v)$. It is finite by Lemma~\ref{lem:finiteness}. We choose a finite path from $\mathfrak v$ to each of its elements. As soon as the $q$-th graph contains all these paths, $\mathcal K_q(\mathfrak v)$ contains $\mathrm{Min}(Y_{D_{\mathfrak v}})$, and it contains no vertex of smaller grade.
\end{proof}
 
We do not have a bound on the number $q$ in Propositions~\ref{prop:exhaustion} and~\ref{prop:stabilization}. In particular, if the list of the vertices of least grade does not change for some time, then we cannot conclude that it is final.

\bibliography{ref}

@misc{BWY,author={Bonahon, F. and Wong, H. and Yang, T.},title={Asymptotics of quantum invariants of surface diffeomorphisms {I}: {C}onjecture and algebraic computations},note={arXiv:2112.12852},year={2021}}

@article{DK,author={Detcherry, R. and Kalfagianni, E.},title={Quantum representations and monodromies of fibered links},journal={Adv. Math.},volume={351},year={2019},pages={676--701},note={arXiv:1711.03251}}

@book{Mos,author={Mostow, G. D.},title={Strong rigidity of locally symmetric spaces},series={Ann. of Math. Studies},volume={78},publisher={Princeton Univ. Press},address={Princeton},year={1973}}

@article{Pra,author={Prasad, G.},title={Strong rigidity of {$\mathbf{Q}$}-rank 1 lattices},journal={Invent. Math.},volume={21},year={1973},pages={255--286}}

@incollection{Sta,author={Stallings, J. R.},title={Constructions of fibred knots and links},booktitle={Algebraic and geometric topology},series={Proc. Sympos. Pure Math.},volume={32, Part 2},publisher={Amer. Math. Soc.},year={1978},pages={55--60}}

@misc{Thu,author={Thurston, W. P.},title={The geometry and topology of three-manifolds},note={Princeton lecture notes},year={1979}}

@misc{SW,author={Sun, Z. and Wang, Z.},title={Quantum higher {T}eichm\"uller invariants detect link complements},year={2026},note={Preprint}}

@article{DP,author={Disarlo, V. and Parlier, H.},title={The geometry of flip graphs and mapping class groups},journal={Trans. Amer. Math. Soc.},volume={372},year={2019},pages={3809--3844},note={arXiv:1411.4285}}

@article{FPS,author={Futer, D. and Purcell, J. S. and Schleimer, S.},title={Effective bilipschitz bounds on drilling and filling},journal={Geom. Topol.},volume={26},year={2022},pages={1077--1188},note={arXiv:1907.13502}}

@book{GSt,author={Gompf, R. E. and Stipsicz, A. I.},title={4-manifolds and {K}irby calculus},series={Graduate Studies in Mathematics},volume={20},publisher={Amer. Math. Soc.},address={Providence, RI},year={1999}}

@article{Kir,author={Kirby, R.},title={A calculus for framed links in {$S^3$}},journal={Invent. Math.},volume={45},year={1978},pages={35--56}}

@article{Lic,author={Lickorish, W. B. R.},title={A representation of orientable combinatorial 3-manifolds},journal={Ann. of Math. (2)},volume={76},year={1962},pages={531--540}}

@article{Lic2,author={Lickorish, W. B. R.},title={Distinct 3-manifolds with all {${\rm SU}(2)_q$} invariants the same},journal={Proc. Amer. Math. Soc.},volume={117},year={1993},pages={285--292}}

@article{RT,author={Reshetikhin, N. and Turaev, V. G.},title={Invariants of 3-manifolds via link polynomials and quantum groups},journal={Invent. Math.},volume={103},year={1991},pages={547--597}}

@article{Wal,author={Wallace, A. H.},title={Modifications and cobounding manifolds},journal={Canad. J. Math.},volume={12},year={1960},pages={503--528}}

@misc{Wu,author={Wu, Y.-Q.},title={Dehn surgery on arborescent knots and links. {A} survey},note={arXiv:math/9704221},year={1997}}

@article{Wit,author={Witten, E.},title={Quantum field theory and the {J}ones polynomial},journal={Comm. Math. Phys.},volume={121},year={1989},pages={351--399}}

@article{TV,author={Turaev, V. G. and Viro, O. Y.},title={State sum invariants of 3-manifolds and quantum {$6j$}-symbols},journal={Topology},volume={31},year={1992},pages={865--902}}

@article{LMO,author={Le, T. T. Q. and Murakami, J. and Ohtsuki, T.},title={On a universal perturbative invariant of 3-manifolds},journal={Topology},volume={37},year={1998},pages={539--574}}

@article{CGP,author={Costantino, F. and Geer, N. and Patureau-Mirand, B.},title={Quantum invariants of 3-manifolds via link surgery presentations and non-semi-simple categories},journal={J. Topol.},volume={7},year={2014},pages={1005--1053},note={arXiv:1202.3553}}

@article{Fun,author={Funar, L.},title={Torus bundles not distinguished by {TQFT} invariants},journal={Geom. Topol.},volume={17},year={2013},pages={2289--2344},note={With an appendix by L. Funar and A. Rapinchuk}}

@article{CY,author={Chen, Q. and Yang, T.},title={Volume conjectures for the {R}eshetikhin--{T}uraev and the {T}uraev--{V}iro invariants},journal={Quantum Topol.},volume={9},year={2018},pages={419--460}}

@misc{Det,author={Detcherry, R.},title={A quantum obstruction for purely cosmetic surgeries},note={Ann. Inst. Fourier (Grenoble), online first, arXiv:2102.11323},year={2025}}

@article{Kup,author={Kuperberg, G.},title={Algorithmic homeomorphism of 3-manifolds as a corollary of geometrization},journal={Pacific J. Math.},volume={301},year={2019},pages={189--241}}

@article{BB,author={Baseilhac, S. and Benedetti, R.},title={Quantum hyperbolic invariants of 3-manifolds with {${\rm PSL}(2,\mathbb{C})$}-characters},journal={Topology},volume={43},year={2004},pages={1373--1423}}

@article{AK,author={Andersen, J. E. and Kashaev, R.},title={A {TQFT} from quantum {T}eichm\"uller theory},journal={Comm. Math. Phys.},volume={330},year={2014},pages={887--934}}

@article{Thu2,author={Thurston, W. P.},title={A norm for the homology of 3-manifolds},journal={Mem. Amer. Math. Soc.},volume={59},number={339},year={1986},pages={99--130}}

@misc{KKY,author={Kim, H. and Kim, S. and Yoon, S.},title={Octahedral developing of knot complement {I}: pseudo-hyperbolic structure},note={arXiv:1612.02928},year={2016}}

@article{GL,author={Gordon, C. McA. and Luecke, J.},title={Knots are determined by their complements},journal={J. Amer. Math. Soc.},volume={2},year={1989},pages={371--415}}

@article{KB,author={Kania-Bartoszy\'nska, J.},title={Examples of different 3-manifolds with the same invariants of {W}itten and {R}eshetikhin--{T}uraev},journal={Topology},volume={32},year={1993},pages={47--54}}

@misc{LiuH,author={Liu, Y.},title={On {H}empel pairs and {T}uraev--{V}iro invariants},note={arXiv:2303.14775},year={2023}}

@article{LiuP,author={Liu, Y.},title={Finite-volume hyperbolic 3-manifolds are almost determined by their finite quotient groups},journal={Invent. Math.},volume={231},year={2023},pages={741--804},note={arXiv:2011.09412}}

@article{Oht,author={Ohtsuki, T.},title={On the asymptotic expansion of the quantum {${\rm SU}(2)$} invariant at {$q=\exp(4\pi\sqrt{-1}/N)$} for closed hyperbolic 3-manifolds obtained by integral surgery along the figure-eight knot},journal={Algebr. Geom. Topol.},volume={18},year={2018},pages={4187--4274}}

@misc{WY,author={Wong, K. H. and Yang, T.},title={On the volume conjecture for hyperbolic {D}ehn-filled 3-manifolds along the figure-eight knot},note={arXiv:2003.10053},year={2020}}

@article{WY2,author={Wong, K. H. and Yang, T.},title={Relative {R}eshetikhin--{T}uraev invariants, hyperbolic cone metrics and discrete {F}ourier transforms {I}},journal={Comm. Math. Phys.},volume={400},year={2023},pages={1019--1070},note={arXiv:2008.05045}}

@article{DKY,author={Detcherry, R. and Kalfagianni, E. and Yang, T.},title={Turaev--{V}iro invariants, colored {J}ones polynomials, and volume},journal={Quantum Topol.},volume={9},year={2018},pages={775--813}}

@article{DK2,author={Detcherry, R. and Kalfagianni, E.},title={Gromov norm and {T}uraev--{V}iro invariants of 3-manifolds},journal={Ann. Sci. \'Ec. Norm. Sup\'er. (4)},volume={53},year={2020},pages={1363--1391},note={arXiv:1705.09964}}

@misc{GYu,author={Garoufalidis, S. and Yu, T.},title={On the {B}onahon--{W}ong--{Y}ang invariants of pseudo-{A}nosov maps},note={arXiv:2501.00250},year={2024}}

@article{Lac,author={Lackenby, M.},title={Every knot has characterising slopes},journal={Math. Ann.},volume={374},year={2019},pages={429--446},note={arXiv:1707.00457}}

@article{McC,author={McCoy, D.},title={On the characterising slopes of hyperbolic knots},journal={Math. Res. Lett.},volume={26},year={2019},pages={1517--1526},note={arXiv:1807.11099}}

@article{Sor,author={Sorya, P.},title={Characterizing slopes for satellite knots},journal={Adv. Math.},volume={450},year={2024},note={arXiv:2307.00739}}

@article{Wak,author={Wakelin, L.},title={Characterising slopes for hyperbolic knots and {W}hitehead doubles},journal={Algebr. Geom. Topol.},volume={26},year={2026},pages={625--657},note={arXiv:2304.04349}}

@article{NW,author={Ni, Y. and Wu, Z.},title={Cosmetic surgeries on knots in {$S^3$}},journal={J. Reine Angew. Math.},volume={706},year={2015},pages={1--17}}

@article{Han,author={Hanselman, J.},title={Heegaard {F}loer homology and cosmetic surgeries in {$S^3$}},journal={J. Eur. Math. Soc.},volume={25},year={2023},pages={1627--1669}}

@misc{HM,author={Hodgson, C. D. and Masai, H.},title={On the number of hyperbolic 3-manifolds of a given volume},note={arXiv:1203.6551},year={2012}}

@misc{AJ,author={Agol, I. and Jeon, B.},title={Rigidity in hyperbolic {D}ehn filling},note={arXiv:1910.11159},year={2019}}

@inproceedings{Gor,author={Gordon, C. McA.},title={Dehn surgery on knots},booktitle={Proceedings of the {I}nternational {C}ongress of {M}athematicians, {V}ol. {I}, {II} ({K}yoto, 1990)},publisher={Math. Soc. Japan, Tokyo},year={1991},pages={631--642}}

@incollection{KirP,author={Kirby, R. (ed.)},title={Problems in low-dimensional topology},booktitle={Geometric topology (Athens, GA, 1993)},series={AMS/IP Stud. Adv. Math.},volume={2},publisher={Amer. Math. Soc., Providence, RI},year={1997},pages={35--473}}

@incollection{BHW,author={Bleiler, S. A. and Hodgson, C. D. and Weeks, J. R.},title={Cosmetic surgery on knots},booktitle={Proceedings of the {K}irbyfest},series={Geom. Topol. Monogr.},volume={2},year={1999},pages={23--34},note={arXiv:math/9911247}}

@article{FG,author={Fock, V. V. and Goncharov, A. B.},title={Moduli spaces of local systems and higher {T}eichm\"uller theory},journal={Publ. Math. Inst. Hautes \'Etudes Sci.},volume={103},year={2006},pages={1--211},note={arXiv:math/0311149}}

@article{FG2,author={Fock, V. V. and Goncharov, A. B.},title={Cluster ensembles, quantization and the dilogarithm},journal={Ann. Sci. \'Ec. Norm. Sup\'er. (4)},volume={42},year={2009},pages={865--930}}

@book{Lic3,author={Lickorish, W. B. R.},title={An introduction to knot theory},series={Graduate Texts in Mathematics},volume={175},publisher={Springer-Verlag},address={New York},year={1997}}

@misc{DLM,author={Daemi, A. and Lidman, T. and Miller Eismeier, M.},title={Filtered instanton homology and cosmetic surgery},note={arXiv:2410.21248},year={2024}}
 
\end{document}